\documentclass[a4paper,11pt,bibliography=totoc,listof=totoc,headinclude=true,cleardoublepage=empty,oneside]{scrartcl}

\usepackage[english]{babel}
\usepackage[utf8]{inputenc}
\usepackage[inline]{enumitem}
\usepackage{fullpage}
\usepackage{ifthen}
\usepackage{color}
\usepackage{amsmath,amsthm,amssymb,amsfonts, tikz, wasysym}
\usepackage{graphicx}
\usepackage{psfrag}
\usepackage{algorithm,algorithmic}
\usepackage{tikz}
\usetikzlibrary{patterns}
\usetikzlibrary{arrows.meta,decorations.pathreplacing}
\usepackage{xcolor}
\usepackage{scalerel}
\usepackage{relsize}
\usepackage{pgfplots}
\pgfplotsset{compat=newest, every axis/.style={scale only axis}}
\usepackage{float}
\usepackage[version=4]{mhchem}
\usepackage[labelfont=bf]{caption}
\usepackage{subfig}
\usepackage{placeins}
\usepackage{esint}
\usepackage{stackengine}
\usepackage{calc}
\usetikzlibrary{decorations.pathreplacing}
\usetikzlibrary{patterns}

\numberwithin{equation}{section}

\newcommand{\MeshDomainSize}{8} 

\definecolor{QuadBlue}{RGB}{0,114,178}
\definecolor{QuadOrange}{RGB}{230,159,0}
\definecolor{QuadGreen}{RGB}{0,158,115}
\definecolor{QuadVermillion}{RGB}{213,94,0}
\definecolor{QuadPurple}{RGB}{204,121,167}
\definecolor{QuadSkyBlue}{RGB}{86,180,233}
\definecolor{QuadYellow}{RGB}{240,228,66}
\definecolor{QuadBlack}{RGB}{0,0,0}

\newcommand{\SelectMeshPattern}[2]{%
    \ifnum#1=1
        \def#2{north east lines}%
    \else\ifnum#1=2
        \def#2{north west lines}%
    \else\ifnum#1=3
        \def#2{horizontal lines}%
    \else\ifnum#1=4
        \def#2{vertical lines}%
    \else\ifnum#1=5
        \def#2{grid}%
    \else\ifnum#1=6
        \def#2{crosshatch}%
    \else\ifnum#1=7
        \def#2{dots}%
    \else\ifnum#1=8
        \def#2{crosshatch dots}%
    \else
        \def#2{grid}%
    \fi\fi\fi\fi\fi\fi\fi\fi
}

\newcommand{\SelectMeshColor}[2]{%
    \ifnum#1=1
        \colorlet{#2}{QuadBlue}%
    \else\ifnum#1=2
        \colorlet{#2}{QuadOrange}%
    \else\ifnum#1=3
        \colorlet{#2}{QuadGreen}%
    \else\ifnum#1=4
        \colorlet{#2}{QuadVermillion}%
    \else\ifnum#1=5
        \colorlet{#2}{QuadPurple}%
    \else\ifnum#1=6
        \colorlet{#2}{QuadSkyBlue}%
    \else\ifnum#1=7
        \colorlet{#2}{QuadYellow}%
    \else\ifnum#1=8
        \colorlet{#2}{QuadBlack}%
    \else
        \colorlet{#2}{black}%
    \fi\fi\fi\fi\fi\fi\fi\fi
}

\newcommand{\SetCurrentMeshParams}[2]{%
    \pgfmathtruncatemacro{\CurrentMeshL}{#1}
    \pgfmathsetmacro{\CurrentMeshSigma}{#2}
}

\newcommand{\GetGridCoord}[2]{%

    \pgfmathtruncatemacro{\coordIndex}{#1}
    \pgfmathsetmacro{\MeshD}{\MeshDomainSize}
    \pgfmathsetmacro{\MeshM}{0.5*\MeshD}

    \pgfmathsetmacro{#2}{%
        ifthenelse(\coordIndex==0,
            0,
            ifthenelse(\coordIndex<=\CurrentMeshL,
                \MeshM*pow(\CurrentMeshSigma,\CurrentMeshL+1-\coordIndex),
                ifthenelse(\coordIndex==\CurrentMeshL+1,
                    \MeshM,
                    ifthenelse(\coordIndex<=2*\CurrentMeshL+1,
                        \MeshD-\MeshM*pow(\CurrentMeshSigma,\coordIndex-\CurrentMeshL-1),
                        \MeshD
                    )
                )
            )
        )
    }%
}

\newcommand{\DrawGeometricGrid}[2]{%

    \SetCurrentMeshParams{#1}{#2}

    \pgfmathsetmacro{\MeshD}{\MeshDomainSize}
    \pgfmathsetmacro{\MeshM}{0.5*\MeshD}

    \draw[ultra thick] (0,0) rectangle (\MeshD,\MeshD);

    \draw (\MeshM,0) -- (\MeshM,\MeshD);
    \draw (0,\MeshM) -- (\MeshD,\MeshM);

    \foreach \k in {1,...,\CurrentMeshL}{%
        \pgfmathsetmacro{\a}{\MeshM*pow(\CurrentMeshSigma,\k)}
        \pgfmathsetmacro{\b}{\MeshD-\a}

        \draw (\a,0) -- (\a,\MeshD);
        \draw (\b,0) -- (\b,\MeshD);

        \draw (0,\a) -- (\MeshD,\a);
        \draw (0,\b) -- (\MeshD,\b);
    }
}

\newcommand{\MarkQuad}[3]{%

    \pgfmathtruncatemacro{\Ncells}{2*\CurrentMeshL+2}
    \pgfmathtruncatemacro{\qzero}{#1-1}

    \pgfmathtruncatemacro{\col}{mod(\qzero,\Ncells)}
    \pgfmathtruncatemacro{\row}{floor(\qzero/\Ncells)}

    \pgfmathtruncatemacro{\colp}{\col+1}
    \pgfmathtruncatemacro{\rowp}{\row+1}

    \GetGridCoord{\col}{\xleft}
    \GetGridCoord{\colp}{\xright}
    \GetGridCoord{\row}{\ybottom}
    \GetGridCoord{\rowp}{\ytop}

    \SelectMeshPattern{#2}{\CurrentPattern}
    \SelectMeshColor{#3}{CurrentColor}

    \path[fill=CurrentColor!12]
        (\xleft,\ybottom) rectangle (\xright,\ytop);

    \path[pattern=\CurrentPattern, pattern color=CurrentColor]
        (\xleft,\ybottom) rectangle (\xright,\ytop);

    \draw[CurrentColor!80!black, line width=0.8pt]
        (\xleft,\ybottom) rectangle (\xright,\ytop);
}

\makeatletter

\newlength\shlength
\newcommand\xshlongvec[2][0]{\setlength\shlength{#1pt}%
	\stackengine{-4.6pt}{$#2$}{\smash{$\kern\shlength%
			\stackengine{6.6pt}{$\mathchar"017E$}%
			{\rule{\widthof{$#2$}}{.57pt}\kern.4pt}{O}{r}{F}{F}{L}\kern-\shlength$}}%
	{O}{c}{F}{T}{S}}

\newcommand\biggg{\bBigg@{3.5}}
\newcommand*\bigcdot{\mathpalette\bigcdot@{.5}}
\newcommand*\bigcdot@[2]{\mathbin{\vcenter{\hbox{\scalebox{#2}{$\m@th#1\bullet$}}}}}

\makeatother

\newcommand{\Rn}[1]{\uppercase\expandafter{\romannumeral#1}}
\newcommand{\skp}[1]{\left< #1 \right>}

\def\XXint#1#2#3{{\setbox0=\hbox{$#1{#2#3}{\int}$ }
		\vcenter{\hbox{$#2#3$ }}\kern-.6\wd0}}

\theoremstyle{plain}
\newtheorem{theorem}{Theorem}[section]

\newtheorem{remark}[theorem]{Remark}

\newtheorem{example}[theorem]{Example}

\usepackage[unicode,colorlinks=true,linkcolor=black,citecolor=black,urlcolor=black,pagebackref=false]{hyperref} 

\KOMAoptions{footinclude=false} 
\KOMAoptions{headsepline=true} 
\KOMAoptions{DIV=22} 
\recalctypearea 

\definecolor{change}{RGB}{0,102,153}

\title{A high-precision quadrature algorithm for the fractional Laplacian on anisotropic meshes in arbitrary dimension}

\author{Björn Bahr\footnote{
Institute of Analysis and Scientific Computing, TU Wien, Vienna, Austria, \newline
\texttt{bjoern.bahr@tuwien.ac.at,markus.faustmann@tuwien.ac.at,melenk@tuwien.ac.at}}~, 
Markus Faustmann  and Jens Markus Melenk
\thanks{This research was funded in part by the Austrian 
Science Fund (FWF) project
\href{https://www.fwf.ac.at/en/research-radar/10.55776/PAT1917426}{10.55776/PAT1917426}
(standalone project PAT1917426 ``Computational fractional diffusion'').
AI tools were only used to identify mistakes, improve the writing and optimize the human written initial implementation of the method. The authors take full responsibility for the content.}}
\date{\today}

\begin{document}
\selectlanguage{english}
\maketitle
\begin{abstract}
In this article, we introduce an algorithm to calculate singular integrals appearing in finite element discretizations of the integral fractional Laplacian in arbitrary dimension. The main focus is on quadrature rules with high accuracy on possibly anisotropic tensor-product meshes, which is essential to suitably control consistency errors for higher order finite element methods such as $hp$-FEM. This is achieved by doing multiple Duffy-type transformations in combination with Gauss-Jacobi and composite Gaussian quadrature. Moreover, we describe our concrete open-source implementation of the method and provide numerical examples that confirm the validity of our approach.
\end{abstract}

\section{Introduction}

The rise of models involving fractional derivatives  in the last years, with applications, e.g., in  non-local physics, biology or computational finance, \cite{BV16},  induces the need for precise mathematical descriptions and analysis of both continuous and discrete formulations.
Among the various definitions of fractional differential operators, \cite{kwasnicki17}, particularly challenging is the so called integral fractional Laplacian, where the inherent non-local, long-range interactions are captured using an integral operator with a (hyper-)singular kernel function. 

Analytically, solutions to PDEs involving the integral fractional Laplacian are fairly well understood, where a very important aspect is given by the singular nature of solutions close to boundaries of the involved computational domain. In fact, as observed in \cite{FMMS22,FMMS25} in the context of analytic regularity results, these singularities have a highly anisotropic nature. 
Various numerical methods, we refer to the overview articles \cite{BBNOS18,DDGGTZ20,whatis20} and references therein, have been developed in recent years that counteract the low regularity behavior to still obtain a reasonably accurate approximation. Among those, we especially mention finite element methods, \cite{AB17}, which can resolve the singularities of solutions with locally refined meshes. However, achieving high order accuracy for the integral fractional Laplacian remains challenging, especially when mesh elements exhibit strong anisotropy. 

In our previous work, \cite{BFM24}, we considered $hp$-FEM on \emph{shape-regular} meshes: geometrically refined meshes in one space dimension and shape-regular simplicial meshes in arbitrary dimensions.
The main feature of $hp$-FEM is the possibility of an exponentially convergent discretization method that consequently needs few degrees of freedom to achieve a reasonable level of accuracy. However, calculating the stiffness matrix with quadrature thus also requires a quadrature implementation that does not spoil the exponential rate of convergence.  While this is achieved in \cite{BFM24} for the shape-regular case, which makes the appearing quadrature formulas for the calculation of the stiffness matrix as well as the quadrature analysis significantly easier, the natural approach for $hp$-FEM discretizations for the integral fractional Laplacian leads to anisotropic elements with potentially arbitrarily large aspect ratios. Thus, the implementation from \cite{BFM24} cannot be directly transferred as suitable accuracy cannot be achieved, not even with a fairly large number of quadrature points.

In this article, we  present a modified, high-precision quadrature approach tailored to the integral fractional Laplacian on anisotropic meshes. While the main application in mind is $hp$-FEM and thus geometrically refined meshes  in two and three dimensions, the method applies to all tensor-product meshes and subsets of such meshes in arbitrary dimension.
The main idea of our algorithm is inspired by quadrature techniques developed in \cite{SS11,CvPS11,CS12} and uses a series of Duffy-type transformations to deal with the singular behavior of the kernel function in the integral operator. Our ultimate goal is to sequentially factor out  one of the variables in a multiplicative fashion such that a weighted Gaussian quadrature rule can be applied in that variable that yields a very accurate approximation. While this is possible in some cases of geometric configurations of combinations of two mesh elements, a series of regularizing transformations might also transfer the integrand to a \emph{nearly singular} function, i.e., a fraction whose denominator can become arbitrarily small, depending on the element aspect ratios. In order to counteract that, we employ suitable composite Gaussian quadrature rules. 

We stress that the algorithm we present is valid in any space dimension. However, it suffers from a type of curse of dimensionality, the higher the dimension the more Duffy transformations have to be applied to obtain treatable integrands. As each Duffy transformation requires splitting of an integral into two integrals, the effort increases exponentially in the dimension. Nonetheless, to our knowledge, this is the first algorithm combined with open source implementation that produces meaningful numerical results for $hp$-FEM approximations in three space dimensions.

This article is structured as follows: In Section~\ref{ch:main_result}, we introduce the problem setting and discretization by means of $hp$-FEM. Section~\ref{ch:Duffy} introduces basic parametrizations and Duffy transformations. The main content of the paper is in Section~\ref{ch:Algo}, where we describe our algorithm that leads to a way to calculate the FEM-stiffness matrix with high precision quadrature. Section~\ref{ch:implementation} discusses parameter choices in the quadrature formulas and gives a short description of the optimizations applied in our concrete implementation, which is available as supplementary material to this article. Finally, we present some numerical examples in Section~\ref{ch:numerics} that show the validity of the considered quadrature approach. 


\section{Problem setting}\label{ch:main_result}
Let $s \in (0,1)$ and $\Omega \subset \mathbb{R}^d$ be a cuboid. In the following, we consider as model problem a PDE involving the Dirichlet fractional Laplacian
\begin{subequations}\label{eq:fractionalPDE}
\begin{align}
	(-\Delta)^{s}u=f ~~~~&\text{in } \Omega, \\
	u=0 ~~~~&\text{in } \Omega^{c}:=\mathbb{R}^d\setminus \overline{\Omega}.
\end{align}
\end{subequations}
We note that there are various different definitions of the fractional Laplacian $(-\Delta)^{s}$, \cite{kwasnicki17}, which are non-equivalent on bounded domains. Here, we consider the integral fractional Laplacian, defined as the following Cauchy principal value integral 
\begin{align}
\label{eq:def-FL}
(-\Delta)^su(x) 
:= 
C(s) \; \text{P.V.} \int_{{\mathbb R}^d}\frac{u(x)-u(y)}{|x-y|^{d+2s}} \, dy 
\quad \text{with} \quad
C(s):= - 2^{2s}\frac{\Gamma(s+d/2)}{\pi^{d/2} \Gamma(-s)},
\end{align}
where $\Gamma(\cdot)$ denotes the Gamma-function. 

Appropriate function spaces for fractional differential equations are fractional Sobolev spaces, defined for $t \in (0,1)$ and any open set $\omega \subset {\mathbb R^{d}}$ 
by means of the Aronstein-Slobodeckij seminorm 
\begin{align*}
|v|^2_{H^t(\omega)} 
= 
\int_{\omega} \int_{\omega} \frac{|v(x) - v(y)|^2}{|x-y|^{d+2t}}
\,dy\,dx, 
\qquad 
\|v\|^2_{H^t(\omega)} = \|v\|^2_{L^2(\omega)} + |v|^2_{H^t(\omega)}.
\end{align*}
In order to incorporate the exterior Dirichlet condition, we define $r(x):=\operatorname{dist}(x,\partial\Omega)$ 
and introduce the space 
$\widetilde{H}^{t}(\Omega) := \left\{u \in H^t({\mathbb R}^d) : u\equiv 0 \; \text{on} \; {\mathbb R}^{d} \backslash \overline{\Omega} \right\}$ 
with norm 
\begin{align*}
\;  \|v\|_{\widetilde{H}^{t}(\Omega)}^2 := \|v\|_{H^t(\Omega)}^2 + \|v/r^t\|_{L^2(\Omega)}^2.
\end{align*}

\subsection{Galerkin formulation and discretization}

%
The weak form of the fractional PDE \eqref{eq:fractionalPDE} reads: find $u \in \widetilde{H}^{s}(\Omega)$ such that
\begin{align}\label{weak_formulation}
	a(u,v):=\dfrac{C(s)}{2}\int_{\mathbb{R}^{d}}\int_{\mathbb{R}^{d}}\dfrac{(u(x)-u(y))(v(x)-v(y))}{|x-y|^{d+2s}} \,dy\,dx = \skp{f,v}_{L^{2}(\Omega)} =: l(v)
\end{align}
for all $v \in \widetilde{H}^{s}(\Omega)$. Since $a(\cdot,\cdot):\widetilde{H}^{s}(\Omega) \times \widetilde{H}^{s}(\Omega) \rightarrow \mathbb{R}$ 
is continuous and coercive on $\widetilde{H}^s(\Omega)$, (\ref{weak_formulation}) is uniquely solvable provided $f \in \widetilde{H}^{s}(\Omega)'$ by the Lax-Milgram Lemma, 
see \cite[Section 2.1]{AB17}.
\bigskip

For the discretization of the weak formulation, we employ a Galerkin method taking a finite dimensional subspace of $\widetilde{H}^s(\Omega)$ consisting of 
piecewise polynomials on a mesh $\mathcal{T}$ of $\Omega$. For the mesh $\mathcal{T}$, in principle, we only require: 
\begin{itemize}
\item each element $T \in \mathcal{T}$ is rectangular;
\item the mesh $\mathcal{T}$ is conforming, i.e., it does not have any hanging nodes;
\item there exist an axis-parallel box $B_R := (-R,R)^d$ with $\overline \Omega \subset B_R$ and a conforming rectangular mesh $\mathcal{T}^R$ on $B_R$ such that $\mathcal{T} \subset \mathcal{T}^R$. 
\end{itemize}

\begin{remark}
We note that we explicitly avoid any mesh condition regarding relative sizes of neighboring elements, which leads to significant speed-up possibilities for the realization of approximations of integrals over $\mathbb{R}^d\backslash \Omega$.
\end{remark}

On a mesh $\mathcal{T}$, we define finite dimensional spline spaces 
	\begin{align*}
		&S^{p,1}(\mathcal{T}):= \{ u \in H^{1}(\Omega) : u|_{T} \in \mathcal{Q}^{d}_{p}(T) \text{ for all } T \in \mathcal{T} \},\\
		&S_{0}^{p,1}(\mathcal{T}):= S^{p,1}(\mathcal{T}) \cap H_{0}^{1}(\Omega).
	\end{align*}
	Here, $\mathcal{Q}^{d}_{p}(T):=\operatorname*{span}\{\prod_{j=1}^d x_j^{q_j} \;:\; 0\leq q_j \leq p, j=1,\dots,d\}$ denotes the space of tensor product $d$-variate polynomials of degree $p$.
\bigskip

While our method can be employed for any type of mesh satisfying the requirements above, the key application we have in mind are meshes employed in $hp$-FEM discretizations for fractional PDEs. 
Due to the anisotropic nature of solutions, these meshes are geometrically refined towards all boundary points, edges, faces, etc. in an anisotropic way, i.e., the meshes employ elements with large aspect ratios (quotient of largest and smallest side lengths).

%

\begin{figure}[ht]
\begin{center}
\begin{tikzpicture}[scale=0.35]
\draw[ultra thick] (0,0)--(8,0); 
\draw[ultra thick] (0,8)--(8,8);
\draw[ultra thick] (8,0) -- (8,8); 
\draw[ultra thick] (0,0) -- (0,8); 

\draw[ultra thick] (0,8) -- (4,12); 
\draw[ultra thick] (8,8) -- (12,12); 
\draw[ultra thick] (8,0) -- (12,4); 
\draw[ultra thick] (12,4) -- (12,12); 
\draw[ultra thick] (4,12) -- (12,12); 
\draw (0.25,0) -- (0.25,8); 
\draw (0.5,0) -- (0.5,8); 
\draw (1,0) -- (1,8); 
\draw (2,0) -- (2,8); 
\draw (4,0) -- (4,8); 
\draw (6,0) -- (6,8); 
\draw (7,0) -- (7,8); 
\draw (7.5,0) -- (7.5,8); 
\draw (7.75,0) -- (7.75,8); 
\draw (0,0.25) -- (8,0.25);
\draw (0,0.5) -- (8,0.5); 
\draw (0,1) -- (8,1); 
\draw (0,2) -- (8,2); 
\draw (0,4) -- (8,4); 
\draw (0,6) -- (8,6); 
\draw (0,7) -- (8,7); 
\draw (0,7.5) -- (8,7.5); 
\draw (0,7.75) -- (8,7.75);  
\draw (8.125,0.125) -- (8.125,8.125); 
\draw (8.25,0.25) -- (8.25,8.25); 
\draw (8.5,0.5) -- (8.5,8.5); 
\draw (9,1) -- (9,9); 
\draw (10,2) -- (10,10); 
\draw (11,3) -- (11,11); 
\draw (11.5,3.5) -- (11.5,11.5); 
\draw (11.75,3.75) -- (11.75,11.75); 
\draw (11.875,3.875) -- (11.875,11.875); 
\draw (8,0.25) -- (12,4.25);
\draw (8,0.5) -- (12,4.5); 
\draw (8,1) -- (12,5); 
\draw (8,2) -- (12,6); 
\draw (8,4) -- (12,8); 
\draw (8,6) -- (12,10); 
\draw (8,7) -- (12,11); 
\draw (8,7.5) -- (12,11.5); 
\draw (8,7.75) -- (12,11.75); 
\draw (0.25,8) -- (4.25,12); 
\draw (0.5,8) -- (4.5,12); 
\draw (1,8) -- (5,12); 
\draw (2,8) -- (6,12); 
\draw (4,8) -- (8,12); 
\draw (6,8) -- (10,12); 
\draw (7,8) -- (11,12); 
\draw (7.5,8) -- (11.5,12); 
\draw (7.75,8) -- (11.75,12); 
\draw (0.125,8.125) -- (8.125,8.125);
\draw (0.25,8.25) -- (8.25,8.25); 
\draw (0.5,8.5) -- (8.5,8.5); 
\draw (1,9) -- (9,9); 
\draw (2,10) -- (10,10); 
\draw (3,11) -- (11,11); 
\draw (3.5,11.5) -- (11.5,11.5); 
\draw (3.75,11.75) -- (11.75,11.75); 
\draw (3.875,11.875) -- (11.875,11.875); 
\end{tikzpicture}
\caption{\label{fig:mesh_refinement} Geometric mesh ${\mathcal T}^{L}_{geo,\sigma}$ with $\sigma=1/2$ and $L=4$.}
\end{center}
\end{figure}
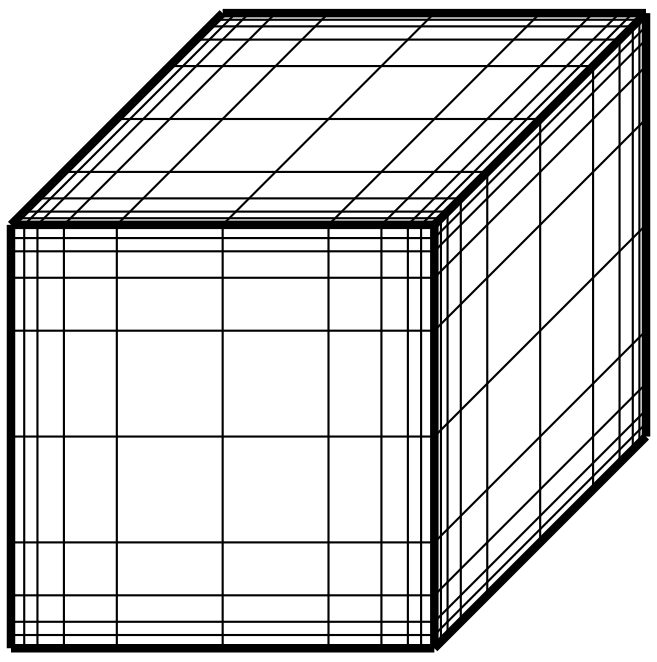

\begin{example}[Geometric mesh ${\mathcal T}^{L}_{geo,\sigma}$ on the cube $(-1,1)^d$]\label{ex:geometricMesh}
\label{geometric_mesh_definition}
Let $\Omega:= (-1,1)^d$. Given a grading factor $ \sigma \in (0,1) $ and a number $ L \in \mathbb{N} $ of layers, the \emph{tensor product geometric mesh} is defined by $ \mathcal{T}^{L}_{geo,\sigma}:=\prod_{j=1}^d  \mathcal{T}^{L,1D}_{geo,\sigma} =  \{T_1 \times \dots \times T_d \;:\: T_i \in \mathcal{T}^{L,1D}_{geo,\sigma}\}$, where the 1D-geometric mesh $\mathcal{T}^{L,1D}_{geo,\sigma} $ with $ 2L+2 $ intervals is specified by the nodes
	\begin{align*}
		&x^{geo}_{0}:=-1,~~~ x^{geo}_{i}=-1+\sigma^{L-i+1} \text{ for } i=1,\dots,L, \\
		&x^{geo}_{i+1}=1-\sigma^{i-L} \text{ for } i=L,\dots,2L,~~~ x^{geo}_{2L+2} := 1.
	\end{align*}
By affine transformation, one can define a geometric tensor product mesh of this form on any cuboid $\prod_{i=1}^d(a_i,b_i) \subset \mathbb{R}^d$. For $d=3$, the mesh is shown in Figure~\ref{fig:mesh_refinement}.
\end{example}


Finally, we define the Galerkin approximation $u_N$ of (\ref{weak_formulation}) as:
Find $u_{N} \in S_{0}^{p,1}(\mathcal{T})$ such that
\begin{align}\label{galerkin_approx}
	a(u_{N},v_{N})=l(v_{N}) ~~~\text{for all } v_{N} \in S_{0}^{p,1}(\mathcal{T}).
\end{align}

\subsection{Contribution}
In the literature, several implementations of finite element discretizations for fractional PDEs have been proposed. We mention \cite{ABB17,AG18,FB23,dTFGC26}, where lower order implementations with concrete choices of bases for $d\geq 2$ are described, as well as various works concerned with the 1D case, \cite{MK18,SS19,LZZ19,BFMMS23,ZWSK24}. Related to the calculation of fractional integrals is the calculation of stiffness matrices in the boundary element method, where we mention the works \cite{maischak95, HMS96, SS11, Sei23} that describe practical implementations.

The contribution of this article is to introduce a quadrature based algorithm suitable for an $hp$-FEM implementation for the integral fractional Laplacian. In contrast to the mentioned implementations, one needs an exponentially accurate quadrature rule in order to retain the possible exponential convergence of $hp$-FEM. We realize this by a combination of regularizing transformations with weighted and composite Gaussian quadrature rules.
To our knowledge, the presented algorithm and implementation is the first available higher order method for integral fractional PDEs that achieves exponential accuracy on anisotropic rectangular meshes with arbitrarily large aspect ratios in arbitrary space dimension. In particular, we only require the mesh to be a subset of a tensor-product mesh. While the algorithm here is presented, for simplicity, on a $d$-dimensional cube, any geometry that can be (patchwise) decomposed into axis-parallel cuboids can be treated in the same way. Geometries that can be (analytically) transformed or patchwise decomposed into subsets that can be affine transformed to $d$-dimensional cubes are subject to future work.

As the formulation of the algorithm is fairly involved, we present a step-by-step construction in an approachable way that explains the recursive application of suitable Duffy transformations using a convenient tree structure. Thus, this article can be seen as a documentation for our open-source implementation available at \href{https://gitlab.tuwien.ac.at/asc/faustmann/FractionalLaplacianHpFEM}{TUgitLab} as well.

A precise quadrature analysis for the algorithm, which formally proves the exponential accuracy of the method and gives a concrete choice of the required number of quadrature points, is beyond the scope of this paper and the aim of our follow up article \cite{BFMfuture}. 
    
\subsection{Notations}

 To ease the notation, we define for $a,b \in \mathbb{R}^{d}$ and $c \in \mathbb{R}$ the operations $ a^{b} := \prod_{j=1}^d a_{j}^{b_{j}}$ and $c + a := (c + a_{1}, \dots , c + a_{d})$.

For a set $M \subset \mathbb{R}^d$, we denote its Euclidean diameter by $ h_{M} := \operatorname{diam}(M) := \sup_{x,y \in M} |x-y| $. For two sets $M_1,M_2  \subset \mathbb{R}^d$ we denote their Euclidean distance by $\operatorname{dist}(M_1,M_2) := \inf_{x\in M_1,y \in M_2} |x-y| $.

For matrices $A\in \mathbb{R}^{n\times m}$, we will use the MATLAB inspired notations $A(i,j):= A_{ij}$ for entries, $A(:,j) \in \mathbb{R}^{n}$ for the $j$-th column of $A$ as well as $A(i_1:i_2,j) \in \mathbb{R}^{i_2-i_1+1}$ for the subvector corresponding to rows $i_1$ to $i_2$ in the $j$-th column 
and a corresponding notation for rows. 

For a vector $x \in \mathbb{R}^n$, we denote by $\operatorname{unique}(x) :=\{x_j : j=1,\dots,n\}$ the unique elements of the vector (as a set). Moreover for $y \in \mathbb{R}^m$, we use the MATLAB notation $[x;y] \in \mathbb{R}^{n+m}$ for the appended column vector.

\section{Basic parametrizations and Duffy transformations}\label{ch:Duffy}

We denote the reference interval by $\widehat{\mathcal{I}} := (0,1)$ and the reference element by
$\widehat{T}:= \widehat{\mathcal{I}}^{d}$.  
The calculation of the integrals in the Galerkin method comes down to 
calculating a double integral over the product of two cuboids. For this, we need to define a suitable parametrization with respect to the relative geometric position of these cuboids to each other.

\subsection{Parameterization of two rectangles} \label{rechteck_parameterisierung}
Let $T_1, \: T_2 \in \mathcal{T}$ be two $d$-dimensional axis-parallel cuboids.  As the possible intersection of the closure of these two cuboids induces different cases, we denote the dimension of the intersection by
\begin{align*}
k := \dim(\overline{T_1} \cap \overline{T_2}) ,\qquad  \text{ and set } \quad  k:=-1 \; \text{ if }\; \overline{T_1} \cap \overline{T_2} = \emptyset.
\end{align*}
 Let $v_{T_i}^{(0)}, \dots, v_{T_i}^{(2^d-1)}$ 
denote the vertices of the cuboid $T_i$.

We use the following rules for the numbering of the first $d+1$ vertices:
\begin{itemize}
\item $v_{T_1}^{(0)}$ and $v_{T_2}^{(0)}$ satisfy  $|v_{T_1}^{(0)}- v_{T_2}^{(0)}| = \text{dist}(T_1,T_2)$;

\item  $v_{T_i}^{(1)},\dots,v_{T_i}^{(d)}$ are connected to $v_{T_i}^{(0)}$ by an edge of the cuboid;

\item For intersecting cuboids ($k\geq 0$): For $j=0,\dots,k$, we have  $v_{T_1}^{(j)} = v_{T_2}^{(j)}$ and, for $j=k+1,\dots,d$, there holds 
$\left(v_{T_1}^{(j)}-v_{T_1}^{(0)},v_{T_2}^{(j)}-v_{T_2}^{(0)}\right)_2 = -|v_{T_1}^{(j)}-v_{T_1}^{(0)}|\cdot|v_{T_2}^{(j)}-v_{T_2}^{(0)}|$ (antiparallel vectors);

\item For non-intersecting cuboids ($k=-1$): Depending on the geometric position of $T_1,T_2$, there is a $k_0 \ge 0$ such that $\left(v_{T_1}^{(j)}-v_{T_1}^{(0)},v_{T_2}^{(j)}-v_{T_2}^{(0)}\right)_2 = |v_{T_1}^{(j)}-v_{T_1}^{(0)}|\cdot|v_{T_2}^{(j)}-v_{T_2}^{(0)}|$ (parallel vectors)
for $j=1,\dots,k_0$ and 
$\left(v_{T_1}^{(j)}-v_{T_1}^{(0)},v_{T_2}^{(j)}-v_{T_2}^{(0)}\right)_2 = -|v_{T_1}^{(j)}-v_{T_1}^{(0)}|\cdot|v_{T_2}^{(j)}-v_{T_2}^{(0)}|$ (antiparallel vectors)
for $j=k_0+1,\dots,d$.

\end{itemize}

\begin{figure}
\begin{center}
\begin{tikzpicture}[scale=0.8]
    \coordinate (V11) at (0,0);
    \coordinate (V12) at (4,0);
    \coordinate (V13) at (4,2);
    \coordinate (V14) at (0,2);

    \draw (V11) -- (V12) -- (V13) -- (V14) -- cycle;

    \fill (V11) circle (2pt) node[below] {$v_{T_1}^{(2)}$};
    \fill (V12) circle (2pt) node[below left] {$v_{T_1}^{(0)}$};
    \fill (V13) circle (2pt) node[above left] {$v_{T_1}^{(1)}$};
    \fill (V14) circle (2pt) node[above] {$v_{T_1}^{(3)}$};
   \draw (2,1) node {$T_1$};

    \coordinate (V21) at (4,0);
    \coordinate (V22) at (8,0);
    \coordinate (V23) at (8,2);
    \coordinate (V24) at (4,2);

    \draw (V21) -- (V22) -- (V23) -- (V24) -- cycle;

    \fill (V21) circle (2pt) node[below right] {$v_{T_2}^{(0)}$};
    \fill (V22) circle (2pt) node[below] {$v_{T_2}^{(2)}$};
    \fill (V23) circle (2pt) node[above] {$v_{T_2}^{(3)}$};
    \fill (V24) circle (2pt) node[above right] {$v_{T_2}^{(1)}$};
   \draw (6,1) node {$T_2$};

\end{tikzpicture}
\hspace{20mm}
\begin{tikzpicture}[scale=0.8]
    \coordinate (V11) at (0,1);
    \coordinate (V12) at (4,1);
    \coordinate (V13) at (4,2);
    \coordinate (V14) at (0,2);
   \draw (2,1.5) node {$T_1$};

    \draw (V11) -- (V12) -- (V13) -- (V14) -- cycle;

    \fill (V11) circle (2pt) node[below] {$v_{T_1}^{(1)}$};
    \fill (V12) circle (2pt) node[below left] {$v_{T_1}^{(0)}$};
    \fill (V13) circle (2pt) node[above] {$v_{T_1}^{(2)}$};
    \fill (V14) circle (2pt) node[above] {$v_{T_1}^{(3)}$};

    \coordinate (V21) at (4,0);
    \coordinate (V22) at (8,0);
    \coordinate (V23) at (8,1);
    \coordinate (V24) at (4,1);
   \draw (6,0.5) node {$T_2$};

    \draw (V21) -- (V22) -- (V23) -- (V24) -- cycle;

    \fill (V21) circle (2pt) node[below] {$v_{T_2}^{(2)}$};
    \fill (V22) circle (2pt) node[below] {$v_{T_2}^{(3)}$};
    \fill (V23) circle (2pt) node[above] {$v_{T_2}^{(1)}$};
    \fill (V24) circle (2pt) node[above right] {$v_{T_2}^{(0)}$};

\end{tikzpicture}

\begin{tikzpicture}[scale=0.8]
    \coordinate (V11) at (0,1);
    \coordinate (V12) at (4,1);
    \coordinate (V13) at (4,2);
    \coordinate (V14) at (0,2);

    \draw (V11) -- (V12) -- (V13) -- (V14) -- cycle;

    \fill (V11) circle (2pt) node[below] {$v_{T_1}^{(1)}$};
    \fill (V12) circle (2pt) node[below] {$v_{T_1}^{(0)}$};
    \fill (V13) circle (2pt) node[above] {$v_{T_1}^{(2)}$};
    \fill (V14) circle (2pt) node[above] {$v_{T_1}^{(3)}$};
   \draw (2,1.5) node {$T_1$};

    \coordinate (V21) at (6,0);
    \coordinate (V22) at (8,0);
    \coordinate (V23) at (8,0.5);
    \coordinate (V24) at (6,0.5);

    \draw (V21) -- (V22) -- (V23) -- (V24) -- cycle;

    \fill (V21) circle (2pt) node[below] {$v_{T_2}^{(2)}$};
    \fill (V22) circle (2pt) node[below] {$v_{T_2}^{(3)}$};
    \fill (V23) circle (2pt) node[above] {$v_{T_2}^{(1)}$};
    \fill (V24) circle (2pt) node[above] {$v_{T_2}^{(0)}$};
   \draw (7,0.25) node {$T_2$};

\end{tikzpicture}
\hspace{20mm}
\begin{tikzpicture}[scale=0.8]
    \coordinate (V11) at (0,1);
    \coordinate (V12) at (4,1);
    \coordinate (V13) at (4,2);
    \coordinate (V14) at (0,2);

    \draw (V11) -- (V12) -- (V13) -- (V14) -- cycle;

    \fill (V11) circle (2pt) node[left, xshift=0pt, yshift=5pt] {$v_{T_1}^{(0)}$};
    \fill (V12) circle (2pt) node[right, xshift=0pt, yshift=5pt] {$v_{T_1}^{(1)}$};
    \fill (V13) circle (2pt) node[above] {$v_{T_1}^{(3)}$};
    \fill (V14) circle (2pt) node[above] {$v_{T_1}^{(2)}$};
   \draw (2,1.5) node {$T_1$};

    \coordinate (V21) at (0,0.5);
    \coordinate (V22) at (4,0.5);
    \coordinate (V23) at (4,0);
    \coordinate (V24) at (0,0);

    \draw (V21) -- (V22) -- (V23) -- (V24) -- cycle;

    \fill (V21) circle (2pt) node[left, xshift=0pt, yshift=-3pt] {$v_{T_2}^{(0)}$};
    \fill (V22) circle (2pt) node[right, xshift=0pt, yshift=-3pt] {$v_{T_2}^{(1)}$};
    \fill (V23) circle (2pt) node[below] {$v_{T_2}^{(3)}$};
    \fill (V24) circle (2pt) node[below] {$v_{T_2}^{(2)}$};
   \draw (2,0.25) node {$T_2$};

\end{tikzpicture}
\caption{\label{fig:numbering}Numbering of vertices for the different geometric configurations for $d=2$. Top left: $k=1$; top right: $k=0$; bottom left: $k=-1, k_0 = 0$; bottom right: $k=-1, k_0 = 1$.}
\end{center}
\end{figure}
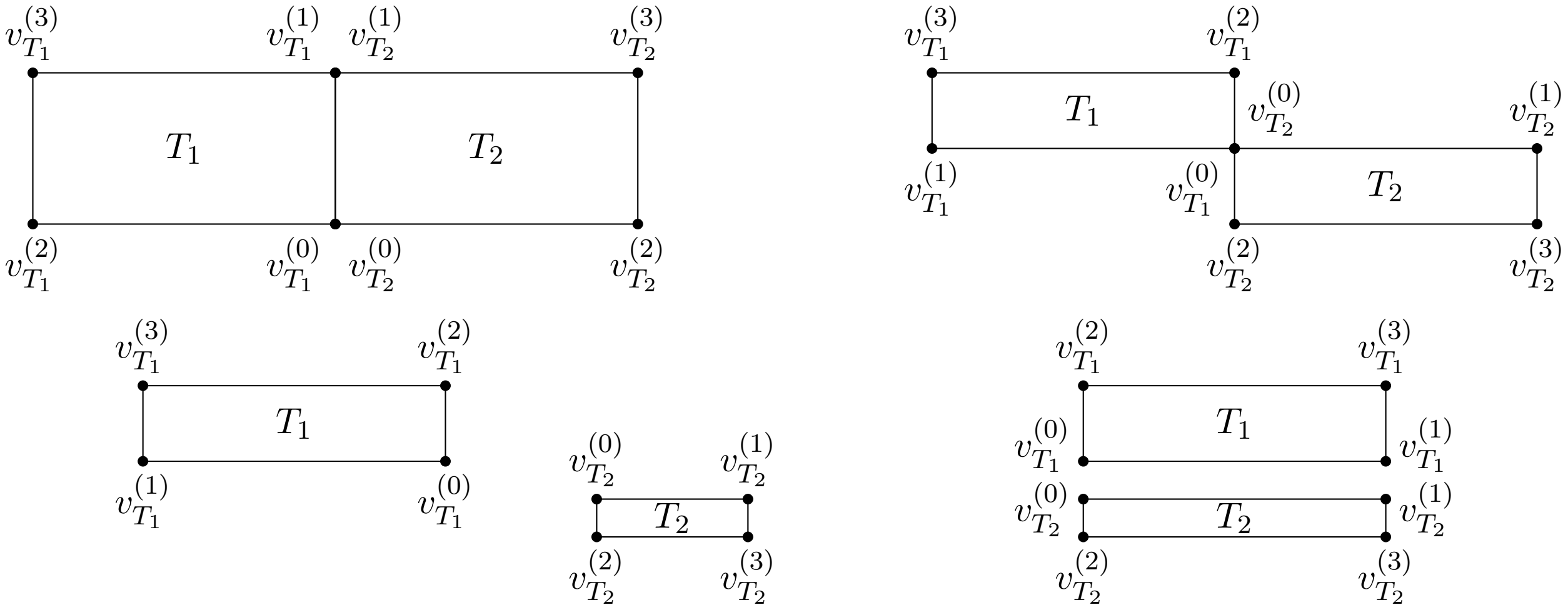

In Figure~\ref{fig:numbering}, we show the different numberings for the different appearing geometric situations in $d=2$. The parameter $k_0$ measures how many sides emanating from the vertex with index $(0)$ for both cuboids are parallel with the same orientation.

The reason for the specific use of this notation lies in the fact that distances between two points in $T_1$ and $T_2$ can be expressed in a useful way. More precisely, we parameterize the cuboids $T_1$ and $T_2$ by
\begin{align*}
	T_i = v_{T_i}^{(0)} + A_{T_i} z ~~~~ \text{for } z \in \hat{T},
\end{align*}
where the matrix $A_{T_i} $ is defined column by column: 
\begin{align*}
	A_{T_i}(:,j)  := v_{T_i}^{(j)} - v_{T_i}^{(0)}.
\end{align*}
To ease the notation we define $h_{T_i}^{(j)} := |A_{T_i}(:,j)|$ corresponding to a side-length of the cuboid $T_i$ and for $h_{T_1}^{(j)} = h_{T_2}^{(j)}$ the subscript is dropped and $h^{(j)}$ is written instead. This parameterization rewrites $|x-y|$ for $x \in T_1$ and $y \in T_2$, to the reference element $\widehat{T}$ by
\begin{align*}
	|x-y| = |v_{T_1}^{(0)}-v_{T_2}^{(0)} + A_{T_1}\hat{x} - A_{T_2}\hat{y} |, \qquad \hat x, \hat y \in \widehat T.
\end{align*}
For $k \ge 0$, by choice of numbering, we have $ v_{T_1}^{(0)}-v_{T_2}^{(0)} = 0 $. Since the columns of $A_{T_i}$ are orthogonal and the $j$-th columns of $A_{T_1}$ and $A_{T_2}$ are pairwise parallel vectors, we obtain
\begin{align*}
	|x-y| = \sqrt{\sum\limits_{j=1}^{k} (h^{(j)})^{2} (\hat{x}_{j}-\hat{y}_{j})^{2} + \sum\limits_{j=k+1}^{d} \big( h^{(j)}_{T_1} \hat{x}_{j} + h^{(j)}_{T_2} \hat{y}_{j} \big)^{2}  }.
\end{align*}
Finally, for a function $f\colon T_i \rightarrow \mathbb{C}$, we introduce the notation $\hat{f}_{T_i}\colon \widehat{T} \rightarrow \mathbb{C}$ for its pullback to the reference element: 
\begin{align*}
	\hat{f}_{T_i}(\hat{x}) := f\left( v_{T_i}^{(0)}  + A_{T_i}\hat{x} \right).
\end{align*}

\subsection{Duffy transformations} \label{Duffy_transformationen}
In the discretization of our model problem, we have to calculate double integrals over two cuboids, which after pull-backs to the reference elements take the form 
\begin{align}
	I(f) := \int\limits_{\widehat{\mathcal{I}}^{2d}} f(z) \, dz,
\end{align}
where $\widehat{\mathcal{I}}^{2d} \subset \mathbb{R}^{2d}$. The integrand $f$ may contain, depending on the geometric situation of the two cuboids, singularities at $z_i = z_j$ in possibly up to $d$ combinations of variables $z_i,z_j$. In order to deal with these singularities, we will sequentially apply regularizing transformations of Duffy type, always combining two variables as follows. \\

For $i,j \in \{1,\dots,2d\}$ with $i<j$, we denote the following Duffy-type transformation, combining the variables $z_i,z_j$, by $S_{D}[z_{i},z_{j}]$:\\

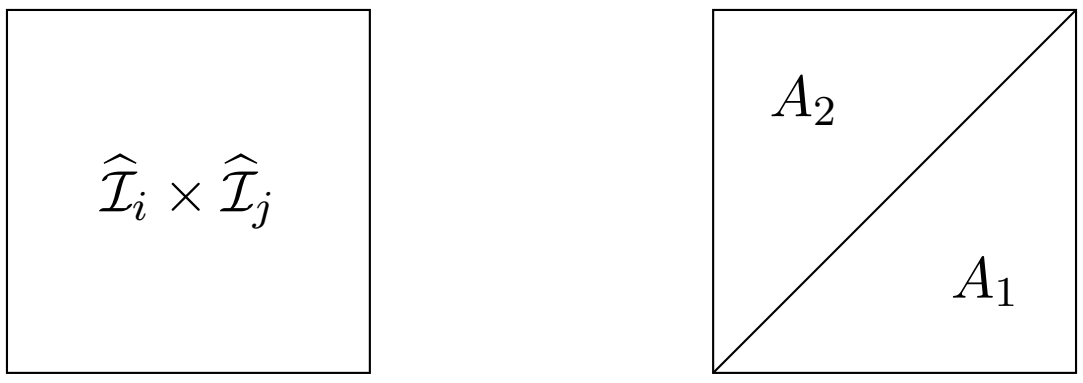
\begin{figure}[ht]
\begin{center}
\begin{tikzpicture}[scale=0.6]
    \coordinate (V11) at (0,0);
    \coordinate (V12) at (4,0);
    \coordinate (V13) at (4,4);
    \coordinate (V14) at (0,4);

    \draw (V11) -- (V12) -- (V13) -- (V14) -- cycle;

   \draw (2,2) node {$\widehat{\mathcal{I}}_i \times \widehat{\mathcal{I}}_j$};

\end{tikzpicture}
\hspace{20mm}
\begin{tikzpicture}[scale=0.6]
    \coordinate (V11) at (0,0);
    \coordinate (V12) at (4,0);
    \coordinate (V13) at (4,4);
    \coordinate (V14) at (0,4);

    \draw (V11) -- (V12) -- (V13) -- (V14) -- cycle;
   \draw (V11) -- (V13);

   \draw (1,3) node {$A_2$};
   \draw (3,1) node {$A_1$};

\end{tikzpicture}
\caption{\label{fig:duffy_splitting}Splitting of the unit square $\widehat{\mathcal{I}}_i \times \widehat{\mathcal{I}}_j$ corresponding to the domain of integration for the variables $z_i,z_j$ into the sets $A_1,A_2$.}
\end{center}
\end{figure}

\underline{Step 1:} Separate the domain $\widehat{\mathcal{I}}_{i} \times \widehat{\mathcal{I}}_{j}$ from $\widehat{\mathcal{I}}^{2d}$ and decompose it into the triangles $A_{1} := \{ (z_{i}, z_{j}) \colon 0 < z_{j} < z_{i} < 1 \}$ and $A_{2} := \{ (z_{i}, z_{j}) \colon 0 < z_{i} < z_{j} < 1\}$ (see Figure~\ref{fig:duffy_splitting}): 
\begin{align*}
	I(f) = \int\limits_{\widehat{\mathcal{I}}^{2d\setminus i,j} } \bigg( \int\limits_{A_{1}} f(z) \, d(z_{i},z_{j}) + \int\limits_{A_{2}} f(z) \, d(z_{i},z_{j}) \bigg) \, dz_{\setminus i,j},
\end{align*}
where $ \widehat{\mathcal{I}}^{2d\setminus i,j}:= \widehat{\mathcal{I}}_{1} \times \cdots \times \widehat{\mathcal{I}}_{i-1} \times \widehat{\mathcal{I}}_{i+1} \times \cdots \times \widehat{\mathcal{I}}_{j-1} \times \widehat{\mathcal{I}}_{j+1} \times \cdots \times \widehat{\mathcal{I}}_{2d}  $ denotes the set where the $i$-th and $j$-th component of $\widehat{\mathcal{I}}^{2d}$ is missing and $z_{\setminus i,j} := (z_{1}, \dots , z_{i-1}, z_{i+1}, \dots, z_{j-1}, z_{j+1} \dots z_{2d})$ denotes the corresponding variables.

\underline{Step 2:} We introduce the Duffy transformations $\Phi^{A_1}_{z_{i},z_{j}}: (0,1)^{2} \rightarrow A_{1}, ~~ (z_{i},z_{j}) \mapsto (z_{i},z_{i}z_{j}) $ and $\Phi^{A_2}_{z_{i},z_{j}}: (0,1)^{2} \rightarrow A_{2}, ~~ (z_{i},z_{j}) \mapsto (z_{i}z_{j},z_{j}) $ with their Jacobians $|\det D \Phi^{A_{1}}_{z_{i},z_{j}}| = z_{i}$ and $|\det D\Phi^{A_{2}}_{z_{i},z_{j}}| = z_{j}$ as well as their natural extensions 
\begin{align*}
\Phi^{A_1}_{z_{i},z_{j}}(z) &= (z_{1},\dots,z_{i},\dots,z_{j-1}, z_{i}z_{j}, z_{j+1}, \dots,z_{2d}) \qquad \text{ for } z\in \widehat{\mathcal{I}}^{2d}, \\
\Phi^{A_2}_{z_{i},z_{j}}(z) &= (z_{1},\dots,z_{i}z_j,\dots,z_{j-1}, z_{j}, z_{j+1}, \dots,z_{2d}) \qquad \text{ for } z\in \widehat{\mathcal{I}}^{2d}.
\end{align*}
Applying the transformations gives
\begin{align*}
		I(f) &= \int\limits_{\widehat{\mathcal{I}}^{2d\setminus i,j} } \bigg( \int\limits_{(0,1)^{2}} f \circ \Phi^{A_{1}}_{z_{i},z_{j}}(z) \: z_{i} \, d(z_{i},z_{j}) + \int\limits_{(0,1)^{2}} f \circ \Phi^{A_{2}}_{z_{i},z_{j}}(z) \: z_{j} \, d(z_{i},z_{j}) \bigg) \, dz_{\setminus i,j} \\
		&= \int\limits_{\widehat{\mathcal{I}}^{2d} }  f \circ \Phi^{A_{1}}_{z_{i},z_{j}}(z) \: z_{i} \, dz + \int\limits_{\widehat{\mathcal{I}}^{2d} } f \circ \Phi^{A_{2}}_{z_{i},z_{j}}(z) \: z_{j} \, dz. 
\end{align*}
The notation $S_{D}[z_{i},z_{j}]$ is now understood as the transformation of $I(f)$ to the two transformed branch integrals on the right-hand side in the equation above. In particular, every Duffy transformation is always a two branch operation in this sense.

\begin{remark}
	The Duffy step $S_{D}[z_{i},z_{j}]$ increases the computational effort by splitting one integral into two. 
    On the other hand, it has three important properties we use in the following. First, it transforms the diagonal $z_{i}=z_{j}$ to the boundary of the reference square, which will simplify our quadrature rules. Second, it separates the sum $z_{i}\pm z_{j}$ on the set $A_{1}$ multiplicatively into the product $z_{i}(1 \pm z_{j})$ and on the set $A_{2}$ into $z_{j}(z_{i} \pm 1)$. This will separate the singularity to an integral weight such that Gauss-Jacobi quadrature can be used. Third, the functional determinants $|\det D\, \Phi^{A_1}_{z_{i},z_{j}}| = z_{i}$ and $|\det D\, \Phi^{A_2}_{z_{i},z_{j}}| = z_{j}$ have smoothing properties. 
\end{remark}

In the following, we will most of the time drop the superscripts $A_1, A_2$ and encode that information in the order of which the variables appear in the subscript, i.e., for $i < j$, we write
\begin{align*}
\Phi_{z_{i},z_{j}}:= \Phi^{A_1}_{z_{i},z_{j}}, \qquad \Phi_{z_{j},z_{i}}:= \Phi^{A_2}_{z_{i},z_{j}}.
\end{align*}
For two variables $x,y \in \mathbb{R}^d$, we assume the order $z = (x_1,x_2,\dots,x_d,y_1,y_2,\dots,y_d) \in \mathbb{R}^{2d}$, for example:
\begin{align*}
\Phi_{x_{3},y_{1}}:= \Phi^{A_1}_{x_{3},y_{1}}, \qquad \Phi_{y_{1},x_{3}}:= \Phi^{A_2}_{x_{3},y_{1}}.
\end{align*}
Further, we call the variable in the first place in the Duffy transformation the dominant variable of the Duffy transformation, i.e. $z_i$ for $\Phi_{z_{i},z_{j}} := \Phi^{A_1}_{z_{i},z_{j}}$ or $z_j$ for $\Phi_{z_{j},z_{i}} := \Phi^{A_2}_{z_{i},z_{j}}$.


\section{Quadrature approximations}\label{ch:Algo}
In this section, we introduce the principal construction of our quadrature approximations to the bilinear form and linear form in our model problem, which leads to an implementable algorithm.

\subsection{Quadrature rules}
%
Our approximations are based on the following (weighted or composite) Gauss quadrature rules.

Let $\omega: (0,1) \rightarrow \mathbb{R}$ be a positive, integrable weight function. Then, we approximate
\begin{align*}
I(f):=\int\limits_{0}^{1}f(x)\omega(x)~ dx \approx \sum_{i=1}^n \omega_i  f(\xi_i) =: G_n(f)
\end{align*}
with Gaussian quadrature nodes $\xi_i$ (zeros of orthogonal polynomials w.r.t.\ the $\omega$-weighted $L^2$-inner product) 
and corresponding weights $\omega_i = \int_0^1\omega(x) L_i(x) dx$, where $L_i$ denotes the $i$-th Lagrange polynomial $L_i(x) = \prod_{j=1, j \ne i}^n \frac{x - \xi_j}{\xi_i - \xi_j} $
associated with the quadrature nodes $\xi_1,\ldots,\xi_n$. 

We consider the following special cases of Gaussian quadrature:
\begin{itemize}
\item Let  $\omega \equiv 1$. Then we obtain classical Gauss-Legendre quadrature, which we denote by $GL_n(f)$. This will subsequently be used when the function $f$ is smooth with moderate bounds on the derivatives. By affine transformation, we directly obtain a Gaussian quadrature rule on an arbitrary interval $(a,b)$, which we denote by $GL_{n,(a,b)}(f)$.

\item Let $ \omega(x)=(1-x)^{\alpha}x^{\beta}$ with $\alpha,\beta > -1$, then we obtain Gauss-Jacobi quadrature, which we  denote by $GJ^{\alpha, \beta}_n(f)$. This will subsequently be used for integrals, where the singularities of the integrand are of the same type as the function $\omega$.

\item For the remaining cases, with $\omega \equiv 1$ and a fixed $L_G \in \mathbb{N}$, we employ composite Gaussian quadrature rules, also called $hp$-quadrature, which we denote by $G^{hp}_{L_G,n}(f)$ and which are defined as follows:
\begin{enumerate}
\item select a mesh grading factor $\sigma_G \in (0,1)$ and define a geometric mesh on $(0,1)$ by the nodes $x_0 = 0$, $x_i = \sigma_G^{L_G-i}$, $i=1,\dots,L_G$; 

\item  define the composite quadrature rule as
$$
G^{hp}_{L_G,n}(f) := \sum_{i=0}^{L_G-1} GL_{n,(x_i,x_{i+1})}(f).
$$ 
\end{enumerate}
We call $L_G$ the number of refinement layers in the $hp$-quadrature.
\end{itemize}

For multivariate functions $\Phi(t)$ with $t \in \mathbb{R}^m$, we will indicate 
by a subscript $t_i$ the variable to which the quadrature rule is applied. Combining the quadrature rule for all variables, we obtain the tensor-product quadrature rule
\begin{align}
	Q_{n,t}(\Phi) := Q_{n,t_{1}} \circ  \dots \circ Q_{n,t_{m}}(\Phi),
\end{align}
where $Q_{n,t_{i}}$ denotes one of the 1D Gaussian quadrature rules defined above. We drop the subscript $t$, if we use the same quadrature rule in each variable of $\Phi$.

\subsection{Approximation of the linear form $l(\cdot)$}

We start with the linear form $l(v) = \skp{f,v}_{L^{2}(\Omega)}$, where we assume that $f$ is analytic. Thus, elementwise, standard Gaussian quadrature can approximate the linear form with exponential accuracy in the number of quadrature points used. We obtain the approximation
$$
\int_\Omega f v \; dx = \sum_{T \in \mathcal{T}}\int_T f v \; dx = \sum_{T \in \mathcal{T}}\big| T \big|\int_{(0,1)^d}\hat{f}_T \hat{v}_T\; dx \approx \sum_{T \in \mathcal{T}}\big| T \big|GL_{n}(\hat{f}_T \hat{v}_T).
$$

\subsection{Approximation of the bilinear form $a(\cdot,\cdot)$}

The approximation of the bilinear form $a(\cdot,\cdot)$ is more involved since we have to deal with multiple hyper-singular integrals. Using symmetry and dividing the integration domain $\mathbb{R}^{d}\times\mathbb{R}^{d}$ into the elements $T \in \mathcal{T}$ and the complementary set $\Omega^{c}$, leads to
\begin{align*}
	a(\varphi,\psi)= \frac{C(s)}{2} \Big( \sum\limits_{T_1,T_2 \in \mathcal{T}} I_{T_1,T_2}(\varphi,\psi) + 2  \sum\limits_{T_1 \in \mathcal{T}} I_{T_1,\Omega^{c}}(\varphi,\psi) \Big),
\end{align*}
where, for arbitrary sets $A,B \subset \mathbb{R}^{d}$, we define
\begin{align}\label{int_grund_def}
	I_{A,B}(\varphi,\psi) := \iint\limits_{A \times B} \dfrac{(\varphi(x)-\varphi(y))(\psi(x)-\psi(y))}{|x-y|^{d+2s}} \,dy\,dx.
\end{align}
First, we look at the combinations of elements inside $\Omega$ and present a technique to deal with all different cases that can occur.
\subsubsection{Evaluation of $I_{A,B}$ for elements $A$, $B \subset \Omega$}

Our goal is to employ a series of transformations such that the potential singularity at $x=y$ appears explicitly as a factored weight function $x^\beta y^\mu$ with some exponents $\beta,\mu \in \mathbb{R}^d$. This is due to the fact that terms of the form $(ax+by)^2$ are transformed to $x^2(a+by)^2$ using the Duffy transformation $(x,y) \mapsto (x,xy)$.
\\

\textbf{Step 1: Transform $T_1 \times T_2 \text{ to } \widehat{T} \times \widehat{T}$.} With the parameterization from Section~\ref{rechteck_parameterisierung}, we obtain
\begin{align}\label{quadratur_start}
	I_{T_1,T_2}(\varphi,\psi) = \big| T_1 \big| \, \big| T_2\big| \iint\limits_{\widehat{T}\times \widehat{T}} \dfrac{(\hat{\varphi}_{T_1}(\hat{x})-\hat{\varphi}_{T_2}(\hat{y}))(\hat{\psi}_{T_1}(\hat{x})-\hat{\psi}_{T_2}(\hat{y}))}{|v^{(0)}_{T_1}-v^{(0)} _{T_2}+ A_{T_1}\hat{x} - A_{T_2} \hat{y}  |^{d+2s}} \,d\hat{y}\,d\hat{x}.
\end{align}
Now, we have to distinguish the cases $k \ge 0$ where $\overline{T_1} \cap \overline{T_2} \neq \emptyset $ and $k = -1$ with $\overline{T_1} \cap \overline{T_2} = \emptyset $. 
To simplify the notation, we abbreviate the numerator by $ \mathcal{N}(\hat{x},\hat{y}) 
:= (\hat{\varphi}_{T_1}(\hat{x})-\hat{\varphi}_{T_2}(\hat{y}))(\hat{\psi}_{T_1}(\hat{x})-\hat{\psi}_{T_2}(\hat{y}))$. 
\ \\

\textbf{Step 2 for $\boldsymbol{k\ge 0}$: Separate the inner sums.} For $k \ge 0$, using the notation from Section~\ref{rechteck_parameterisierung}, the term $\mathcal{D}(\hat{x},\hat{y}) := |v^{(0)}_{T_1}-v^{(0)} _{T_2}+ A_{T_1}\hat{x} - A_{T_2} \hat{y}  |$ takes the form 
\begin{align}\label{zum_splitten}
	\mathcal{D}(\hat{x},\hat{y}) = \sqrt{\sum\limits_{j=1}^{k} (h^{(j)})^{2} (\hat{x}_{j}-\hat{y}_{j})^{2} + \sum\limits_{j=k+1}^{d} \big( h^{(j)}_{T_1} \hat{x}_{j} + h^{(j)}_{T_2} \hat{y}_{j} \big)^{2}  }.
\end{align}
Here, the first sum is empty for $k=0$ and the second sum is empty for $k=d$. For the singularities at $\hat{x} = \hat{y}$, we use a sequence of transformations $S_D[\hat{x}_j,\hat{y}_j]$ from Sec.~\ref{Duffy_transformationen} always combining the variables $\hat x_j, \hat y_j$. As each of these steps induces a splitting of the unit square into the triangles $A_1,A_2$, or in other words can be understood as a two-branch operation, we encode this  by employing a multi-index $\mathcal{J} \in \{1,2\}^{d}$, whose entry $\mathcal{J}_j$ indicates which of the sets $A_1,A_2$ is currently considered for the $j$-th coordinate pair $\hat x_j, \hat y_j$.
Thus, we can write $ \Phi_{\mathcal{J}}:= \Phi^{A_{\mathcal{J}_{1}}}_{\hat{x}_{1},\hat{y}_{1}} \circ \cdots \circ \Phi^{A_{\mathcal{J}_{d}}}_{\hat{x}_{d},\hat{y}_{d}} $ for the combined Duffy  transformations in one complete variable branch encoded in $\mathcal{J}$.

Employing the Duffy transformations for all variables and combinations of sets $A_1,A_2$ leads to
\begin{align*}
	I_{T_1,T_2} = \big| T_1 \big| \, \big| T_2\big| \sum\limits_{\mathcal{J} \in \{1,2\}^{d}} \iint\limits_{\widehat{T}\times\widehat{T}} \dfrac{\mathcal{N} \circ \Phi_{\mathcal{J}}(\hat{x},\hat{y}) }{|\mathcal{D}\circ \Phi_{\mathcal{J}}(\hat{x},\hat{y})|^{d+2s}} |\det D\Phi_{\mathcal{J}}| \,d\hat{y}\,d\hat{x}.
\end{align*}
The denominator can be written as
\begin{align}\label{fall_therm_splitting}
	|\mathcal{D}_{\mathcal{J}}(\hat{x},\hat{y})|^{2} := |\mathcal{D}\circ \Phi_{\mathcal{J}}(\hat{x},\hat{y})|^{2} = \sum\limits_{j=1}^{k} F_{j}(\hat{x}_{j}, \hat{y}_{j}) + \sum\limits_{j=k+1}^{d} G_{j}(\hat{x}_{j}, \hat{y}_{j})
\end{align}
with
\begin{align}\label{fall_therm}
	F_{j} := \begin{cases}
		(h^{(j)})^{2} \, \hat{x}_{j}^{2} (1-\hat{y}_{j})^{2} & \text{for }\mathcal{J}_{j}=1 \\
		(h^{(j)})^{2} \, \hat{y}_{j}^{2} (1-\hat{x}_{j})^{2} & \text{for }\mathcal{J}_{j}=2
	\end{cases}
	~~~\text{and}~~~ G_{j} := \begin{cases}
		\hat{x}_{j}^{2} (h^{(j)}_{T_1}+ h_{T_2}^{(j)}\hat{y}_{j})^{2} & \text{for }\mathcal{J}_{j}=1 \\
		\hat{y}_{j}^{2} (h^{(j)}_{T_1} \hat{x}_{j}+ h^{(j)}_{T_2} )^{2} & \text{for }\mathcal{J}_{j}=2
	\end{cases}.
\end{align}
For the determinant of the Jacobian $|\det D\Phi_{\mathcal{J}}| $, by induction, one obtains the explicit form
\begin{align}
	|\det D \Phi_{\mathcal{J}}| = \prod_{j=1}^d\hat{x}_j^{\mathcal{J}_j \text{mod} \, 2} \, \hat{y}_j^{1- \mathcal{J}_j \text{mod} \, 2 }.
\end{align}


\textbf{Step 2 for $\boldsymbol{k = -1}$: Separate the inner sums.} For separated elements $ \overline{T_1} \cap \overline{T_2} = \emptyset$, we recall that $k_0$ denotes the number of vertices such that $v_{T_1}^{(j)}-v_{T_1}^{(0)} \: = \: v_{T_2}^{(j)}-v_{T_2}^{(0)}  $ (in the sense of parallel vectors) for $j=1,\dots,k_0$.
Define the distance of $T_1,T_2$ in $i$-th direction by $\text{dist}_{i}  := |(v_{T_1}^{(0)})_{i}-(v_{T_2}^{(0)})_{i}|$ (note that this holds due to the assumption that our mesh is contained in the conforming rectangular mesh $\mathcal{T}^R$ of the box $B_R$) and set $\text{dist}_{max}:= \max_{i} (\text{dist}_{i})$. 
To simplify notation, we may assume using simple permutations in the parametrization that $A_{T_1}(:,i) $ and $A_{T_2}(:,i)$ are parallel to the $i$-th canonical unit vector in $\mathbb{R}^{d}$.

Similarly to \eqref{zum_splitten}, here, the denominator takes the form 
\begin{align*}
	\mathcal{D}(\hat{x},\hat{y}) = \sqrt{\sum\limits_{j=1}^{k_{0}}   (h^{(j)})^2 \big(\hat{x}_{j} - \hat{y}_{j} \big)^{2}  + \sum\limits_{j=k_{0}+1}^{d} \Big(\text{dist}_{j} + \big( h_{T_1}^{(j)} \hat{x}_{j} + h_{T_2}^{(j)} \hat{y}_{j} \big) \Big)^{2}   } \ge \text{dist}_{max} > 0,
\end{align*}
where we used the fact that $\text{dist}_{i} = 0$ for $i \le k_{0}$; otherwise $|v_{T_1}^{(0)}-v_{T_2}^{(0)}| = \text{dist}(T_1,T_2)$ could not hold while $v_{T_1}^{(i)}-v_{T_1}^{(0)} $ and $ v_{T_2}^{(i)}-v_{T_2}^{(0)} $ are parallel and oriented in the same direction.
Thus, in contrast to the case $k \ge 0$, the integrand in \eqref{quadratur_start} is formally smooth. However, the distance $ \text{dist}_{max} $ can be arbitrarily small relative to the element side lengths $h_{T_1}^{(i)}$ and $h_{T_2}^{(i)}$. Thus, we have to treat this case similarly to the case $k \ge 0$ and apply the transformations $S_{D}[x_{i},y_{i}]$ for $i=1,\dots,k_{0}$ successively. Here it suffices to apply until $k_{0}$ instead of $d$ and we use 
$ \Phi_{\mathcal{J}}:= \Phi^{A_{\mathcal{J}_{1}}}_{\hat{x}_{1},\hat{y}_{1}} \circ \cdots \circ \Phi^{A_{\mathcal{J}_{k_0}}}_{\hat{x}_{k_0},\hat{y}_{k_0}} $ to write the integral as a sum over all possible transformed triangles 
\begin{align}
	I_{T_1,T_2} = \big| T_1 \big| \, \big| T_2\big| \sum\limits_{\mathcal{J} \in \{1,2\}^{k_{0}} } \iint\limits_{\widehat{T}\times\widehat{T}} \dfrac{\mathcal{N} \circ \Phi_{\mathcal{J}}(\hat{x},\hat{y}) }{|\mathcal{D}\circ \Phi_{\mathcal{J}}(\hat{x},\hat{y})|^{d+2s}} |\det D\Phi_{\mathcal{J}}| \,d\hat{y}\,d\hat{x}.
\end{align}
Here, the denominator can be written as
\begin{align}\label{fall_therm_splitting2}
	|\mathcal{D}_{\mathcal{J}}(\hat{x},\hat{y})|^{2} := |\mathcal{D}\circ \Phi_{\mathcal{J}}(\hat{x},\hat{y})|^{2} = \sum\limits_{j=1}^{k_{0}} F_{j}(\hat{x}_{j}, \hat{y}_{j}) + \sum\limits_{j=k_{0}+1}^{d} \Big(\text{dist}_{j} + \big( h_{T_1}^{(j)} \hat{x}_{j} + h_{T_2}^{(j)} \hat{y}_{j} \big) \Big)^{2} 
\end{align}
with
\begin{align}\label{fall_therm2}
	 F_{j}(\hat{x}_{j}, \hat{y}_{j}) := \begin{cases}
			(h^{(j)})^2 \hat{x}^{2}_{j} (1- \hat{y}_{j})^{2} & \text{for }\mathcal{J}_{j}=1 \\
		(h^{(j)})^2  \hat{y}^{2}_{j} (1 - \hat{x}_{j})^{2} & \text{for }\mathcal{J}_{j}=2
	\end{cases}.
\end{align}

\ \\

\textbf{Step 3: Change of integration direction.} For future convenience, we transform the terms $F_{j}$ from \eqref{fall_therm} for $k\geq 0$ and $F_{j}$ from \eqref{fall_therm2} for $k=-1$ to the form $(h^{(j)})^{2} \, \hat{x}_{j}^{2} \hat{y}_{j}^{2}$. To that end, for fixed $\mathcal{J} \in \{1,2\}^d$, we introduce the change of direction transformation
\begin{align}
	R_{j}(\hat{x}_j) := \begin{cases}
		\hat{x}_j & \text{for } \mathcal{J}_{j}=1 \\
		1-\hat{x}_j & \text{for } \mathcal{J}_{j} =2
	\end{cases} 
\end{align}
and the transformation
\begin{align}
	R_{\mathcal{J}}(\hat{x},\hat{y}) :=
	\begin{cases}
		(R_{1}(\hat x_1),\dots,R_{k}(\hat x_k),\hat{x}_{k+1},\dots,\hat{x}_{d},R_{1}(1-\hat y_1),\dots,R_{k}(1-\hat y_k),\hat{y}_{k+1},\dots, \hat{y}_{d}) &\text{ for } k\geq 0 \\		
		(R_{1}(\hat x_1),\dots,R_{k_0}(\hat x_{k_0}),\hat{x}_{k_0+1},\dots,\hat{x}_{d},R_{1}(1-\hat y_1),\dots,R_{k_0}(1-\hat y_{k_0}),\hat{y}_{k_0+1},\dots, \hat{y}_{d}) &\text{ for } k = -1 
	\end{cases} .
\end{align}
This leads to
\begin{align}\label{start_feinsplitting}
	I_{T_1,T_2} = \big| T_1 \big| \, \big| T_2 \big| \sum\limits_{\mathcal{J} \in \{1,2\}^{d(k)}} \iint\limits_{\widehat{T}\times \widehat{T}} \dfrac{ \mathcal{N} \circ \Phi_{\mathcal{J}} \circ R_{\mathcal{J}}(\hat{x},\hat{y}) }{| \mathcal{D} \circ \Phi_{\mathcal{J}} \circ R_{\mathcal{J}}(\hat{x},\hat{y})|^{d+2s}}  |\det D\Phi_{\mathcal{J}}| \,d\hat{y}\,d\hat{x}
\end{align}
with  $d(k) = d$ for $k \ge 0$ and $d(k) = k_{0}$ for $k = -1$, where we used that  $|\det D R_{\mathcal{J}}| = 1$. The denominator can now be written as
\begin{align}\label{to_separate_original}
	|\mathcal{D} \circ \Phi_{\mathcal{J}} \circ R_{\mathcal{J}} (\hat{x},\hat{y})|^{2} :=
	\begin{cases}
		 \sum\limits_{j=1}^{k} (h^{(j)})^{2} \, \hat{x}_{j}^{2} \hat{y}_{j}^{2} + \sum\limits_{j=k+1}^{d} \begin{cases}
		\hat{x}_{j}^{2} (h^{(j)}_{T_1}+ h_{T_2}^{(j)}\hat{y}_{j})^{2} & \text{for }\mathcal{J}_{j}=1 \\
		\hat{y}_{j}^{2} (h^{(j)}_{T_1} \hat{x}_{j}+ h^{(j)}_{T_2} )^{2} & \text{for }\mathcal{J}_{j}=2
	\end{cases}
 &\text{for } k \ge 0 \\
		 \sum\limits_{j=1}^{k_{0}} (h^{(j)})^{2} \, \hat{x}_{j}^{2} \hat{y}_{j}^{2} + \sum\limits_{j=k_{0}+1}^{d} \Big(\text{dist}_{j} + \big( h_{T_1}^{(j)} \hat{x}_{j} + h_{T_2}^{(j)} \hat{y}_{j} \big) \Big)^{2} &\text{for } k = -1
	\end{cases}.
\end{align}
Introducing the notation $G_{j} := (h^{(j)})^{2} \, \hat{x}_{j}^{2} \hat{y}_{j}^{2}$ also for $j \le k$, we can rewrite the case $k \ge 0$ in \eqref{to_separate_original} in compact form
\begin{align}\label{to_separate}
	|\mathcal{D} \circ \Phi_{\mathcal{J}} \circ R_{\mathcal{J}}|^{2} = \sum\limits_{j=1}^{d} G_{j}.
\end{align}

\textbf{Definition of quadrature approximation for $\boldsymbol{k=-1}$.}
In this case, we approximate using tensor-product $hp$-refined Gauss-Legendre quadrature
\begin{align}\label{eq:defQuadKmone}
	\iint\limits_{\widehat{T}\times \widehat{T}} \underset{=: \mathcal{F}_{\mathcal{J}} }{\underbrace{
			\dfrac{\mathcal{N} \circ \Phi_{\mathcal{J}} \circ R_{\mathcal{J}} |\det D\Phi_{\mathcal{J}}|}{|\mathcal{D} \circ \Phi_{\mathcal{J}} \circ R_{\mathcal{J}}|^{d+2s} } }} \: d\hat{y}d\hat{x} 
			\approx G^{hp}_{L_G,n}  (\mathcal{F}_{\mathcal{J}}) =: Q^{n}_{\mathcal{J}}.
\end{align}
For the choice of the number $L_G$ of quadrature layers and the number $n$ of quadrature points per layer, we refer to Section~\ref{ch:implementation}.

Summing up, we obtain our quadrature approximation as 
\begin{align}\label{eq:quad_separated_pair}
	I_{T_1,T_2} \approx \big| T_1 \big| \, \big| T_2\big| \sum\limits_{\mathcal{J} \in \{1,2\}^{k_{0}} } Q^{n}_{\mathcal{J}} =: Q_{T_1,T_2}.
\end{align}

\begin{remark}
In the case that the mesh $\mathcal{T}$ is isotropic, 
standard Gaussian quadrature (i.e., $hp$-quadrature with a single layer) suffices here. 
\end{remark}

The next steps are only necessary for the cases $k \ge 0$. The main issue in this case is that the denominator given in \eqref{to_separate_original} can still be zero. In order to deal with this, we employ a sequence of Duffy transformations to separate variables in multiplicative fashion.

In order to explain the idea of the following step, we start with an example.

\begin{example}\label{ex:DuffyExample}
Consider a denominator of the form \eqref{to_separate_original}
$$
\mathcal{D}_{\mathcal{J}}(x,y) := x_1y_1 + x_2y_2 + x_3(1+y_3).
$$
Our goal is to write $\mathcal{D}_{\mathcal{J}}$ as a product of monomials in $x_i,y_i$, $i=1,2,3$, and a function that is uniformly bounded away from zero. 
This is accomplished by carrying out a sequence of Duffy transformations. Employing $\Phi_{x_{1},x_{2}} = \Phi^{A_1}_{x_{1},x_{2}}$, we obtain 
$$
\mathcal{D}_{\mathcal{J}}\circ \Phi_{x_{1},x_{2}} (x,y) := x_1(y_1 + x_2y_2) + x_3(1+y_3),
$$
which does not have the desired form yet. Thus, we employ $\Phi_{x_{3},x_{1}}=\Phi^{A_2}_{x_{1},x_{3}}$ to get 
$$
\mathcal{D}_{\mathcal{J}}\circ \Phi_{x_{1},x_{2}} \circ \Phi_{x_{3},x_{1}} (x,y) := x_3(x_1(y_1 + x_2y_2) + (1+y_3)),
$$
which now has the form $x_3 g(x,y)$ with $g(x,y) \geq 1 >0$ on $\widehat{T} \times \widehat{T}$, and the corresponding integral can be treated with Gauss-Jacobi quadrature. 

We note that:
\begin{itemize}
\item there are many different combinations of Duffy transformations that lead to denominators of the desired form, e.g., in the first step, we could have used the Duffy transformation $\Phi^{A_2}_{x_{2},y_{1}}$ as well and then $\Phi^{A_1}_{x_{3},y_{1}}$ in the subsequent step;

\item not all combinations of variables by means of Duffy transformations make sense in this context, e.g., a transformation combining $x_1$ and $y_3$ in the first step or a transformation combining $x_2$ and $x_3$ in the second step does not help in obtaining the sought multiplicative structure;

\item each time a Duffy transformation is employed to an integral, we at first have to split the integral into $A_1,A_2$ and then proceed onwards. Thus, each step introduces additional integrals with different combinations of variables that have to be treated with Duffy transformations. In the case here, one also has to consider $\mathcal{D}_{\mathcal{J}}\circ \Phi_{x_{2},x_{1}} (x,y) := x_2(x_1y_1 + y_2) + x_3(1+y_3)$ in the first transformation and thus use a Duffy transformation combining $x_2,x_3$ in the next step. 
\end{itemize}
\end{example}

The previous example motivates the following notation of defining a sequence of suitable transformations to separate a variable in the denominator done in the next step.
\bigskip

\textbf{Step 4 for $\boldsymbol{k\ge 0}$: Separate a variable from the denominator.}
For fixed $\mathcal{J}  \in \{1,2\}^{d}$, we define 
\begin{align*}
z_j := \begin{cases} \hat{x}_j  &\text{for } \mathcal{J}_{j} = 1 \\  \hat{y}_j  &\text{for } \mathcal{J}_{j} = 2\end{cases},
\end{align*}
which ensures that each $z_j$ corresponds to a variable that is multiplicatively separated in one term in the sum in \eqref{to_separate_original}. 

As motivated by the previous example, not all combinations of Duffy transformations make sense. In order to formally define that, we introduce the following binary tree structure. The idea is that in step $\ell$, the variable $z_\ell$ gets only combined with the dominant variable $z_j$ for some index $j=1,\dots,\ell -1$ from the previous Duffy transformation.

More precisely, we define a tree $\mathbb{T}$ with empty root (at level 0) and $\operatorname*{depth}(\mathbb{T})=d-1$ such that each node $\tau \in \mathbb{T}$ with $\operatorname*{level}(\tau) = \ell$  is a matrix $\mathbb{N}^{\ell \times 2}$ defined recursively via
\begin{align}\label{eq:tree}
\operatorname*{sons}(\tau):= \Big\{ 
\begin{pmatrix}
\multicolumn{2}{c}{\tau} \\
\tau_{\ell1} & \ell+2
\end{pmatrix},
\begin{pmatrix}
\multicolumn{2}{c}{\tau} \\
\ell+2 & \tau_{\ell1} 
\end{pmatrix}
	\Big\} \subset \mathbb{N}^{(\ell+1) \times 2},
\end{align}
where we set $\tau_{01}:= 1$.

A leaf of $\mathbb{T}$ induces a \emph{sequence of admissible Duffy transformations} encoded recursively row wise with $\Phi^{\operatorname*{root}(\mathbb{T})} = \operatorname*{Id}$ and for $\tau \in \mathbb{T}$ with $\operatorname*{level}(\tau) = \ell$ and $\operatorname*{sons}(\tau) := \{\tau_1,\tau_2\}$ as follows
\begin{align}\label{eq:DuffySons}
\Phi^{\tau_1} &:= \Phi^{\tau} \circ \Phi_{z_{\tau_{\ell1}},z_{\ell+2}} \quad \text{for } \tau_1= \begin{pmatrix}
\multicolumn{2}{c}{\tau} \\
\tau_{\ell1} & \ell+2
\end{pmatrix}, \\
\Phi^{\tau_2} &:= \Phi^{\tau} \circ \Phi_{z_{\ell+2},z_{\tau_{\ell1}}} \quad \text{for } \tau_2=\begin{pmatrix}
\multicolumn{2}{c}{\tau} \\
\ell+2 & \tau_{\ell1} 
\end{pmatrix}.
\end{align}
In other words, $\tau_1$ and $\tau_2$ apply the Duffy transformations combining variables $z_{\tau_{\ell1}}$ and $z_{\ell+2}$ and the smaller/bigger number in the first column decides whether $\Phi_{z_{\tau_{\ell1},z_{\ell+2}}}$ or $\Phi_{z_{\ell+2},z_{\tau_{\ell1}}}$ is applied.  
\bigskip

The following example illustrates the notation applied to the previously considered Example~\ref{ex:DuffyExample}.

\begin{example}\label{ex:tree}
For the denominator of Example~\ref{ex:DuffyExample} and $\mathcal{J} = (1,1,1)$, we obtain $z = (x_1,x_2,x_3)$ and the binary tree 
\begin{center}
\begin{tikzpicture}[
  level 1/.style={sibling distance=4cm},
  level 2/.style={sibling distance=2cm}
]
\node {$(\;)$}
  child { node {$\begin{pmatrix} 1 & 2\end{pmatrix}$}
    child { node {$\begin{pmatrix} 1 & 2\\ 1 & 3 \end{pmatrix}$} }
    child { node {$\begin{pmatrix} 1 & 2\\ 3 & 1 \end{pmatrix}$} }
  }
  child { node {$\begin{pmatrix} 2 & 1 \end{pmatrix}$}
    child { node {$\begin{pmatrix} 2 & 1\\ 2 & 3 \end{pmatrix}$} }
    child { node {$\begin{pmatrix} 2 & 1\\ 3 & 2 \end{pmatrix}$} }
  };
\end{tikzpicture}
\end{center}
The leaves encode the sequence of Duffy transformations
\begin{align*}
\begin{pmatrix} 1 & 2\\ 1 & 3 \end{pmatrix}: \;\Phi_{x_1,x_2}\circ\Phi_{x_1,x_3}, \qquad \begin{pmatrix} 1 & 2\\ 3 & 1 \end{pmatrix}: \; \Phi_{x_1,x_2}\circ\Phi_{x_3,x_1}, \\
\begin{pmatrix} 2 & 1\\ 2 & 3 \end{pmatrix}: \;\Phi_{x_2,x_1}\circ\Phi_{x_2,x_3}, \qquad \begin{pmatrix} 2 & 1\\ 3 & 2 \end{pmatrix}: \; \Phi_{x_2,x_1}\circ\Phi_{x_3,x_2}.
\end{align*}
\end{example}

For fixed $\mathcal{J} \in \{1,2\}^{d}$, we aim to transform the integral
\begin{align}
	I_{\mathcal{J}} := \iint\limits_{\widehat{T}\times \widehat{T}} \mathcal{F}_{\mathcal{J}}(\hat x,\hat y)\,d\hat{y}\,d\hat{x}
\end{align}
of the sum \eqref{start_feinsplitting} with integrand $\mathcal{F}_{\mathcal{J}}$ defined in \eqref{eq:defQuadKmone} to multiplicatively separate a variable in the denominator. To achieve that, we employ the introduced binary tree structure to write
\begin{align*}
I_{\mathcal{J}} = \sum_{\tau \in \operatorname*{leaves}(\mathbb{T})} \iint\limits_{\widehat{T}\times \widehat{T}}
\underset{=: \mathcal{F}_{\mathcal{J}}^\tau }{\underbrace{
			\mathcal{F}_{\mathcal{J}}\circ \Phi^\tau |\det D \Phi^\tau| }}
\,d\hat{y}\,d\hat{x} =:  \sum_{\tau \in \operatorname*{leaves}(\mathbb{T})} I_{\mathcal{J},\tau},
\end{align*} 
i.e., we split each integral $I_{\mathcal{J}}$ into further branch integrals $I_{\mathcal{J},\tau}$ fully determined by all leaves $\tau \in \operatorname*{leaves}(\mathbb{T})$.

It remains to provide more explicit formulas for both $\mathcal{F}_{\mathcal{J}}\circ \Phi^\tau$ and $|\det D \Phi^\tau|$. 

We start with some essential notation.
For each $\tau \in \mathbb{T}$ with $\operatorname*{level}(\tau) = \ell$, the first column of $\tau(:,1)$ contains all necessary information for the explicit formulas. Defining $\alpha^\tau := [1;\tau(:,1)]$ as the first column of the matrix $\tau$ appended to 1, we recall the notation $\operatorname*{unique}(\alpha^\tau)$
as set of uniquely appearing numbers in the vector $\alpha^\tau$. This induces two vectors
\begin{subequations}\label{eq:vector_notation}
\begin{align}
b \in \mathbb{N}^M, &\quad b_j \in \operatorname*{unique}(\alpha^\tau): b_1 < b_2 < \dots < b_M,\\
\nu \in \mathbb{N}^M, &\quad \nu_j := \#\{r: \alpha^\tau_r = b_j\},   
\end{align}
\end{subequations}
where $b$ contains the sorted, unique elements in $[1;\tau(:,1)]$ and $\nu$ contains their multiplicity of appearance. 
Thus, apart from possibly $j=1$, the variable $z_{b_j}$ appeared in exactly $\nu_j$ Duffy transformations of the form $\Phi_{z_{b_j},\bullet}$.

\underline{Explicit form of the denominator:} Consider the term $\mathcal{D}_{\mathcal{J}}^\tau:=\mathcal{D} \circ \Phi_{\mathcal{J}} \circ R_{\mathcal{J}} \circ \Phi^\tau$ for $\tau \in \mathbb{T}$. 

We recall $z_j = \begin{cases} \hat{x}_j  &\text{for } \mathcal{J}_{j} = 1 \\  \hat{y}_j  &\text{for } \mathcal{J}_{j} = 2\end{cases}$ and define $\zeta_j := \begin{cases} \hat{y}_j  &\text{for } \mathcal{J}_{j} = 1 \\  \hat{x}_j  &\text{for } \mathcal{J}_{j} = 2\end{cases}$.
With \eqref{to_separate}, we obtain 
\begin{align*}
|\mathcal{D}_{\mathcal{J}}^\tau|^{2} = \sum\limits_{j=1}^{d} G_j\circ \Phi^\tau, \quad  G_j := \begin{cases}
		 (h^{(j)})^{2} \, z_{j}^{2} \zeta_j^{2} & \text{for } j\leq k \\
		z_{j}^{2} (h^{(j)}_{T_{\mathcal{J}_j}}+ h_{T_{\mathcal{J}_j mod 2 +1}}^{(j)}\zeta_{j})^{2} & \text{for } j>k
	\end{cases}.
\end{align*}
We note that 1 has been appended to the vector in \eqref{eq:vector_notation} to account for the observation that the term $G_1$ has already the separated variable $z_1$.

By induction, we prove for $\tau \in \mathbb{T}$ with $\operatorname{level}(\tau) = \ell > 0 $ the representation
\begin{align}\label{teil_getrennt}
	|\mathcal{D}_{\mathcal{J}}^{\tau}|^{2} = \sum\limits_{j=1}^{M} \bigg( \prod\limits_{k=j}^{M} z_{b_{k}}^2 \bigg) \bigg(G_{b_{j}}/z_{b_{j}}^2 + \sum\limits_{i=2}^{\nu_{j}} G_{b_{j} + i-1} \bigg) + \sum\limits_{j=\ell+2}^{d} G_j.
\end{align}
Starting at level $\ell = 1$, there are only two choices for $\tau$: $\tau_1 = (1 \; \; 2)$ and $\tau_2 = (2 \; \; 1)$. Applying $\Phi^{\tau_1}$ allows one to factorize out $z_1^2$ from the first two terms $G_1$ and $G_2$, while the other summands are untouched (see also Example~\ref{ex:DuffyExample}) and with $M =1, ~ b = (1), ~\nu = (2)$ we obtain representation \eqref{teil_getrennt}
\begin{align*}
|\mathcal{D}_{\mathcal{J}}^{\tau_1}|^{2} &= \sum\limits_{j=1}^{d}  G_j\circ \Phi^{\tau_1} = z_1^2 (G_1/z_1^2+G_2) +  \sum\limits_{j=3}^{d}  G_j \\
&= \sum\limits_{j=1}^{M} \bigg( \prod\limits_{k=j}^{M} z_{b_{k}}^2 \bigg) \bigg(G_{b_{j}}/z_{b_{j}}^2 + \sum\limits_{i=2}^{\nu_{j}} G_{b_{j} + i-1} \bigg) +  \sum\limits_{j=3}^{d}  G_j
=: G_{\tau_{11}}^{\tau_1}  +  \sum\limits_{j=3}^{d}  G_j^{\tau_1}.
\end{align*}

Similarly, applying $\Phi^{\tau_2}$, where $\tau_2 = (2\;\; 1)$ with $M =2, ~ b = (1,2), ~ \nu = (1,1)$ also leads to 
\begin{align*}
|\mathcal{D}_{\mathcal{J}}^{\tau_2}|^{2} &= \sum\limits_{j=1}^{d}  G_j\circ \Phi^{\tau_2} = z_2^2 (G_1+G_2/z_2^2) +  \sum\limits_{j=3}^{d}  G_j \\
&= \sum\limits_{j=1}^{M} \bigg( \prod\limits_{k=j}^{M} z_{b_{k}}^2 \bigg) \bigg(G_{b_{j}}/z_{b_{j}}^2 + \sum\limits_{i=2}^{\nu_{j}} G_{b_{j} + i-1} \bigg) +  \sum\limits_{j=3}^{d}  G_j
=: G_{\tau_{11}}^{\tau_2}  +  \sum\limits_{j=3}^{d}  G^{\tau_2}_j.
\end{align*}

Now, we can iterate, and for any $\tau \in \mathbb{T}$ with $\operatorname{level}(\tau) = \ell+1$ and its parent node $\sigma$ on level $\ell$, there holds 
\begin{align*}
|\mathcal{D}_{\mathcal{J}}^{\tau}|^{2}&= |\mathcal{D}_{\mathcal{J}}^{\sigma}\circ \Phi_{z_{\tau_{\ell+1,1}},z_{\tau_{\ell+1,2}}}|^{2} = z_{\tau_{\ell+1,1}}^2 (G^{\sigma}_{\tau_{\ell+1,1}}/z_{{\tau_{\ell+1,1}}}^2+G^\sigma_{{\tau_{\ell+1,2}}}) +  \sum\limits_{j=\ell+3}^{d}  G_j^\sigma.
\end{align*}
If $\tau_{\ell+1,1} = \tau_{\ell,1}$ then the updated $M$ and $b$ remain the same and only $\nu(M)$ increases by 1. Otherwise, if $\tau_{\ell+1,1} \neq \tau_{\ell,1}$ then the updated vector size $M$ increases by 1 by appending the value $\tau_{\ell+1,1}$ to $b$ and appending $1$ to $\nu$.

Thus, for any $\tau \in \mathbb{T}$ with $\operatorname{level}(\tau) = \ell+1$, we obtain a representation (with updated $b,\nu$) of the first term as
\begin{align}
	|\mathcal{D}_{\mathcal{J}}^{\tau}|^{2} = \sum\limits_{j=1}^{M} \bigg( \prod\limits_{k=j}^{M} z_{b_{k}}^2 \bigg) \bigg(G_{b_{j}}/z_{b_{j}}^2 + \sum\limits_{i=2}^{\nu_{j}} G_{b_{j} + i-1} \bigg) + \sum\limits_{j=\ell+3}^{d} G_j,
\end{align}
which finishes the proof of the representation \eqref{teil_getrennt}.

For a leaf $\tau \in \operatorname*{leaves}(\mathbb{T})$ there holds $\operatorname*{level}(\tau) = d-1$ and therefore the transformation brings  $|\mathcal{D}_{\mathcal{J}}^{\tau}|^{2}$ into a form where the last sum on the right hand side of \eqref{teil_getrennt} is empty, which gives
\begin{align}\label{summe_eine_var_getrennt}
	|\mathcal{D}_{\mathcal{J}}^{\tau}|^{2} := \sum\limits_{j=1}^{M} \bigg( \prod\limits_{k=j}^{M} z_{b_{k}}^2 \bigg) \bigg(G_{b_{j}}/z_{b_{j}}^2 + \sum\limits_{i=2}^{\nu_{j}} G_{b_{j} + i-1} \bigg).
\end{align} 
Here, the variable $z_{b_{M}}$ appears in every term of the sum and thus, we can factor out $z_{b_{M}}^2$ to obtain a denominator of the desired form.
Consequently, we can also write 
\begin{align}\label{summe_eine_var_getrennt_2}
	|\mathcal{D}_{\mathcal{J}}^{\tau}|^{2} = z_{b_{M}}^2\sum\limits_{j=1}^{M}\bigg(  \prod\limits_{k=j}^{M-1} z_{b_{k}}^2\bigg) \bigg{[} G_{b_{j}}/z_{b_{j}}^2 +\sum\limits_{i=2}^{\nu_{j}} G_{b_{j} + i-1} \bigg{]} , 
\end{align} 
and the term in square brackets is a polynomial in $(z,\zeta) \in \mathbb{R}^{2d}$.
\bigskip

\underline{Explicit form of the determinant of the Jacobian of $\Phi^\tau$.} The notation of the tree $\mathbb{T}$ directly provides a formula for that, as, by definition, we have for $\tau \in \mathbb{T}$ and sons $\tau_1,\tau_2$ as in \eqref{eq:DuffySons} that
\begin{align*} 
|\det D \Phi^{\tau_1}| =  |\det D \Phi^{\tau}\circ \Phi_{z_{\tau_{\ell1},z_{\ell+2}}}| \cdot z_{\tau_{\ell1}}\quad \text{ as well as } \quad  |\det D \Phi^{\tau_2}| =  |\det D \Phi^{\tau}\circ \Phi_{z_{\ell+2},z_{\tau_{\ell1}}}|\cdot z_{\ell+2}.
\end{align*}
In the first case, we have $|\det D \Phi^{\tau}\circ \Phi_{z_{\tau_{\ell1},z_{\ell+2}}}| = |\det D \Phi^{\tau}|$ as the Duffy transformation $(z_{\tau_{\ell1}},z_{\ell+2}) \mapsto (z_{\tau_{\ell1}},z_{\tau_{\ell1}} z_{\ell+2}) $ is employed. In the second case, however, as here the  Duffy transformation $(z_{\tau_{\ell1}},z_{\ell+2}) \mapsto (z_{\tau_{\ell1}}z_{\ell+2},z_{\ell+2}) $ is employed, the determinant of the Jacobian of the previous transformations induces additional monomial factors $z_{\ell+2}$ depending on how often the term $z_{\tau_{\ell1}}$ appeared in $|\det D \Phi^{\tau}|$ previously, which is exactly $\ell$-times. Consequently, we obtain that $|\det D \Phi^{\tau}\circ \Phi_{z_{\ell+2},z_{\tau_{\ell1}}}| = |\det D \Phi^{\tau}| \cdot z_{\ell+2}^{\ell}$.

Using notation \eqref{eq:vector_notation} together with the observation that the appended 1 does not correspond to an applied Duffy transformation, this directly, by induction, leads to the explicit form for each leaf $\tau \in \operatorname*{leaves}(\mathbb{T})$ as
\begin{align}\label{Determinante_explizit}
	|\det D \Phi^{\tau}| = z_{b_1}^{\nu_1-1} z_{b_2}^{\nu_1-1+\nu_2}\dots z_{b_M}^{\sum_{j=1}^M \nu_j-1} =   \prod_{i=1}^M z_{b_i}^{\sum_{j=1}^{i}\nu_j-1}.
\end{align}
We also note that, by definition of $\nu$, we have that $\sum_{j=1}^M \nu_j = d$ and thus the last factor in the product has the form $z_{b_M}^{d-1}$.



\begin{example}
For the leaves  in Example~\ref{ex:tree}, we obtain with the previous notation
\begin{align*}
\begin{pmatrix} 1 & 2\\ 1 & 3 \end{pmatrix}: \; b=(1), \nu=(3), |\det D \Phi^{\tau}| = z_1^2  \qquad \begin{pmatrix} 1 & 2\\ 3 & 1 \end{pmatrix}: \; b=(1,3), \nu=(2,1), |\det D \Phi^{\tau}| = z_1z_3^2, \\
\begin{pmatrix} 2 & 1\\ 2 & 3 \end{pmatrix}: \; b=(1,2), \nu=(1,2), |\det D \Phi^{\tau}| = z_2^2 \qquad \begin{pmatrix} 2 & 1\\ 3 & 2 \end{pmatrix}: \; b=(1,2,3), \nu=(1,1,1), |\det D \Phi^{\tau}| = z_2z_3^2,
\end{align*}
which fits with the determinants of the corresponding consecutively applied Duffy transformations.
\end{example}

We continue with a representation of $\mathcal{F}_{\mathcal{J}}\circ \Phi^\tau$ for the integrand $\mathcal{F}_{\mathcal{J}}=\dfrac{\mathcal{N} \circ \Phi_{\mathcal{J}} \circ R_{\mathcal{J}}}{|\mathcal{D} \circ \Phi_{\mathcal{J}} \circ R_{\mathcal{J}}|^{d+2s} } |\det D\Phi_{\mathcal{J}}|$, where we have yet to treat the numerator and the determinant.
\medskip

\underline{Transformation of the previous determinant:}
We now consider the term $|\det D\Phi_{\mathcal{J}}| \circ \Phi^{\tau}$. By definition of $z_j$, we obtain $|\det D\Phi_{\mathcal{J}}| = \prod_{j=1}^d z_j$. As before, we can proceed recursively through the sequence of Duffy transformations, where each transformation only affects one term in the product in  $|\det D\Phi_{\mathcal{J}}|$. Thus, exactly as in \eqref{Determinante_explizit}, we obtain  
\begin{align*}
|\det D\Phi_{\mathcal{J}}| \circ \Phi^{\tau} = \Big(\prod_{j=1}^d z_j\Big) \cdot  \prod_{i=1}^M z_{b_i}^{\sum_{j=1}^{i}\nu_j-1}.
\end{align*}

\underline{Form of the numerator:}
For the numerator, we note that $\mathcal{N}_{\mathcal{J}}^\tau:= \mathcal{N} \circ \Phi_{\mathcal{J}} \circ R_{\mathcal{J}} \circ \Phi^{\tau}$ is a polynomial because all appearing transformations and  $ \mathcal{N}(\hat{x},\hat{y}) = (\hat{\varphi}_{T_1}(\hat{x})-\hat{\varphi}_{T_2}(\hat{y}))(\hat{\psi}_{T_1}(\hat{x})-\hat{\psi}_{T_2}(\hat{y}))$ are polynomials. Since $\varphi \in S_{0}^{p,1}(\mathcal{T})$ is a piecewise continuous polynomial, the roots $\hat{x}, \, \hat{y}$ of $\mathcal{D}$ (which are $\hat{x}_{i}=\hat{y}_{i}$ for $1\le i \le k$ and $\hat{x}_{i}=\hat{y}_{i}=0$ for $k+1 \le i \le d$) are a subset of the roots of $\hat{\varphi}_{T_1}(\hat{x})-\hat{\varphi}_{T_2}(\hat{y})$ and the same holds true for $\hat{\psi}_{T_1}(\hat{x})-\hat{\psi}_{T_2}(\hat{y})$. It follows that $\mathcal{N}_{\mathcal{J}}^\tau$ vanishes at the roots of $\mathcal{D}_{\mathcal{J}}^\tau$. By the fundamental theorem of algebra, we now obtain the form
\begin{align}\label{splitting_variable_nenner}
	\mathcal{N}_{\mathcal{J}}^\tau = z_{b_{M}}^2 \, q_{\mathcal{J}}^\tau(\hat{x},\hat{y})
\end{align}
with a polynomial $q_{\mathcal{J}}^\tau$, where $z_{b_{M}}$ is the separated variable in $\mathcal{D}_{\mathcal{J}}^\tau$. 

Summarizing, Step~4 leads to 
\begin{align}\label{step4_ende}
	I_{T_1,T_2} = \big| T_1 \big| \, \big| T_2\big| \sum\limits_{\mathcal{J} \in \{1,2\}^{d} } \sum_{\tau \in \operatorname*{leaves}(\mathbb{T})} I_{\mathcal{J},\tau}
\end{align}
and each integral $ I_{\mathcal{J},\tau}$ has one variable multiplicatively separated in the numerator and denominator.
\bigskip

Again, we consider a simple example to motivate the following step.

\begin{example}\label{ex:DuffyExample2}
Consider a denominator of the form
$$
\mathcal{D}_{\mathcal{J}}(x,y) := x_1y_1 + x_2y_2 + x_3y_3
$$
 and $\mathcal{J} = (1,1,1)$, which gives $z = (x_1,x_2,x_3)$.
We take the sequence of Duffy transformation described by $\tau = \begin{pmatrix} 1 & 2 \\ 1 & 3 \end{pmatrix}$. Then, the transformation of Step~4 leads to a denominator of the form 
$$
\mathcal{D}_{\mathcal{J}}^\tau = x_1(y_1+x_2y_2 + x_3y_3) = x_1 g(x,y).
$$
While $x_1$ is multiplicatively separated, this is still not in the desired form as the function $g(x,y)$ is not bounded away from 0 and thus the integrand is still singular. In order to deal with that, we have to apply additional Duffy transformations.
\end{example}
\bigskip

\textbf{Step 5 for $\boldsymbol{k\ge 0}$: Termination or repetition.} Taking a closer look at the denominator, we note that each term in \eqref{summe_eine_var_getrennt_2} is non-negative. Thus, we can estimate
\begin{align}\label{eq:DLowerBound}
	|\mathcal{D}_{\mathcal{J}}^\tau|^{2} = z_{b_{M}}^{2} \sum\limits_{j=1}^{M} \bigg( \textstyle\prod\limits_{k=j}^{M-1} z_{b_{k}}^{2} \bigg) \big(G_{b_{j}}/z_{b_{j}}^{2} + \textstyle\sum\limits_{i=2}^{\nu_{j}} G_{b_{j} + i-1} \big) 
	\ge z_{b_{M}}^{2} G_{b_{M}}/z_{b_{M}}^{2}.
\end{align}
Now, as seen in Examples~\ref{ex:DuffyExample} and~\ref{ex:DuffyExample2}, we have two possible cases, namely, the denominator is either uniformly bounded from below or can still be zero. Looking at the term $G_{b_{M}}$ in the previous estimate, we see that the first case appears if $b_{M} > k$ (recall that $b_M$ denotes the index of the variable separated in the last Duffy transformation of the previous step). We thus distinguish two cases. 
\medskip

\textbf{Termination for $\boldsymbol{b_M > k}$ and definition of quadrature approximation.}
In this case, by definition of $G_{b_{M}}$, we have 
\begin{align*}
G_{b_{M}}/ z_{b_{M}}^{2} \geq \big(h_{T_{\mathcal{J}_{b_M}}}^{(b_M)}\big)^{2} > 0,
\end{align*}
where we recall that $h_{T_{\mathcal{J}_{b_M}}}^{(b_M)}$ is one of the side lengths of one of the rectangles $T_1$ or $T_2$.
Thus, with \eqref{eq:DLowerBound}, we obtain  that $|\mathcal{D}_{\mathcal{J}}^\tau|^{2} / z_{b_{M}}^{2}$ is strictly bounded away from zero or, in other words, we can write
\begin{align*}
\frac{1}{|\mathcal{D}_{\mathcal{J}}^\tau|^{d+2s}} = z_{b_{M}}^{-d-2s}\frac{z_{b_{M}}^{d+2s}}{|\mathcal{D}_{\mathcal{J}}^\tau|^{d+2s}} = z_{b_{M}}^{-d-2s} g_{\mathcal{J}}^\tau(\hat x, \hat y)
\end{align*}
with a bounded, smooth function $g_{\mathcal{J}}^\tau$. Now, we can combine the factor $z_{b_{M}}^{-d-2s}$ with the factor $z_{b_{M}}^{2}$ from the numerator $\mathcal{N}_{\mathcal{J}}^\tau = z_{b_{M}}^{2}q_{\mathcal{J}}^\tau$ and $z_{b_{M}}^{d-1}$ of the Jacobian (see \eqref{Determinante_explizit} with $\sum_{j=1}^{M}\nu_{j} = d$)
to write  
\begin{align}
	I_{\mathcal{J},\tau} &= \iint\limits_{\widehat{T}\times \widehat{T}}\mathcal{F}_{\mathcal{J}}^\tau (\hat x,\hat y)\; d\hat{y}d\hat{x} = \iint\limits_{\widehat{T}\times \widehat{T}} \dfrac{\mathcal{F}_{\mathcal{J}}^\tau }{z_{b_{M}}^{1-2s}} z_{b_{M}}^{1-2s}\: d\hat{y}d\hat{x} 
\end{align}
and the function $\dfrac{\mathcal{F}_{\mathcal{J}}^\tau}{z_{b_{M}}^{1-2s}}$ is bounded and smooth in $\widehat{T} \times \widehat{T}$.

We thus employ a Gauss-Jacobi quadrature rule in $z_{b_{M}}$-direction.
 In the other directions, in principle, classical Gaussian quadrature can be employed. However, the performance of Gaussian quadrature is heavily dependent on the size of the denominator, or, more specifically, on the aspect ratio between $h_{T_{\mathcal{J}_{b_M}}}^{(b_M)}>0$ and the other terms in the sum \eqref{eq:DLowerBound}. In order to compensate for that, we employ composite Gaussian $hp$-quadrature to obtain an approximation with suitable accuracy. For more details on that as well as a concrete choice of layers $L_G$ in the $hp$-quadrature, we refer to Section~\ref{Quadrature_parameters} and  the theoretical quadrature analysis in our follow-up work \cite{BFMfuture}.
The approximation for the integral $I_{\mathcal{J},\tau}$ now  reads
\begin{align}\label{quadrature_guter_fall}
	I_{\mathcal{J},\tau} = \iint\limits_{\widehat{T}\times \widehat{T}} \dfrac{\mathcal{F}_{\mathcal{J}}^\tau}{z_{b_{M}}^{1-2s}} z_{b_{M}}^{1-2s}\: d\hat{y}d\hat{x}  \approx GJ_{n,z_{b_{M}}}^{0,1-2s} \circ G^{hp}_{L_G,n,(\hat{x},\hat{y})\setminus z_{b_{M}}} (\mathcal{F}_{\mathcal{J}}^\tau  / z_{b_{M}}^{1-2s}) =: Q^{n}_{\mathcal{J},\tau},
\end{align}
where the $(2d-1)$-tuple $(\hat{x},\hat{y})\setminus z_{b_{M}}$ denotes the vector $ (\hat{x},\hat{y})$ without the element $z_{b_{M}}$, i.e., $hp$-quadrature is employed in all variables but $z_{b_{M}}$ with a bounded and smooth integrand.
\medskip

\textbf{Repetition for $\boldsymbol{b_M \leq k}$.}
In this case, as illustrated in Example~\ref{ex:DuffyExample2}, the remainder in the denominator may still vanish. To handle this situation, we repeat Step~4 sufficiently often, each time with respect to a suitable choice of variables.

To this end, it is not necessary to restart the procedure at the root of the tree $\mathbb{T}$. Instead, starting from the leaf $\tau$, we may backtrack through the tree until we reach a parent node in which a different index appears in the first column, i.e., a different variable has been multiplicatively separated by a Duffy transformation at some level $\ell$. We then restart the procedure at level $\ell$, replacing the separated variable by its counterpart, e.g., $x_j$ by $y_j$.
We illustrate this backtracking procedure by continuing Example~\ref{ex:DuffyExample2}.

\begin{example}\label{ex:DuffyExample3}
Let $z = (x_1,x_2,x_3)$. After applying $\Phi^\tau$ with
$\tau = \begin{pmatrix} 1 & 2 \\ 1 & 3 \end{pmatrix},
$
the denominator still had the undesired form
\[
\mathcal{D}_{\mathcal{J}}^\tau
= x_1(y_1+x_2y_2+x_3y_3).
\]
We therefore backtrack through the tree all the way to the root, since the first column $\tau(:,1)$ does not change along this branch, and restart the procedure with the new variables
\[
z = (y_1,x_2,x_3).
\]
In this repetition step, the subtree $\mathbb{T}^{[2]}_\tau = \mathbb{T}$ is the full tree. This splits the integral corresponding to the leaf $\tau$ into new integrals, where each integral is represented by a leaf of the new tree $\mathbb{T}^{[2]}_\tau$.

For the leaf
\[
\tau^{[2]} =
\begin{pmatrix} 1 & 2 \\ 1 & 3 \end{pmatrix},
\]
one obtains a denominator of the form
\[
\mathcal{D}_{\mathcal{J}}^{\tau^{[2]}}
= x_1y_1(1+x_2y_2+x_3y_3),
\]
which has the desired properties.
For other leaves such as
\[
\tau^{[2]} =
\begin{pmatrix} 1 & 2 \\ 3 & 1 \end{pmatrix},
\]
however, one obtains
\[
\mathcal{D}_{\mathcal{J}}^{\tau^{[2]}}
= x_1x_3\bigl(y_1(1+x_2y_2)+y_3\bigr),
\]
where the term in brackets may still vanish. To determine the root of the next subtree, we inspect the first column $\tau^{[2]}(:,1)$ from bottom to top until the entry $3$ changes for the first time to a different value. Thus, we backtrack to the new root
\[
\tau_0^{[3]} :=
\begin{pmatrix} 1 & 2 \end{pmatrix},
\]
and perform another repetition step with new variable
\[
z = (y_1,x_2,y_3).
\]
The corresponding subtree $\mathbb{T}^{[3]}_{\tau^{[2]}}$ is given by
\[
\begin{tikzpicture}[
  level 1/.style={sibling distance=4cm},
  level 2/.style={sibling distance=2cm}
]
\node {$\begin{pmatrix} 1 & 2\end{pmatrix}$}
  child { node {$\begin{pmatrix} 1 & 2\\ 1 & 3 \end{pmatrix}$} }
  child { node {$\begin{pmatrix} 1 & 2\\ 3 & 1 \end{pmatrix}$} };
\end{tikzpicture}
\]
Starting from the leaves of this subtree, only the rows added below the root $\tau_0^{[3]}$ are applied as Duffy transformations. In the present case, this means that the Duffy transformation $S_D[y_1,y_3]$ has to be applied. This yields two integrals with denominators
\[
x_1x_3y_3\bigl(y_1(1+x_2y_2)+1\bigr)
\qquad \text{and} \qquad
x_1x_3y_1\bigl((1+x_2y_2)+y_3\bigr),
\]
both of which have the desired form.
\end{example}

\begin{remark}
We emphasize that each leaf of a tree represents one Duffy-transformed integral that has to be computed. Example~\ref{ex:DuffyExample3} discusses only some representative leaves of the trees for expository purposes. In a full implementation of the algorithm, however, every leaf has to be checked to determine whether the corresponding integrand has the desired form. If this is not the case, the corresponding integral has to be split further by constructing a new subtree.

Each row in a leaf represents a Duffy transformation $S_D[z_i,z_j]$. 
However, although the trees $\mathbb{T}^{[i]}_{\tau^{[i-1]}}$ in the repetition are always subtrees of the original tree $\mathbb{T}$, the interpretation of the transformations changes from one repetition step to the next. More precisely, only the rows below the root of the current subtree are applied as new Duffy transformations, and while the trees only encode indices, the corresponding variables $z_i,z_j$ may be chosen differently in the repetition.
\end{remark}

The preceding construction is formalized in the following notation.
Set $M^{[1]}:= M$, but drop the superscript sometimes for the sake of readability, as well as $b_M^{[1]} := b_M$ and $z^{[1]}_{b_M}:= z_{b_M}$, which is the multiplicatively separated variable of the first step and the index in brackets indicates the number of times Step~4 has been applied. Moreover,  for $\tau \in \mathbb{T}$, we define $\ell_\tau := \max\{\ell: \ell =1,\dots, d-2, \tau_{\ell,1} \neq \tau_{d-1,1}\}$, where we set $\max\emptyset := 0$, which denotes the level of the first index (w.r.t. starting at the leaves at level $d-1$), where a different variable has been multiplicatively separated by a Duffy transformation. By definition, we have that $z_{\tau_{\ell_\tau+1,1}} = z_{b_{M}}$.

We recall $z_j = \begin{cases} \hat{x}_j  &\text{for } \mathcal{J}_{j} = 1 \\  \hat{y}_j  &\text{for } \mathcal{J}_{j} = 2\end{cases}$ and  $\zeta_j = \begin{cases} \hat{y}_j  &\text{for } \mathcal{J}_{j} = 1 \\  \hat{x}_j  &\text{for } \mathcal{J}_{j} = 2\end{cases}$ and 
define a new sequence of variables 
\begin{align}\label{eq:newvar}
z^{[2]}_{j} := \begin{cases} z_j \quad  &j\neq b_M \\ \zeta_j  \quad  &j = b_M \end{cases}.
\end{align}
The idea behind this definition is that we start the series of Duffy transformation not from the beginning of the tree $\mathbb{T}$ all over, but identify the variable that already has been multiplicatively separated from the previous variables and start the Duffy process (replacing $x_{b_M}$ by $y_{b_M}$ or vice versa) from there on.

Thus, we apply the transformation $S_{D}[z^{[2]}_{\tau_{\ell_\tau+1,1}},z_{\tau_{\ell_\tau+1,2}}^{[2]}]$, which corresponds to splitting the integration domain and employing the Duffy transformations $\Phi_{z^{[2]}_{\tau_{\ell_\tau+1,1}},z^{[2]}_{\tau_{\ell_\tau+1,2}}}$, $\Phi_{z^{[2]}_{\tau_{\ell_\tau+1,2}},z^{[2]}_{\tau_{\ell_\tau+1,1}}}$ and continue this process until we reach the leaves of $\mathbb{T}$.
In other words, we employ a sequence of Duffy transformations, where we only have to consider a subtree of the tree denoted by $\mathbb{T}^{[2]}_{\tau}$ starting at level $\ell_\tau$ at the ancestor node of $\tau$ denoted by $\hat \tau$ as root. 
We define the corresponding Duffy transformation for any leaf $\sigma \in \mathbb{T}^{[2]}_{\tau}$ by $\Phi^{\sigma,[2]}:=\Phi_{z^{[2]}_{\sigma_{\ell_\tau+1,1}},z^{[2]}_{\sigma_{\ell_\tau+1,2}}} \circ \dots \circ\Phi_{z^{[2]}_{\sigma_{d-1,1}},z^{[2]}_{\sigma_{d-1,2}}}$.

Thus, going to the leaves of the subtree  $\mathbb{T}^{[2]}_{\tau}$ with Step~4 splits the integral $I_{\mathcal{J},\tau}$ into
\begin{align}
	I_{\mathcal{J},\tau} = \sum\limits_{\tau^{[2]} \in \operatorname*{leaves}(\mathbb{T}^{[2]}_{\tau})}\iint\limits_{\widehat{T}\times \widehat{T}}
\underset{=: \mathcal{F}_{\mathcal{J}}^{\tau^{[2]}} }{\underbrace{
			\mathcal{F}_{\mathcal{J}}^\tau\circ \Phi^{\tau^{[2]},[2]} |\det D \Phi^{\tau^{[2]},[2]}| }}
\,d\hat{y}\,d\hat{x} =: \sum\limits_{\tau^{[2]} \in \operatorname*{leaves}(\mathbb{T}^{[2]}_{\tau})}I_{\mathcal{J},\tau^{[2]}}^{[2]},
\end{align}
where in $I_{\mathcal{J},\tau^{[2]}}^{[2]}$ the Duffy transformations $\Phi^{\tau^{[2]},[2]}$ have been applied to the integral $I_{\mathcal{J},\tau}$.

In order to obtain an explicit form of the integrand of $I_{\mathcal{J},\tau^{[2]}}^{[2]}$, we need to understand which variables have been transformed by all Duffy transformations. 
For that, we again employ the notation \eqref{eq:vector_notation}  to obtain with $\alpha^{\tau^{[2]}} := [1;\tau^{[2]}(:,1)]$ the vectors
\begin{subequations}\label{eq:vector_notation2}
\begin{align}
b^{[2]} \in \mathbb{N}^{M^{[2]}}, &\quad b^{[2]}_j \in \operatorname{unique}(\alpha^{\tau^{[2]}} ): b^{[2]}_1 < b^{[2]}_2 < \dots < b^{[2]}_{M^{[2]}},\\
\nu^{[2]} \in \mathbb{N}^{M^{[2]}}, &\quad \nu^{[2]}_j := \#\{r: \alpha^{\tau^{[2]}}_r  = b^{[2]}_j\}.  
\end{align}
\end{subequations}
In the following, for better readability, we will drop the bracket index $[2]$ in $b$ whenever it is clear which index is employed.

Now, the explicit form of numerator and denominator of the integrand  in  $I_{\mathcal{J},\tau^{[2]}}^{[2]}$ follow essentially in the same way as in Step~4.

\underline{Form of the denominator:} We start with the denominator, which takes the form
 $\mathcal{D}_{\mathcal{J}}^{\tau^{[2]}}:= \mathcal{D}_{\mathcal{J}}^\tau \circ \Phi^{\tau^{[2]},[2]}$ with $\mathcal{D}_{\mathcal{J}}^\tau$ from step~4. 
The essence of step~4 was to separate a variable in the denominator, which means that it can be factored from all terms $G_j^{[1]}:= G_{j}$ after application of $\Phi^{\tau}$ in \eqref{to_separate}. Consequently, the corresponding term in the sum in \eqref{to_separate} is just divided by the square of this variable. All other terms are either the same as before or multiplied by a monomial. These multiplications are still encoded in $\tau^{[2]}$ by definition of the backtracking procedure. Thus, it suffices to define
\begin{align}\label{eq:def_Gjmod}
	G^{[2]}_{j} := \begin{cases}
		G^{[1]}_{j} & \text{for } j \neq b_{M}^{[1]}\\
		G^{[1]}_{j}/(z^{[1]}_{j})^{2} & \text{for } j = b_{M}^{[1]}
	\end{cases}. 
\end{align}
As in the previous step, we obtain the form 
\begin{align*}
	|\mathcal{D}_{\mathcal{J}}^{\tau^{[2]}}|^{2} := 
(z_{b_{M}}^{[1]})^{2} \sum\limits_{j=1}^{M^{[2]}} \bigg( \prod\limits_{k=j}^{M^{[2]}}(z_{b_{k}}^{[2]})^2 \bigg) \bigg(G^{[2]}_{b_{j}}/(z_{b_{j}}^{[2]})^2 + \sum\limits_{i=2}^{\nu_{j}^{[2]}} G^{[2]}_{b_{j} + i-1} \bigg).
\end{align*}
Thus, we have separated another (different) variable $z_{b_{M}}^{[2]}$. 

\underline{Form of the numerator:} Here, exactly the same argument as in Step~4 can be made to obtain 
\begin{align*}
	\mathcal{N}_{\mathcal{J}}^\tau \circ \Phi^{\tau^{[2]},[2]} = (z_{b_{M}}^{[1]})^2 (z_{b_{M}}^{[2]})^2 \, q(\hat{x},\hat{y}).
\end{align*}
with some polynomial $q$.

\underline{Explicit form of determinant of the Jacobian:}
We note that $\tau^{[2]}$ is still a leaf in the tree $\mathbb{T}$, but not all Duffy transformations encoded in $\tau^{[2]}$ are employed in $\Phi^{\tau^{[2]},[2]}$, only the ones starting from level $\ell_{\tau}+1$, where $\tau$ is the leaf of the first step, or in other words those that only correspond to the subtree $\mathbb{T}^{[2]}_{\tau}$ without its root. However, the unused transformations encoded in $\tau^{[2]}$ had been previously employed in $\Phi^\tau$. As the determinants from the transformations in $\Phi^\tau$ starting from $\ell_\tau$ only induce factors of $z_{b_M}^{[1]}$ in the Jacobian, we obtain 
\begin{align*}
\det D\Phi^\tau \circ \Phi^{\tau^{[2]},[2]} \cdot \det D\Phi^{\tau^{[2]},[2]} = 
(z_{b_M}^{[1]})^{d-1} \det D\Phi^{\tau^{[2]}}. 
\end{align*}
Now, with the same argument as in \eqref{Determinante_explizit}, we obtain
\begin{align*}
\det D\Phi^\tau \circ \Phi^{\tau^{[2]},[2]} \cdot \det D\Phi^{\tau^{[2]},[2]} = 
(z_{b_M}^{[1]})^{d-1} \prod_{i=1}^{M^{[2]}} (z_{b_i}^{[2]})^{\sum_{j=1}^{i}\nu_j^{[2]}-1}. 
\end{align*}

We note that in particular the variable $z_{b_M}^{[1]}$, by construction of  $z^{[2]}$, will not appear in a Duffy transformation in the repetition any more. Thus, the factor $(z_{b_M}^{[1]})^{d-1}$ in $\det D\Phi^\tau$ will remain untouched through all subsequent transformations. Moreover, after Step $[2]$ of the repetition, the last term in the product reads as $(z_{b_M}^{[2]})^{d-1}$ and will not be touched by possible subsequent repetition steps.

For the term $|\det D\Phi_{\mathcal{J}}|= \prod_{j=1}^d z_j^{[1]}$, in principle, a similar observation can be made. However, here the new variable $z_{b_M}^{[2]} = \zeta_{b_M}^{[1]}$ does not appear in the product. Thus, the formula from Step~4 does not carry over. Nevertheless, the term remains a monomial with nonnegative exponents, so that
$|\det D\Phi_{\mathcal{J}}| \circ \Phi^{\tau} \circ \Phi^{\tau^{[2]},[2]}  \leq 1$. Hence, it causes no difficulty, but it also does not provide any use in a quadrature analysis.
\medskip

\textbf{Final definition of quadrature approximation.}
Similar to Step~4, the repetition procedure can produce a denominator of the desired form. 

\textbf{Termination criterion 1.} For $b_{M}^{[2]} > k $, we are finished and can use a quadrature rule analogous to \eqref{quadrature_guter_fall}, except that we now have to do Gauss-Jacobi quadrature in the two directions of the separated variables
\begin{align}\label{iteration2_quadratur}
	I_{\mathcal{J},\tau^{[2]}}^{[2]} \approx Q^{n}_{\mathcal{J},\tau^{[2]}} := GJ_{n,z_{b_{M}}^{[1]}, z_{b_{M}}^{[2]}}^{0,1-2s} \circ G^{hp}_{L_G,n,(\hat{x},\hat{y})\setminus (z_{b_{M}}^{[1]}, z_{b_{M}}^{[2]})} \Big(\mathcal{F}_{\mathcal{J}}^{\tau^{[2]}}/ {\big(z_{b_{M}}^{[1]}\cdot z_{b_{M}}^{[2]} \big)}^{1-2s} \Big),
\end{align}
where we used a notation analogous to that in \eqref{quadrature_guter_fall}.

\textbf{Termination criterion 2.} This time, for $b_{M}^{[2]} \le k$, in some cases, we may also use the quadrature rule \eqref{iteration2_quadratur}, because in the case that $z_{b_{M}}^{[1]} = x_\ell$ and $z_{b_{M}}^{[2]} = y_\ell$ for some index $\ell$, i.e., the variable with the same index has been separated in both steps, the term $ G^{[2]}_{b_{M}}/ (z_{b_{M}}^{[2]})^{2} $ is a positive constant.

\textbf{Step 6: Further repetition and final definition of quadrature approximation.} 
If $b_{M}^{[2]} \le k$ and $ G^{[2]}_{b_{M}}/ (z^{[2]}_{b_{M}})^{2} $ is not a constant, we have to repeat Step 5 to separate another variable $z_{b_{M}}^{[3]}$.
Fortunately, by definition of $k$ and the repetition process, after at most $k+1$-iterations of Step 4 and Step~5, the term $ G^{[k+1]}_{b_{M}}/ (z^{[k+1]}_{b_{M}})^{2} $ has to be a constant or there holds $b_{M}^{[k+1]} > k$. Therefore, each integral can be approximated by an adequate combination of Gauss-Jacobi and $hp$-quadrature, which reads as
\begin{align}
	Q^{n}_{\mathcal{J},\tau^{[i]}} := GJ_{n,z^{[1]}_{b_{M}},\dots, z^{[i]}_{b_{M}}}^{0,1-2s} \circ G^{hp}_{L_G,n,(\hat{x},\hat{y})\setminus (z^{[1]}_{b_{M}},\dots ,z^{[i]}_{b_{M}} )} \Big(\mathcal{F}_{\mathcal{J}}^{\tau^{[i]}} / {(z^{[1]}_{b_{M}}\cdots z^{[i]}_{b_{M}} )}^{1-2s} \Big),
\end{align}
where $i$ is the number of iterations until a termination criterion holds true.
In that case, we set $\mathbb{T}^{[j+1]}_{\tau^{[j]}} = \{\tau^{[j]}\}$ for $j = i,\dots,k$, i.e., the branch integral is kept unchanged in the remaining steps.
Thus, we get the final approximation
\begin{align}
	I_{T_1,T_2}  &= |T_1|\, |T_2| \sum_{\mathcal{J} \in \{1,2\}^{d}} \sum_{\tau^{[1]} \in \operatorname*{leaves}(\mathbb{T})} \sum\limits_{\tau^{[2]} \in \operatorname*{leaves}(\mathbb{T}^{[2]}_{\tau^{[1]}})} \dots  \sum\limits_{\tau^{[k+1]} \in \operatorname*{leaves}(\mathbb{T}^{[k+1]}_{\tau^{[k]}})} I^{[k+1]}_{\mathcal{J},\tau^{[k+1]}} \nonumber \\
& \approx |T_1|\, |T_2| \sum_{\mathcal{J} \in \{1,2\}^{d}} \sum_{\tau^{[1]} \in \operatorname*{leaves}(\mathbb{T})} \sum\limits_{\tau^{[2]} \in \operatorname*{leaves}(\mathbb{T}^{[2]}_{\tau^{[1]}})} \dots  \sum\limits_{\tau^{[k+1]} \in \operatorname*{leaves}(\mathbb{T}^{[k+1]}_{\tau^{[k]}})} Q^{n}_{\mathcal{J},\tau^{[k+1]}} =: Q^n_{T_1,T_2}.
\end{align}
\bigskip

We summarize the transformation steps in the algorithm as a theorem, which is directly proven by the construction employed above. 

\begin{theorem}\label{thm:trafo}
Let $T_1,T_2 \in \mathcal{T}$ and $I_{T_1,T_2} = \iint_{T_1\times T_2} \mathcal{F}(x,y) dxdy$ be defined in \eqref{int_grund_def}. Then, there exists $K \in \mathbb{N}$ such that for all $\ell=1,\dots,K$, there exist a finite sequence of polynomial transformations $\Psi^\ell$ and $i_\ell \in \mathbb{N}_0$ with a list of variables $(z_{b_\ell}^{[1]},\dots, z_{b_\ell}^{[i_\ell]}) \in \{z_1,\dots, z_{2d}\}^{i_\ell}$ such that
\begin{align}
I_{T_1,T_2} &= \sum_{\ell=1}^K \iint_{(0,1)^{2d}} \mathcal{F} \circ \Psi^\ell(z) |\det D \Psi^\ell|  d z \\ 
&= |T_1|\, |T_2|\sum_{\ell=1}^K \iint_{(0,1)^{2d}} g_\ell(z) \prod_{j=1}^{i_\ell} \left(z_{b_\ell}^{[j]}\right)^{1-2s}  dz,
\end{align}
where $g_\ell$ is analytic in $[0,1]^{2d}$.
\end{theorem}

Here, analyticity of a function $G$ on a closed set
	$A\subset {\mathbb R}^{n}$ means that there is a complex neighborhood
	$A_{\varepsilon }\subset {\mathbb C}^{n}$ of $A$ and a function
	$G_{\varepsilon}$ holomorphic on $A_{\varepsilon}$ with
	$G_{\varepsilon}|_{A} = G$.
    \bigskip

It remains to take care of the complementary part in the integration.
\bigskip

\subsubsection{Evaluation of integrals $\boldsymbol{I_{T_1,\Omega^{c}}}$:}
\begin{figure}[ht]
\begin{center}
\begin{tikzpicture}[scale=0.7]
    \draw[fill=gray!40] (-2,-2) -- (2,-2) -- (2,2) -- (-2,2) -- cycle;
    \draw[fill=white] (-1,-1) -- (1,-1) -- (1,1) -- (-1,1) -- cycle;
    \draw[dashed] (-2,-2) -- (-3.5,-3.5); 
    \draw[dashed] (2,-2) -- (3.5,-3.5); 
    \draw[dashed] (-2,2) -- (-3.5,3.5); 
    \draw[dashed] (2,2) -- (3.5,3.5); 
    \draw (0,0) node {$\Omega$};
    \draw (1.2,1.5) node {$B_R$};
    \draw (3,0) node {$C_1$};
    \draw (0,3) node {$C_2$};
    \draw (-3,0) node {$C_3$};
    \draw (0,-3) node {$C_4$};
\end{tikzpicture}
\caption{\label{fig:exterior_cones}Treatment of the exterior domain $\Omega^c$.}
\end{center}
\end{figure}
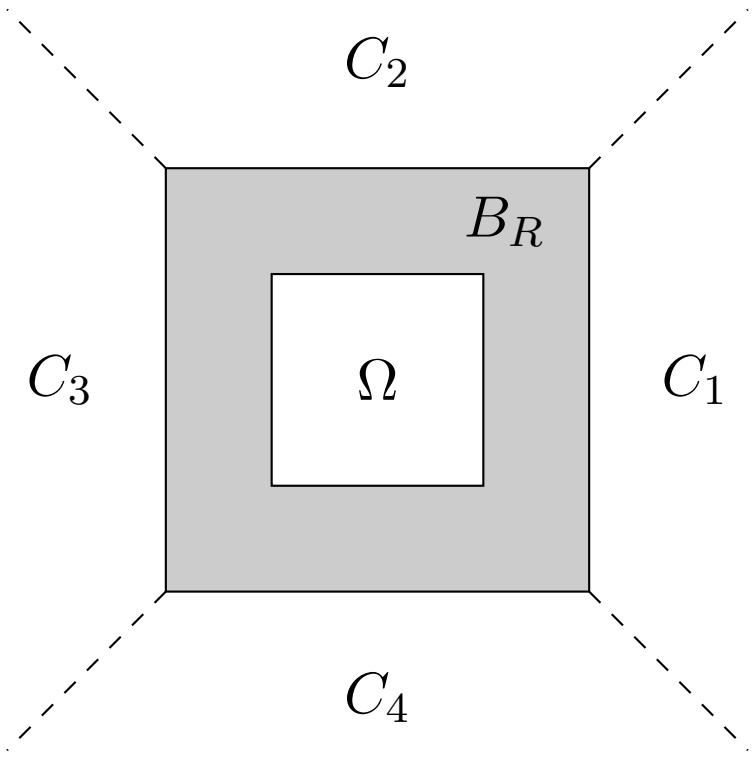

The evaluation of the bilinear form $a(\cdot ,\cdot )$ also requires the evaluation of integrals
$I_{T_1,\Omega^{c}}$ given by \eqref{int_grund_def}, which include the unbounded domain $\Omega^c$. This is addressed using two ingredients:
\begin{enumerate}[nosep, label=(\roman{enumi}),leftmargin=*]
	\item
	\label{item:omegac-i}%
    by assumption on $\mathcal{T}$, we may select a regular extension triangulation
	$\mathcal {T}^{R}$ of $B_R = (-R,R)^{d}$.
	For this triangulation, we may employ the quadrature technique used above.
	\item
	\label{item:omegac-ii}%
	We develop a quadrature rule for integration over
	$B^{c}_{R}:= {\mathbb R}^{d} \setminus B_{R}$ and exploit that
	$\operatorname{dist}(T_1, B^{c}_{R}) \ge \operatorname{dist}(
	\Omega , B^{c}_{R}) > 0$ together with analyticity of the integrand.
\end{enumerate}
We focus on (ii). Let $B_{R}:=(-R,R)^{d}$ for a fixed
$R > 0$. Introduce the cones
${\mathcal C}_{1}:= \{(y_{1}, y_{1} y')\,|\, y_{1} > R, y' \in [-1,1]^{d-1}
\}$ as well as ${\mathcal C}_{i}$, $i=2,\ldots ,2d$ obtained by rotating
${\mathcal C}_{1}$ so that the centerline of ${\mathcal C}_{i}$ is aligned
with one of the unit vectors $(\pm 1,0,\ldots ,0)$,
$(0,\pm 1, 0,\ldots ,0),\ldots ,(0,\ldots ,0,\pm 1) \in {\mathbb R}^{d}$ (see Figure~\ref{fig:exterior_cones}).
An integral of the kernel function over ${\mathcal C}_{1}$ can be evaluated
using the transformation $\eta = 1/y_{1}$ as follows:
\begin{align*}
	I_{\mathcal{C}_{1}}(x)& := \int _{y \in {\mathcal C}_{1}} |x - y|^{-(d+2s)}\, dy = \int _{y' \in [-1,1]^{d-1}} \int _{y_{1}=R}^{
		\infty }|x - y_{1} (1,y')^{\top}|^{-(d+2s)} y_{1}^{d-1} \, dy'
	\, dy_{1}
	\\
	&= \int _{y' \in [-1,1]^{d-1}} \int _{\eta =0}^{1/R}
	\underbrace{| \eta x -(1,y')^{\top}|^{-(d+2s)}}_{=:\mathcal{F}_{\mathcal{C}_{1}}(
		x,\eta ,y')} \eta ^{2s-1} \, d\eta \, dy'.
\end{align*}
This suggests to use a tensor product quadrature with (product) Gauss-Legendre
quadrature in the $y'$-variables and a Gauss-Jacobi quadrature with weight
$\eta ^{2s-1}$ in the $\eta $-variable. Key to the performance of the quadrature
rule is the analyticity of the function $\mathcal{F}_{\mathcal{C}_{1}}$, which is provided by \cite[Lem.~6.11]{BFM24}.

In total, we have arrived at
\begin{align*}
	I_{T_1,\Omega^{c}}(v,w) & = \sum_{T_2 \in {\mathcal T}^{R}\setminus {\mathcal T}} I_{T_1,T_2}(v,w) + \sum _{i=1}^{2d}
	\int _{x \in T_1} I_{\mathcal{C}_{i}}(x) v(x) w(x)\,dx,
\end{align*}
where the functions $I_{\mathcal{C}_{i}}$, $i \ge 2$, are defined as $I_{\mathcal{C}_{1}}$ with
$\mathcal{C}_{1}$ replaced with $\mathcal {C}_{i}$. For a fully discrete approximation of
$I_{T_1,\Omega ^{c}}(v,w)$, we denote by
$Q^{n}_{T_1,{\mathcal C}_{1}}(v,w)$ the quadrature rule to evaluate
\begin{equation*}
	I_{T_1,\mathcal{C}_{1}}(v_{N},w_{N}) := \int _{x \in T_1} v_{N}(x)
	w_{N}(x) \int _{y^{\prime }\in [-1,1]^{d-1}} \int _{\eta =0}^{1 /R} {
		\mathcal F}_{\mathcal{C}_{1}}(x,\eta ,y^{\prime}) \eta ^{2s-1} \,d\eta \, dy^{
		\prime}  dx
\end{equation*}
with a tensor product Gauss-Legendre rule (with $n$ points for each variable)
for the integration in $y^{\prime}$, a Gauss-Jacobi rule (with $n$ points)
for the integration in $\eta $, and the tensor product Gauss-Legendre rule for the integration in $x$ over the element
$T_1$, i.e.,
%
\begin{align}
	Q^{n}_{T_1,{\mathcal C}_{1}}(v,w) := GL_{n,\hat{x}}(\hat{v}_{T_1} \, \hat{w}_{T_1} \, GJ^{0,2s-1}_{n,\eta} \circ GL_{n,(y_{1}',\dots,y_{d-1}')}(
	\mathcal{F}_{\mathcal{C}_{1}}\circ F_{x,\eta ,y'} \, R^{-2s+1} \, J_{F_{x,\eta ,y'}})),
\end{align}
where the pullback transformation
$F_{x,\eta ,y'}: [0,1]^{2d} \rightarrow \overline{T_1} \times  [0,1/R] \times [-1,1]^{d-1}$ is defined
in a canonical way, $ J_{F_{x,\eta ,y'}} $ denotes its Jacobian and the term $R^{-2s+1}$ occurs from the pullback of the integral weight $\eta^{2s-1}$. Analogously,
we define rules $Q^{n}_{T_1,{\mathcal C}_{i}}$, $i \ge 2$. The fully
discrete approximation for the complement part is then given by
%
\begin{align}
	\label{eq:Qnomegac}
	I_{T_1,\Omega ^{c}}(v_{N},w_{N}) & \approx Q^{n}_{T_1,\Omega ^{c}}(v_{N},w_{N}):=
	\sum _{T_2 \in {\mathcal T}^{R}\setminus {\mathcal T}} Q^{n}_{T_1,T_2}(v_{N},w_{N}) + \sum _{i=1}^{2d} Q^{n}_{T_1,{
			\mathcal C}_{i}} (v_{N},w_{N}).
\end{align}

\begin{remark}
	The function
	$x \mapsto \int _{B^{c}_{R}} |x - y|^{-(d+2s)}\, d
	y$ is analytic on $\overline{\Omega}$. Hence, it could be approximated
	by a (piecewise) polynomial on a coarse mesh. A computational speed-up
	is then possible since the evaluation of the
	$Q^{n}_{T_1,{\mathcal C}_{i}}(v_{N},w_{N})$ can be replaced with the evaluation
	of $\int _{T_1} v_{N}(x) w_{N}(x) \pi (x)\,dx$ for some
	polynomials $\pi $. Precomputing on the reference element is an option.
\end{remark}


We summarize the steps in the following algorithm in pseudocode, which employs the recursive function \texttt{calculateIntegral} to express the (possible) repetition step.

\renewcommand{\algorithmicrequire}{\textbf{Input:}}

\begin{algorithm}\caption{(Quadrature for $hp$-FEM in Fractional Diffusion)}\label{alg:quadrature}
\begin{algorithmic}[1]
\REQUIRE  Meshes $\mathcal{T},\mathcal{T}^R$, parameter $s \in (0,1)$, number of quadrature points $n$ and layers $L_G$
\FOR{$j = 1:\#\mathcal{T}$}
    \FOR{$\ell = 1:\#\mathcal{T}$} 
        \STATE determine $k = \dim(\overline{T_j}\cap \overline{T_\ell})$ 
        \STATE set $Q^{n,L_G}_{j\ell} = 0$ and calculate $I_{T_j,T_\ell}$ by:
        \STATE parametrization and pullback to the reference element $\widehat T\times \widehat T$
        \IF{$k = -1$}
                \STATE $Q^{n,L_G}_{j\ell}$ += $hp$-quadrature formula from \eqref{eq:quad_separated_pair}
            \ELSE
                \STATE set $Q_{\mathrm{ref}} = 0$
                \FOR{$\mathcal{J} \in \{1,2\}^d$}
                \STATE employ Duffy transformation $\Phi_{\mathcal{J}}$ and change of direction $R_{\mathcal{J}}$

                \STATE generate tree $\mathbb{T}$ from \eqref{eq:tree}
                \FOR{$\tau \in \operatorname{leaves} \mathbb{T}$}   
                     \STATE add calculateIntegral($k$,$\mathcal{J}$,$\tau$,1,$\mathcal{F}_{\mathcal{J}}^\tau$,[$z_{b_M}^{[1]}$]) to $Q_{\mathrm{ref}}$
                \ENDFOR
            \ENDFOR
             \STATE $Q^{n,L_G}_{j\ell} = |T_j||T_\ell| Q_{\mathrm{ref}}$
        \ENDIF
    \ENDFOR
\STATE calculate $I_{T_j,\Omega^c}$ using $\mathcal{T}^R$ with \eqref{eq:Qnomegac} 
\ENDFOR
\end{algorithmic}
\end{algorithm}
 
\begin{algorithm}
\begin{algorithmic}[1]
\STATE \textbf{Function} $Q_{\mathcal{J},\tau}$ = calculateIntegral($k$,$\mathcal{J}$,$\tau$,$i$,$\mathcal{F}_{\mathcal{J}}^\tau$,$z$)
\REQUIRE dimension of intersection $k$, $\mathcal{J} \in \{1,2\}^d$, considered leaf $\tau$ in tree, iteration counter $i$, current integrand $\mathcal{F}_{\mathcal{J}}^\tau$ with denominator $G^{[i]}$, list of separated variables $z$ 
\STATE determine vectors $b^{[i]}, \nu^{[i]}$ of length $M$ from \eqref{eq:vector_notation} and set $Q_{\mathcal{J},\tau} = 0$
\IF{$b_M^{[i]} > k$ \OR $G_{b_M}^{[i]}/(z_{b_M}^{[i]})^2$ is constant}
     \STATE $Q_{\mathcal{J},\tau}$ += quadrature formula from \eqref{quadrature_guter_fall} or analogue to \eqref{iteration2_quadratur} 
\ELSE      
     \STATE  $i$ += 1 and generate tree $\mathbb{T}_{\tau}^{[i]}$
      \FOR{$\tau^{[i]} \in \operatorname{leaves} \mathbb{T}_{\tau}^{[i]}$}
             \STATE separate variable $z^{[i]}_{b_M}$ by applying Duffy transformations encoded in $\tau^{[i]}$
             \STATE calculate new integrand $\mathcal{F}_{\mathcal{J}}^{\tau^{[i]}}$
             \STATE $Q_{\mathcal{J},\tau}$ += calculateIntegral($k$,$\mathcal{J}$,$\tau^{[i]}$,$i$,$\mathcal{F}_{\mathcal{J}}^{\tau^{[i]}}$,$[z, z_{b_M}^{[i]}]$)
        \ENDFOR
\ENDIF
\end{algorithmic}
\end{algorithm}

\section{Details on the implementation} \label{ch:implementation}
In this section, we describe certain details in our open source implementation, in particular choices of certain parameters. We note that both Algorithm~\ref{alg:quadrature} as well as the recursive function \texttt{calculateIntegral} are not implemented in the simple way as presented above. While the pseudocode as well as the recursive structure are suitable for a presentable description of the algorithm that can also be used to analyze the quadrature approximation, our actual implementation employs various optimizations to be able to produce significant output in acceptable computational times, especially for the computationally demanding case $d=3$.  

\subsection{Quadrature parameters} \label{Quadrature_parameters}
The quadrature formulas employed to approximate the appearing integrals have three crucial parameters: the number of refinement layers $L_G$, the grading parameter $\sigma_G$ (only for the $hp$-quadrature), and the number of quadrature points per element/layer $n$ (both for $hp$-quadrature and Gauss-Jacobi quadrature).
\bigskip

For the grading factor we take the fixed choice $\sigma_G = 0.15$ whenever $hp$-quadrature is employed. 
The number of layers $L_G$ depends on the elements $T_1,T_2$ in $I_{T_1,T_2}$. In fact, $hp$-quadrature decomposes $(0,1)$ into elements $\mathcal{I}_0:= (0,\sigma_G^{L_G-1})$ and  $\mathcal{I}_i:= (\sigma_G^{L_G-i},\sigma_G^{L_G-i-1})$, $i=1,\dots,L_G-1$, and by tensorization, we obtain a decomposition of $(0,1)^{2d}$ into geometrically refined subcubes in each direction in which we employ an $hp$-quadrature formula. In principle, the same $L_G$ can be used for all directions, however, it is more efficient to use individual number of layers for each direction.

For the separated case $k = -1$, we refine the $hp$-quadrature layer in each coordinate direction until
\begin{align*}
	\text{size of smallest $hp$-layer} \sim
	\begin{cases}
	\min\{\operatorname{dist}_{\max}/h^{(j)},1\}	&~~~~ \text{for } j \le k_{0} \\
	\min\{\operatorname{dist}_{\max}/(h^{(j)}_{T_1}+h^{(j)}_{T_2}),1\}	&~~~~ \text{for } j > k_{0}
	\end{cases}. 
\end{align*}

The adjacent or identical cases $k \ge 0$ are more involved.  We recall that, after multiplicative separation of one or multiple variables, for the case $k \ge 0$ the remaining term without the separated variable in the denominator has the form (cf. \eqref{summe_eine_var_getrennt_2})
$$
\sum_{m=1}^d a^{(m)} \Psi_m(\hat x,\hat y) \quad \text{ with } \; a^{(m)} :=\begin{cases}
(h^{(m)})^2& \text{ for } m \le k \\
(h^{(m)}_{T_{\mathcal{J}_m}}+ h_{T_{3-\mathcal{J}_m}}^{(m)}\hat\zeta_{m})^{2} & \text{ for } m > k
\end{cases}
$$
for some multivariate monomial $\Psi_m$ and a $\hat\zeta_m \in \{\hat x_m,\hat y_m\}$ depending on the fixed multi-index $\mathcal{J}$.
For fixed $z_j \in \{\hat x_j, \hat y_j\}$, define the set 
$$
S_{z_j}:= \{m\;:\; z_j \text{ is variable in } \Psi_m \text{ or } z_j = \hat\zeta_m \}, \qquad j = 1,\dots, d
$$
and the number
\begin{align}\label{wichtige_max_abschaetzung}
		h_{z_j} := \max_{m \in S_{z_j}} \begin{cases}
	h^{(m)} & \text{ for } m \le k \\
	h^{(m)}_{T_1}+h^{(m)}_{T_2} & \text{ for } m > k
	\end{cases},
\end{align}
which is the maximum of the mesh-size quantities of terms in which the variable $z_j$ appears.
By construction, we have
$$
\sum_{m=1}^d a^{(m)} \Psi_m(\hat x,\hat y)  \geq \big(h_{T_{\mathcal{J}_{b_M^{[i]}}}}^{(b_M^{[i]})} \big)^2 =: a_c > 0,
$$
where $h_{T_{\mathcal{J}_{b_M^{[i]}}}}^{(b_M^{[i]})}$ is the side length of the cuboid $T_{\mathcal{J}_{b_M^{[i]}}}$ in direction $b_M^{[i]}$ (determined by the 
termination of our algorithm). 
Now, we choose $L_G$ for the quadrature formula in direction $z_j$ such that 
\begin{align}\label{eq:LG_choice}
\operatorname{diam} \mathcal{I}_{0} = \sigma_G^{L_G-1} \sim \min(\sqrt{a_{c}}/h_{z_{j}},1).
\end{align}

In other words, we choose the number of layers $L_G$ such that we resolve the quotient of the constant part in the denominator after factorization, which corresponds to a side length of one of the rectangles $T_1,T_2$, and all other appearing side lengths in terms containing the variable $z_j$. In the worst case this is related with the worst aspect ratio of both rectangles.

Provided $z_j = \hat\zeta_m$, the term $h^{(m)}_{T_{\mathcal{J}_m}}$ also functions as a constant and we can lower the number of layers $L_G$ in $\hat\zeta_m$-direction to
\begin{align}\label{eq:LG_choice_reduced}
\operatorname{diam} \mathcal{I}_{0} = \sigma_G^{L_G-1} \sim \min( \max(h^{(m)}_{T_{\mathcal{J}_m}},\sqrt{a_{c}})/h^{(m)}_{T_{\mathcal{J}_m mod 2 +1}},1)
\ge \min(\sqrt{a_{c}}/h_{z_{j}},1).
\end{align}

In our implementation, for the cases $k \ge 0$, we replace the denominators in \eqref{eq:LG_choice} and \eqref{eq:LG_choice_reduced} by the common upper bound
$$
h_* := \max_{m=1,\dots,d} \begin{cases}
h^{(m)} & \text{ for } m \le k \\
h^{(m)}_{T_1}+h^{(m)}_{T_2} & \text{ for } m > k
\end{cases},
$$
i.e., the maximum in \eqref{wichtige_max_abschaetzung} is taken over all directions $m$. This can only increase the number of layers $L_G$. Since $h_*$ depends neither on the variable $z_j$ nor on the leaf, it has to be computed only once for each pair of elements, and it leads to larger quadrature layout classes in the optimizations below, cf.~Figure~\ref{fig:quadrature_layout_nonscaled}.

We note that the choice of layers is crucial to be able to obtain an exponentially convergent quadrature approximation with bounded constant, and the described choice above deals with all \emph{near singular} cases appearing in the denominator after transformation. 
\bigskip

Finally, the number of quadrature points $n$ per layer is split into $n=n_0+n_p+n_{\mathrm{ratio}}$ with $n_0 \in \mathbb{N}$ being a parameter to steer the accuracy of the quadrature, $n_p \in \mathbb{N}$ the number of quadrature points to counteract the polynomial degree of the basis functions in the numerator (depending on $p$ and $\operatorname{deg}\Psi^\ell$ of the polynomial transformation $\Psi^\ell$ in Theorem~\ref{thm:trafo}) and $n_{\mathrm{ratio}} \in \mathbb{N}_0$ being a constant that varies for each pair $T_1,T_2$ to control the aspect ratio, i.e., that guarantees that error bounds are uniform in element sizes and shapes. 

Details on the quadrature analysis and proofs that the described choices yield exponential accuracy are given in the forthcoming paper \cite{BFMfuture}.

\subsection{Optimizations}
A naive implementation of Algorithm~\ref{alg:quadrature} is very expensive as, especially in dimensions $d > 2$ the number of integrals that have to be computed grows very quickly. Nonetheless, many of these integrals have very similar structure in the integrands and the following optimizations can be employed:
\begin{itemize}
\item As the approximation of the bilinear form $a(\cdot,\cdot)$ is done elementwise, the integrals $I_{T_1,T_2}$ can be computed completely in parallel and thus the algorithm, in theory, scales optimally in terms of parallel processors employed.

\item A second optimization concerns the assembly of the stiffness matrix. 
This part is particularly expensive since, due to the nonlocality of the operator, 
contributions have to be computed for many pairs of elements $(T_1,T_2)$. 
On geometrically refined meshes, however, many of these element pairs have the 
same relative geometry. We therefore identify two pairs $(T_1,T_2)$ and 
$(\widetilde T_1,\widetilde T_2)$ if one configuration can be transformed into 
the other by translations, rotations, reflections at coordinate axes, or by 
interchanging the labels of the two elements.

The element pairs are then collected into equivalence classes and one 
representative pair is chosen for each class, see Figure \ref{fig:geometrie_klassen}. For this representative pair, all 
local contributions corresponding to the relevant combinations of local basis 
functions are computed once. The contributions for all other element pairs in 
the same equivalence class are then obtained by transferring these precomputed 
values to the corresponding positions in the global stiffness matrix. The 
transfer is determined by the transformation which maps the representative 
configuration to the current element pair. The translational part does not 
change the local contribution itself, but only determines where the contribution 
is inserted into the global matrix. Rotations, reflections, and a possible 
exchange of the two element labels determine how the local basis indices have to 
be transformed.

This optimization leaves the assembled matrix unchanged, but avoids many 
repeated evaluations of geometrically identical configurations. In our 
implementation, this reduces the number of distinct element-pair computations 
by a factor up to $8$ in two space dimensions and by a factor up to $48$ in three 
space dimensions. These are the numbers $2^d\,d!$ of symmetries of the square and of the cube: each of the $d$ coordinate axes can be reflected and the axes can be permuted. Interchanging the two elements yields no further copies, since the stiffness matrix is symmetric and every pair is assembled only once.

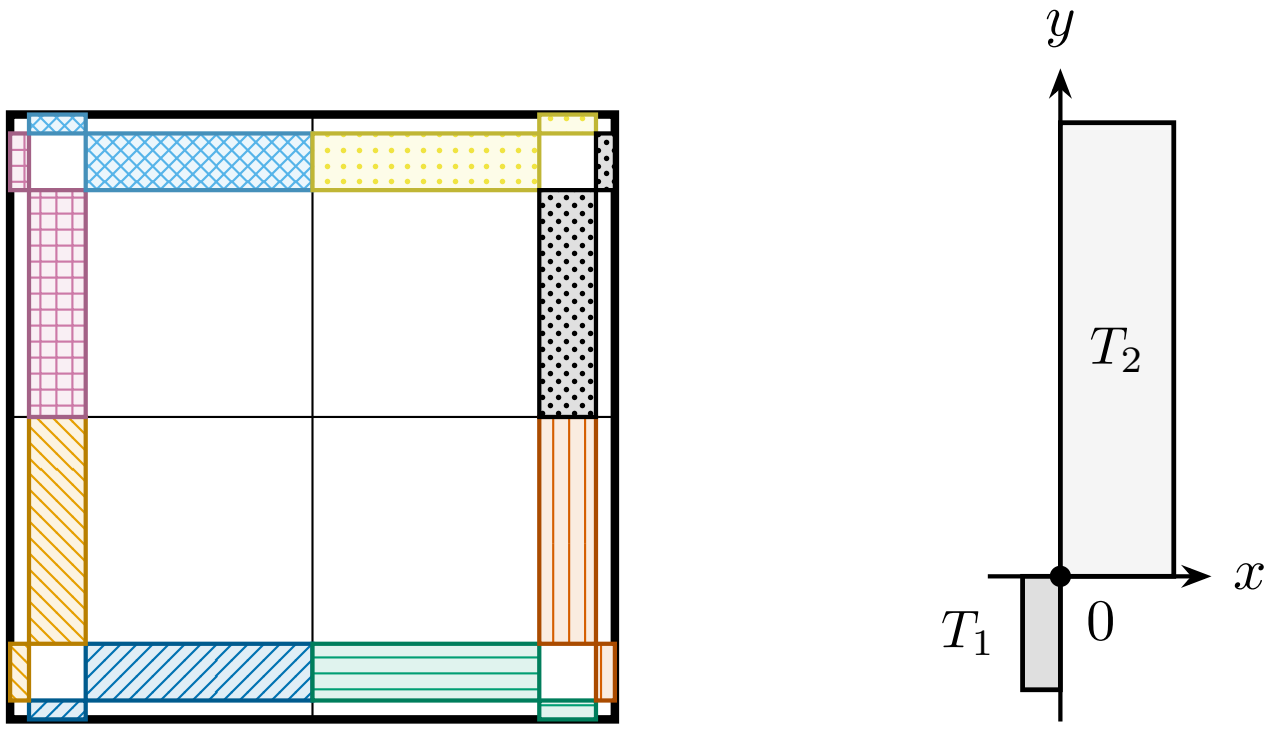
\begin{figure}[ht]
\centering

\makebox[\textwidth][c]{%
\begin{tikzpicture}[scale=0.5]
    \DrawGeometricGrid{2}{0.25}


    \MarkQuad{2}{1}{1}
    \MarkQuad{9}{1}{1}
    \MarkQuad{7}{2}{2}
    \MarkQuad{14}{2}{2}
    \MarkQuad{5}{3}{3}
    \MarkQuad{10}{3}{3}
    \MarkQuad{12}{4}{4}
    \MarkQuad{17}{4}{4}
    \MarkQuad{20}{5}{5}
    \MarkQuad{25}{5}{5}
    \MarkQuad{32}{6}{6}
    \MarkQuad{27}{6}{6}
    \MarkQuad{35}{7}{7}
    \MarkQuad{28}{7}{7}
    \MarkQuad{30}{8}{8}
    \MarkQuad{23}{8}{8}

\end{tikzpicture}%

\hspace{20mm}%

\begin{tikzpicture}[scale=4]

    \draw[-{Stealth[length=2.0mm]}, line width=0.8pt]
        (-0.12,0) -- (0.25,0) node[right] {$x$};

    \draw[-{Stealth[length=2.0mm]}, line width=0.8pt]
        (0,-0.24) -- (0,0.84) node[above] {$y$};

    \draw[
        fill=gray!25,
        draw=black,
        line width=0.9pt
    ]
        (0,0) rectangle (-0.06250,-0.18750);

    \draw[
        fill=gray!8,
        draw=black,
        line width=0.9pt
    ]
        (0,0) rectangle (0.18750,0.75000);

    \fill (0,0) circle (0.5pt);
    \node[below right=1pt] at (0,0) {$0$};

    \node[font=\small, anchor=east] at (-0.073,-0.09375) {$T_1$};
    \node[font=\small] at (0.09375,0.37500) {$T_2$};

\end{tikzpicture}
}

\caption{\label{fig:geometrie_klassen}
Equivalence class of element pairs on a geometrically refined mesh. The left 
figure shows several pairs of elements with the same relative geometry up to 
translations, rotations, reflections at coordinate axes, and an exchange of the 
element labels. Each pair is marked by a common color and pattern. The right 
figure shows the representative configuration on which the local stiffness matrix 
contributions are computed.}
\end{figure}

\item 
A further optimization exploits that the integrand can be separated into
different factors before it is evaluated at the quadrature points. For each
element pair, the integrand 
\begin{align}
    \mathcal{F}_{J}^{\tau^{[i]}} = \dfrac{\widetilde{ \mathcal{N}}^{\tau^{[i]}}_{\mathcal{J}}}{|\mathcal{D}^{\tau^{[i]}}_{\mathcal{J}}|^{d+2s}}
\end{align}
consists of a polynomial part $\widetilde{\mathcal{N}}^{\tau^{[i]}}$, which contains the
transformed local basis functions and the determinants of the transformations, and
the part of the transformed kernel function $\mathcal{D}^{\tau^{[i]}}_{\mathcal{J}}$. 

The polynomial part $\widetilde{\mathcal{N}}^{\tau^{[i]}}$ depends
on the local polynomial degrees, which is further increased by the Duffy transformations, while $\mathcal{D}^{\tau^{[i]}}_{\mathcal{J}}$ depends on the precise
geometry of the two elements $T_1,T_2$, in particular on their side lengths and
relative distances.

The transformations themselves are determined only by the relative position of
the two elements in a coarse geometric sense, for example whether the elements
are identical, share a face, share only a lower-dimensional interface, or are
separated. They do not depend on the precise side lengths or distances of the
elements. Hence, the determinant factor in $\widetilde{\mathcal{N}}^{\tau^{[i]}}$ depends on the type of transformation
which is used, but not on the detailed geometry of the particular reference
configuration.

All factors have to be evaluated at the quadrature points. However, the local
basis functions are always evaluated on the reference element $[0,1]^d$.
Therefore, the polynomial part $\widetilde{\mathcal{N}}^{\tau^{[i]}}$ depends
only on the quadrature point layout, the local polynomial degrees, and the
chosen transformations. It does not depend on the exact physical dimensions of
$T_1$ and $T_2$. In contrast, the kernel part $\mathcal{D}^{\tau^{[i]}}_{\mathcal{J}}$ contains the exact geometric data
of the element pair and has to be evaluated for the corresponding reference
configuration.

The number of quadrature layers and the number of quadrature points per layer
are chosen from the geometry of the current reference configuration; see
Section~\ref{Quadrature_parameters}. Still, it often happens that different
geometric reference configurations lead to exactly the same quadrature point
layout. This is particularly transparent if the configurations differ only by
the same scaling factor in all coordinate directions; see
Figure~\ref{fig:quadrature_layout_scaling}. We emphasize, however, that a
common global scaling is not necessary. Different reference configurations can
lead to the same quadrature point layout also in more general situations; an
example is shown in Figure~\ref{fig:quadrature_layout_nonscaled} for the
choices $\sigma=0.25$, $\sigma_G=0.15$, and $s=0.25$.

We therefore collect the geometric reference classes from the previous
optimization into larger quadrature layout classes. For each such class, the
polynomial part, including the determinant factor, is evaluated only once for
all relevant combinations of local basis functions. These precomputed values
are then reused for every kernel evaluation whose reference configuration
belongs to the same quadrature layout class. Since the kernel part is
independent of the chosen basis functions, this separation avoids many repeated
evaluations.

This optimization reduces both computation time and memory consumption. In
principle, one could precompute these basis-dependent quantities separately for
every polynomial combination and every geometric reference configuration. In
practice, this is not feasible, since the required memory grows very quickly,
especially in three space dimensions. This becomes even more restrictive in
parallel computations, where each worker needs access to the corresponding
precomputed data. Grouping configurations by their quadrature point layout
avoids this unnecessary duplication.

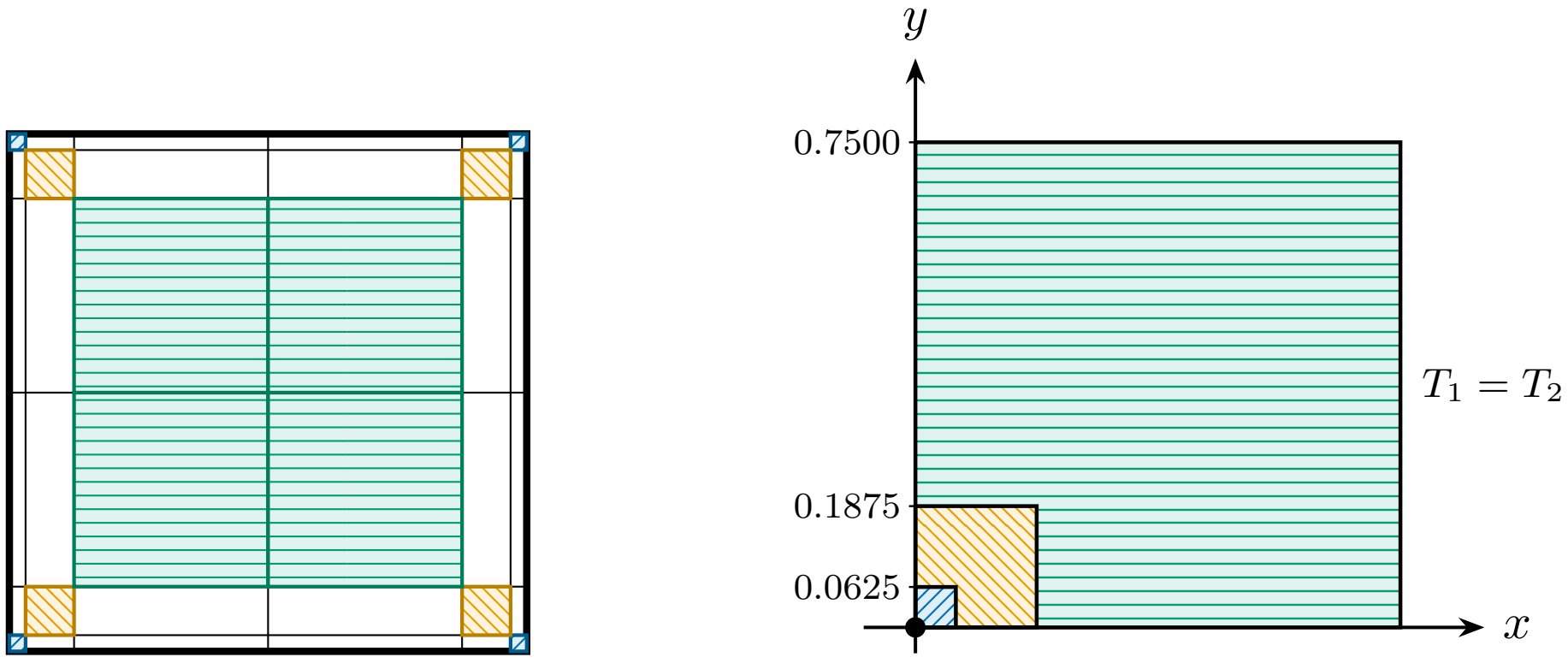
\begin{figure}[ht]
\centering

\makebox[\textwidth][c]{%
\begin{tikzpicture}[scale=0.5]
    \DrawGeometricGrid{2}{0.25}


    \MarkQuad{1}{1}{1}
    \MarkQuad{6}{1}{1}
    \MarkQuad{31}{1}{1}
    \MarkQuad{36}{1}{1}
    \MarkQuad{8}{2}{2}
    \MarkQuad{11}{2}{2}
    \MarkQuad{26}{2}{2}
    \MarkQuad{29}{2}{2}
    \MarkQuad{15}{3}{3}
    \MarkQuad{16}{3}{3}
    \MarkQuad{21}{3}{3}
    \MarkQuad{22}{3}{3}

\end{tikzpicture}%

\hspace{20mm}%

\begin{tikzpicture}[scale=5]

\tikzset{
    axis/.style={-{Stealth[length=2.0mm]}, line width=0.75pt},
    qlabel/.style={font=\footnotesize, inner sep=1pt},
    ticklabel/.style={font=\scriptsize, inner sep=1pt},
    boundary/.style={draw=black, line width=0.85pt}
}

\SelectMeshPattern{1}{\PatternSmall}
\SelectMeshColor{1}{ColorSmall}

\SelectMeshPattern{2}{\PatternMiddle}
\SelectMeshColor{2}{ColorMiddle}

\SelectMeshPattern{3}{\PatternLarge}
\SelectMeshColor{3}{ColorLarge}

\def\hsmall{0.0625}
\def\hmiddle{0.1875}
\def\hlarge{0.7500}

\draw[axis] (-0.08,0) -- (0.88,0) node[right] {$x$};
\draw[axis] (0,-0.04) -- (0,0.88) node[above] {$y$};

\draw[line width=0.45pt] (-0.010,\hsmall) -- (0.010,\hsmall);
\node[ticklabel, anchor=east] at (-0.014,\hsmall) {$0.0625$};

\draw[line width=0.45pt] (-0.010,\hmiddle) -- (0.010,\hmiddle);
\node[ticklabel, anchor=east] at (-0.014,\hmiddle) {$0.1875$};

\draw[line width=0.45pt] (-0.010,\hlarge) -- (0.010,\hlarge);
\node[ticklabel, anchor=east] at (-0.014,\hlarge) {$0.7500$};

\path[even odd rule, fill=ColorLarge!12]
    (0,0) rectangle (\hlarge,\hlarge)
    (0,0) rectangle (\hmiddle,\hmiddle);

\path[even odd rule, pattern=\PatternLarge, pattern color=ColorLarge]
    (0,0) rectangle (\hlarge,\hlarge)
    (0,0) rectangle (\hmiddle,\hmiddle);

\path[even odd rule, fill=ColorMiddle!12]
    (0,0) rectangle (\hmiddle,\hmiddle)
    (0,0) rectangle (\hsmall,\hsmall);

\path[even odd rule, pattern=\PatternMiddle, pattern color=ColorMiddle]
    (0,0) rectangle (\hmiddle,\hmiddle)
    (0,0) rectangle (\hsmall,\hsmall);

\path[fill=ColorSmall!12]
    (0,0) rectangle (\hsmall,\hsmall);

\path[pattern=\PatternSmall, pattern color=ColorSmall]
    (0,0) rectangle (\hsmall,\hsmall);

\draw[boundary] (0,0) rectangle (\hlarge,\hlarge);
\draw[boundary] (0,0) rectangle (\hmiddle,\hmiddle);
\draw[boundary] (0,0) rectangle (\hsmall,\hsmall);

\fill (0,0) circle (0.45pt);

\node[qlabel, anchor=west] at (0.775,0.375) {$T_1=T_2$};

\end{tikzpicture}
}

\caption{\label{fig:quadrature_layout_scaling}
Different geometric reference classes with the same quadrature point layout.
The left figure marks three classes of identical element pairs, $T_1=T_2$, on a
geometrically refined mesh. The right figure shows one representative for each
class. Although the representatives have different side lengths and therefore
belong to different geometric reference classes, they differ only by a common
scaling factor in all coordinate directions. Hence, the same quadrature point
layout can be used for the evaluation of the basis-dependent part.}
\end{figure}

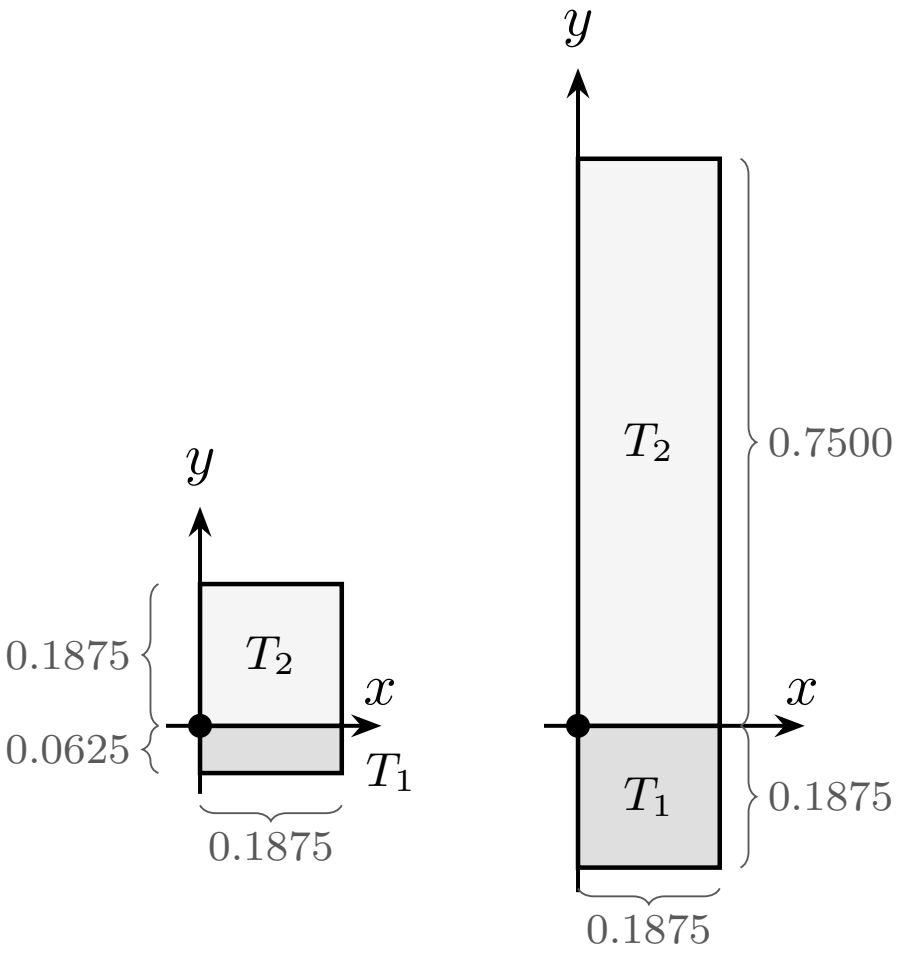
\begin{figure}[ht]
\centering

\begin{tikzpicture}[scale=5]

\tikzset{
    axis/.style={-{Stealth[length=2.0mm]}, line width=0.75pt},
    elementone/.style={fill=gray!25, draw=black, line width=0.85pt},
    elementtwo/.style={fill=gray!8, draw=black, line width=0.85pt},
    dimbrace/.style={decorate, gray!70!black, line width=0.35pt},
    dimlabel/.style={font=\scriptsize, inner sep=1pt},
    elabel/.style={font=\footnotesize, inner sep=1pt}
}

\begin{scope}[shift={(0,0)}]

    \draw[axis] (-0.045,0) -- (0.24,0) node[midway, anchor=south, xshift=20pt, yshift=0pt] {$x$};
    \draw[axis] (0,-0.09) -- (0,0.29) node[above] {$y$};

    \draw[elementone] (0,0) rectangle (0.1875,-0.0625);
    \draw[elementtwo] (0,0) rectangle (0.1875,0.1875);

    \fill (0,0) circle (0.45pt);

    \node[elabel, anchor=east] at (0.295,-0.06125) {$T_1$};
    \node[elabel] at (0.09375,0.09375) {$T_2$};

    \draw[
        dimbrace,
        decoration={brace, amplitude=3pt, mirror}
    ]
        (0,-0.105) -- (0.1875,-0.105)
        node[midway, below=4pt, dimlabel] {$0.1875$};

    \draw[
        dimbrace,
        decoration={brace, amplitude=3pt}
    ]
        (-0.055,0) -- (-0.055,0.1875)
        node[midway, left=4pt, dimlabel] {$0.1875$};

    \draw[
        dimbrace,
        decoration={brace, amplitude=3pt}
    ]
        (-0.055,-0.0625) -- (-0.055,0)
        node[midway, left=4pt, dimlabel] {$0.0625$};

\end{scope}

\begin{scope}[shift={(0.5,0)}]

    \draw[axis] (-0.045,0) -- (0.3,0) node[midway, anchor=south, xshift=24pt, yshift=0pt] {$x$};
    \draw[axis] (0,-0.22) -- (0,0.87) node[above] {$y$};

    \draw[elementone] (0,0) rectangle (0.1875,-0.1875);
    \draw[elementtwo] (0,0) rectangle (0.1875,0.7500);

    \fill (0,0) circle (0.45pt);

    \node[elabel] at (0.09375,-0.09375) {$T_1$};
    \node[elabel] at (0.09375,0.375) {$T_2$};

    \draw[
        dimbrace,
        decoration={brace, amplitude=3pt, mirror}
    ]
        (0,-0.215) -- (0.1875,-0.215)
        node[midway, below=4pt, dimlabel] {$0.1875$};

    \draw[
        dimbrace,
        decoration={brace, amplitude=3pt, mirror}
    ]
        (0.215,0) -- (0.215,0.7500)
        node[midway, right=4pt, dimlabel] {$0.7500$};

    \draw[
        dimbrace,
        decoration={brace, amplitude=3pt, mirror}
    ]
        (0.215,-0.1875) -- (0.215,0)
        node[midway, right=4pt, dimlabel] {$0.1875$};

\end{scope}

\end{tikzpicture}

\caption{\label{fig:quadrature_layout_nonscaled}
Two geometric reference configurations that are not related by a common global
scaling, but still lead to the same quadrature point layout for
$\sigma=0.25$, $\sigma_G=0.15$, and $s=0.25$, where the layers are chosen with the common bound $h_*$. This illustrates that the
quadrature layout classes are coarser than the geometric reference classes. 
}
\end{figure}

\item A further special case can be exploited for separated elements.
Assume that $T_1$ and $T_2$ are separated, i.e., $k=-1$, and that in the vertex
numbering from Section~\ref{rechteck_parameterisierung} we have $k_0=0$. Hence,
none of the edge vectors emanating from the closest vertices
$v_{T_1}^{(0)}$ and $v_{T_2}^{(0)}$ have the same orientation; all corresponding
edge vectors are parallel with opposite orientation. In this case no Duffy
transformations are applied.

If, in addition,
the two basis functions $\varphi$ and $\psi$ have support only on one of the two
elements, say without loss of generality on $T_1$, the polynomial part of the
integrand simplifies to
\[
\widetilde{\mathcal{N}}_{\mathcal{J}}^{\tau^{[i]}}
=
\widehat\varphi_{T_1}(\widehat x)\,
\widehat\psi_{T_1}(\widehat x).
\]
Thus, the polynomial part depends only on the variable $\widehat x$. It is
therefore sufficient to evaluate and store it only at the quadrature points in
the $\widehat x$-directions. This is consistent with the quadrature layout
classes described above and further reduces the amount of basis-dependent data
which has to be kept in memory.

The main advantage, however, is that the kernel denominator
\[
\big|\mathcal{D}^{\tau^{[i]}}_{\mathcal J}\big|^{d+2s}
\]
can be integrated first in the $\widehat y$-directions. After this
pre-integration, only an integral in the $\widehat x$-directions remains, where
the precomputed $\widehat y$-dependent kernel contribution is combined with all
basis function combinations in the numerator. Hence, the expensive
$\widehat y$-quadrature is not repeated for every pair of local basis functions.


\item Finally, one has to choose carefully which quantities are precomputed.
On the one hand, a substantial amount of precomputation is necessary to keep
the computational cost under control. 
On the other hand, especially in higher dimensions $d>2$, too much precomputation can easily
lead to a prohibitive memory consumption.

A simple example illustrates this issue. If the full tensor-product
quadrature grid is stored for $d=3$ with $L_G=3$ layers and $n=15$ quadrature
points per layer, then each coordinate direction contains $L_G n=45$ quadrature
points. Since the integral is posed in $2d=6$ variables, the number of tensor
quadrature points is
\[
    (L_G n)^{2d} = 45^6 = 8\,303\,765\,625.
\]
Storing only the coordinates of these points already requires
\[
    2d (L_G n)^{2d}
    =
    6 \cdot 45^6
    =
    49\,822\,593\,750
\]
double precision numbers. With $8$ bytes per double, this corresponds to
approximately
\[
    3.9858075 \cdot 10^{11} \text{ bytes}
    \approx 398.6 \text{ GB}
    \approx 371.2 \text{ GiB}.
\]
This does not include quadrature weights, kernel values, or any precomputed
basis-function combinations. If one attempted to store all numerator
contributions for all basis-function combinations as well, the memory
requirements would quickly become infeasible, even on powerful machines.

This issue becomes even more restrictive in parallel computations. In our
implementation, the element-pair computations are parallelized over multiple
CPU cores, which is essential to obtain acceptable run times. However, in such
a setting, precomputed data often has to be available to each worker. In
particular, when using \texttt{parfor} in MATLAB, large arrays may be copied to
several workers instead of being shared as a single object. As a consequence,
the effective memory consumption can increase significantly on machines with
many cores.

For this reason, our implementation does not store the full tensor-product
quadrature grid at once. Instead, the grid is split into smaller blocks. The
contribution of each block is computed separately, and the partial results are
then accumulated. In exact arithmetic this gives the same result and involves
the same mathematical operations as the full computation. In practice, the
blocking introduces some overhead, but it keeps the memory consumption under
control. Thus, the implementation has to balance precomputation against memory
usage: enough quantities should be precomputed to avoid repeated expensive
evaluations, but not so many that the memory footprint becomes the limiting
factor.

\end{itemize}

\subsection{Exterior meshes}\label{ch:exterior_meshes}
Our treatment of the exterior domain needs a mesh $\mathcal{T}_R$ of a cuboid $(-R,R)^d$. A specific advantage in our algorithm is that the mesh $\mathcal{T}_R$ (interior and exterior part together) is only required to be rectangular without hanging nodes. In particular, we do not require any condition on sizes of neighboring elements, see Figure \ref{fig:quadrature2}(right).

\begin{figure}[ht]
\begin{center}
\includegraphics[width=0.33\textwidth]{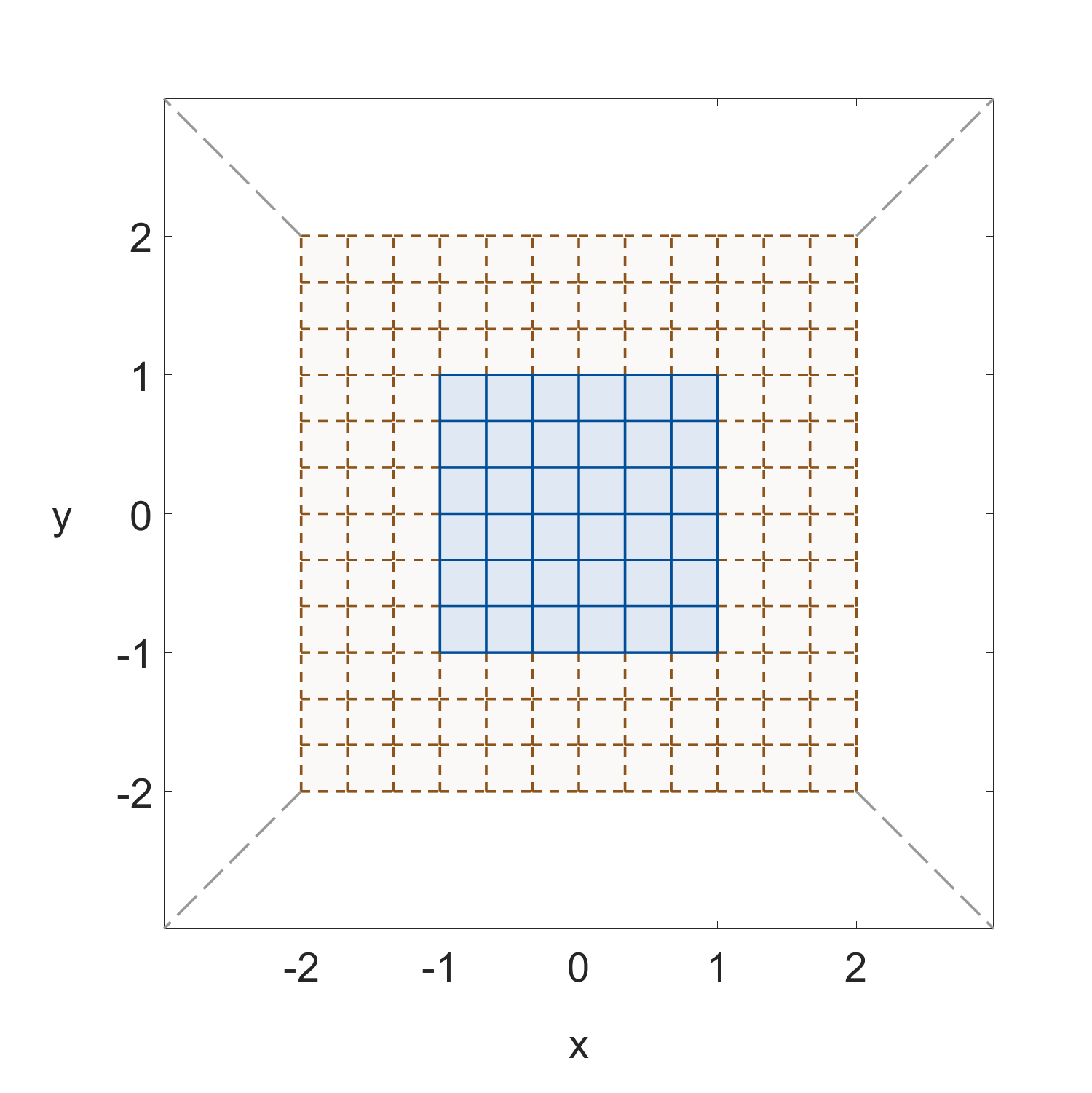}
\includegraphics[width=0.33\textwidth]{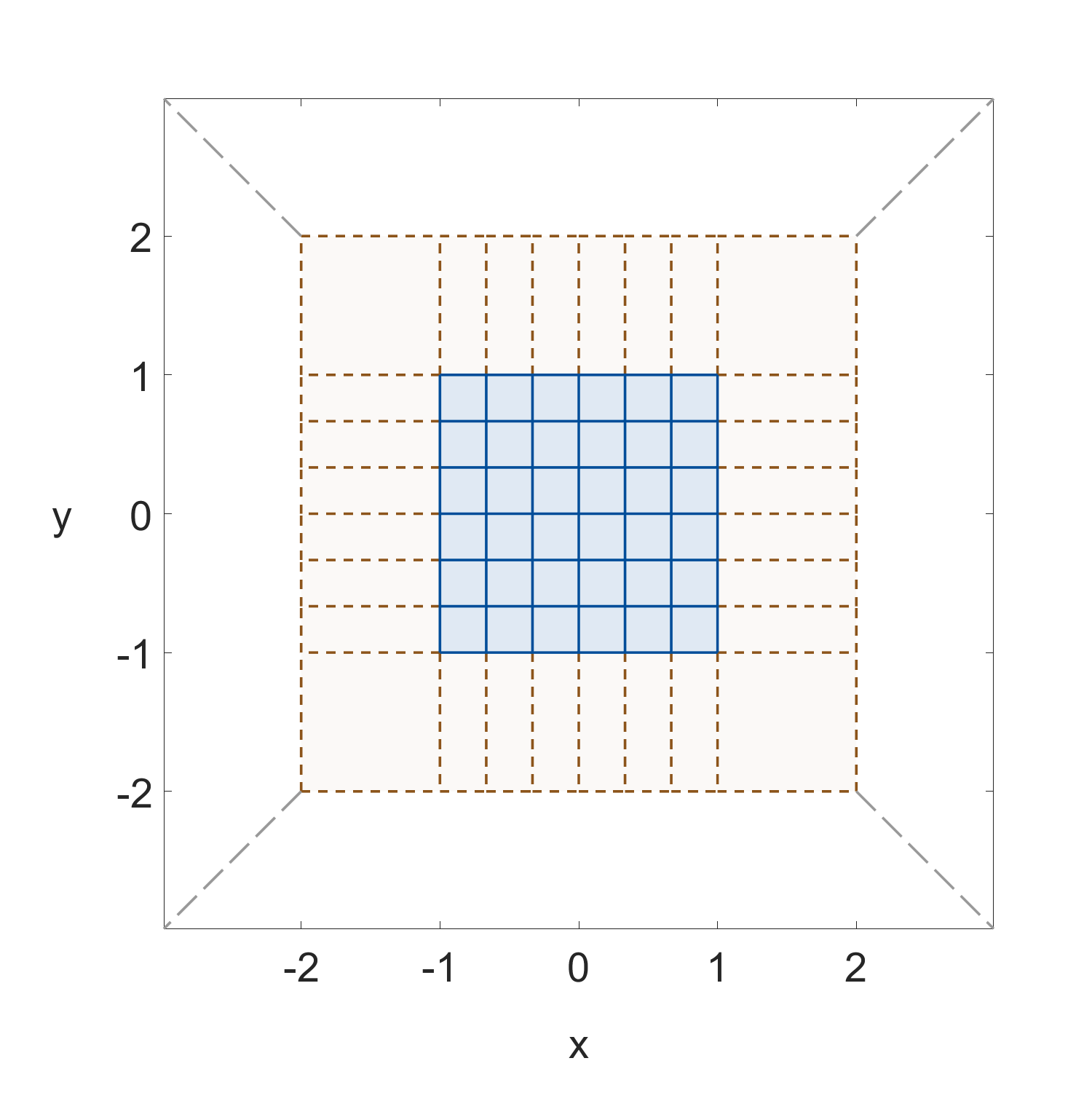}
\includegraphics[width=0.33\textwidth]{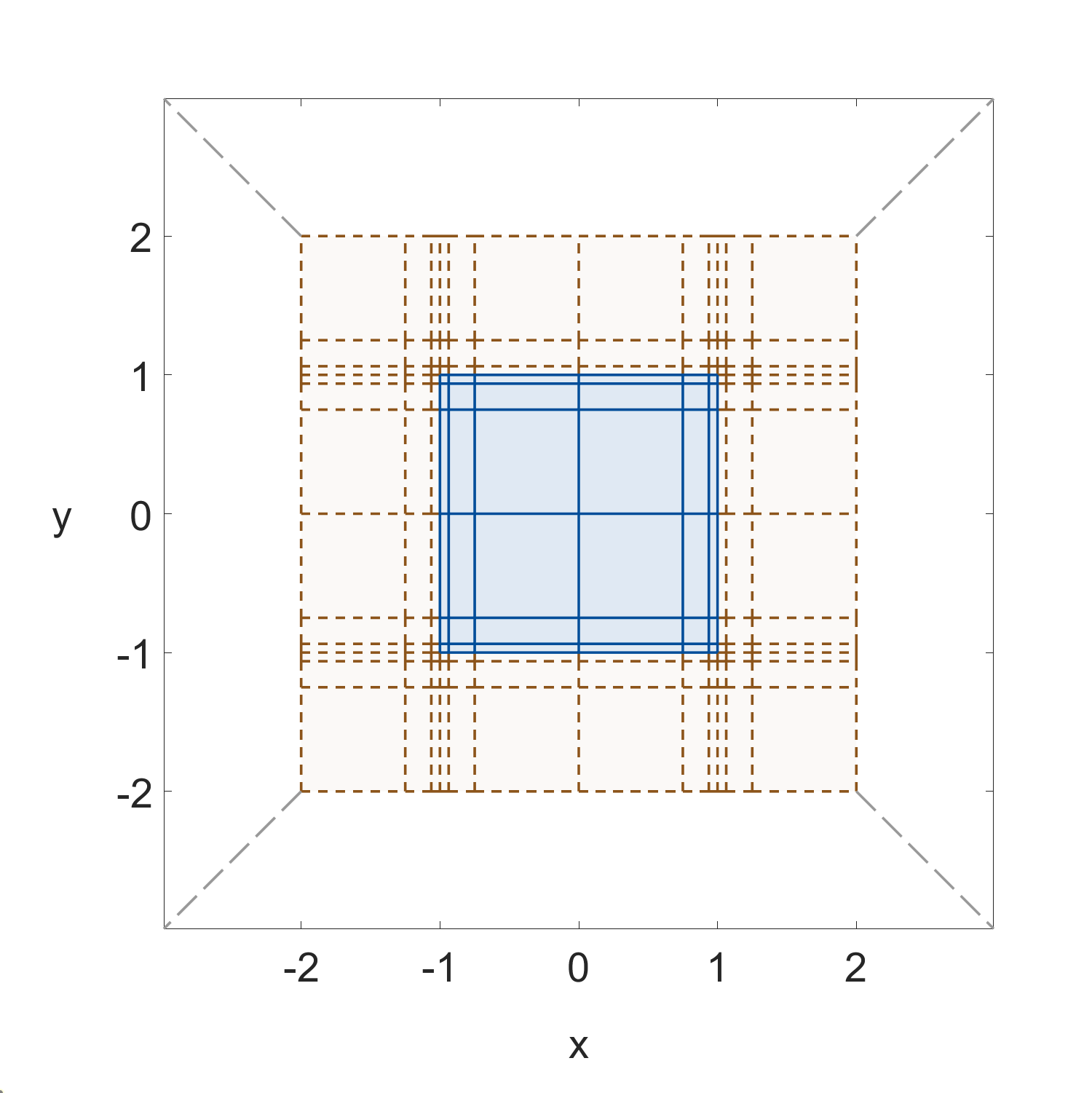}
\includegraphics[width=0.33\textwidth]{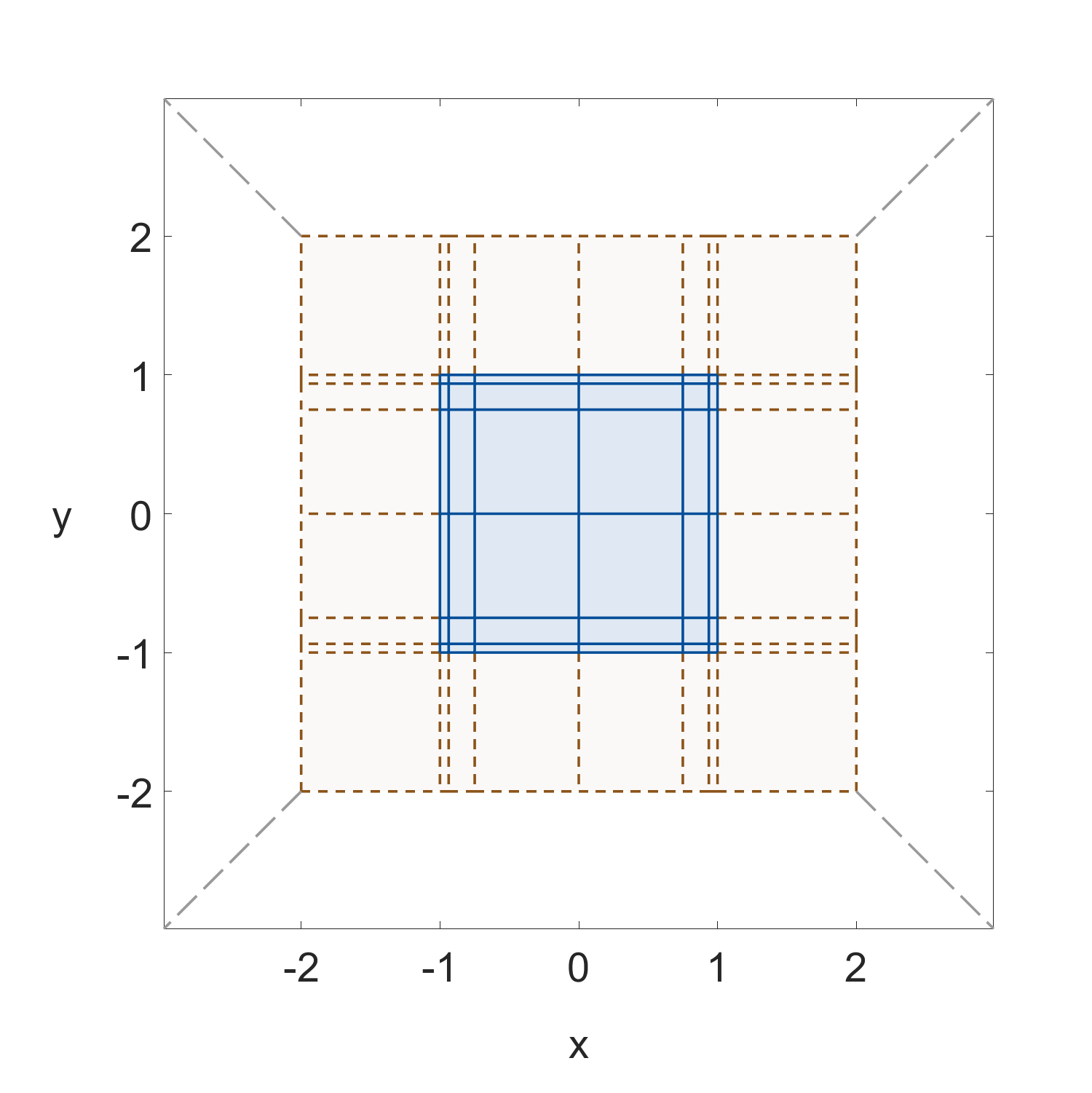}
\caption{Meshes on $\Omega$ (blue, solid lines), the artificial box $B_R$ (yellow, dashed lines) and the cones $\mathcal{C}_i$ (exterior, white). Top row: uniform mesh in $\Omega$, full mesh on $B_R$ (left), coarse mesh on $B_R$ (right); bottom row: geometric mesh in $\Omega$, full mesh on $B_R$ (left), coarse mesh on $B_R$ (right).}\label{fig:exterior_meshes}
\end{center}
\end{figure}

While the generic mesh on the exterior $(-R,R)^d \backslash \Omega$ can be chosen as a mesh with the same properties as the interior mesh (i.e. geometrically or uniformly refined to $\partial \Omega$, see left parts of Figure~\ref{fig:exterior_meshes}), we may also coarsen the exterior mesh by agglomerating as many elements as possible such that we still remain with a rectangular mesh without hanging nodes. The right parts of Figure~\ref{fig:exterior_meshes} show these meshes for the square domain with a uniform and geometric mesh in $\Omega$. 

In terms of accuracy, taking the coarse or fine mesh on the exterior is essentially irrelevant, however, in terms of computational effort, the coarse mesh allows for a significant reduction in the computational times.

\pagebreak
\section{Numerical experiments} \label{ch:numerics}
In this section we present various numerical examples that validate both our quadrature algorithm as well as our open source implementation. 
The primary aim of the algorithm is to provide an exponentially convergent $hp$-FEM implementation, which will be tested for examples in 2D and 3D. Employing a fixed polynomial degree, e.g., $p=1$, $h$-refinement in a uniform or exponentially refined fashion is possible as well. 
As our algorithm in principle works for arbitrary dimension, we also present examples for $d=3$ on the cube and Fichera cube. Moreover, we present a numerical example for the regional fractional Laplacian as well as several stability tests w.r.t.\ the parameters employed in the algorithm, such as $R$ for the exterior mesh, the number of quadrature points for the composite Gaussian rules and aspect ratios.

\subsection{Example 1: $hp$-FEM on a square}
\begin{figure}[ht]
\begin{center}
\includegraphics[width=0.49\textwidth]{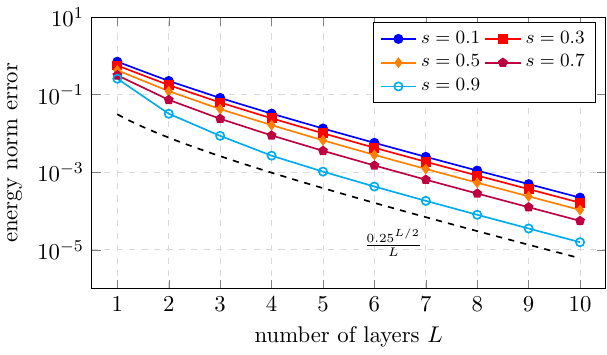}
\hspace{2mm}
\includegraphics[width=0.39\textwidth]{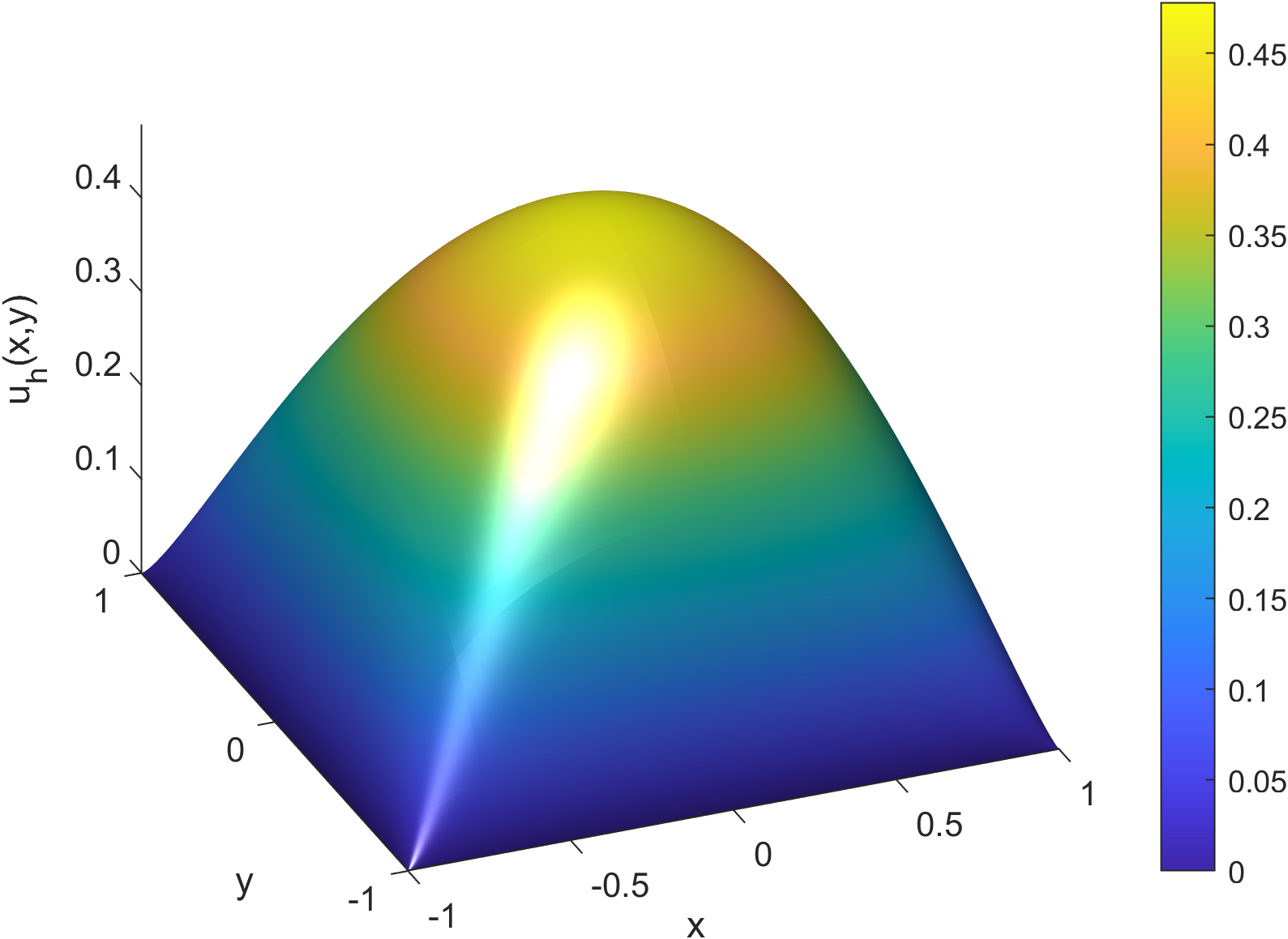}
\caption{Square in 2D: Exponential convergence of $hp$-FEM for different fractional parameters $s$ and fixed $\sigma = 0.25$ (left); solution plot for $s=0.75$ (right).}\label{fig:2Dsquare_s}
\end{center}
\end{figure}

We start with our main application, $hp$-FEM. On the two dimensional square $\Omega = (-1,1)^2$, we solve 
\begin{align*}
(-\Delta)^su &= 1 \quad \text{ in } \Omega, \\
u &= 0 \quad \text{ in } \Omega^c
\end{align*}
with fixed $s\in (0,1)$. A plot of the numerical solution using $hp$-FEM for the case $s=0.75$ can be found in Figure~\ref{fig:2Dsquare_s}.

As error measure, we take 
$$
|u-u_N|_{\widetilde H^s(\Omega)} \sim \sqrt{a(u-u_N,u-u_N)} = \sqrt{a(u,u)-a(u_N,u_N)}.
$$
As no exact solution $u$ is known on the square, we extrapolate the exact energy $a(u,u)$ from reference numerical solutions of high precision. 

We employ geometric meshes as specified in Example~\ref{ex:geometricMesh} with different parameters $\sigma, L$ and polynomial degree $p=L$. For the treatment of the exterior domain, we choose $R=2$ and use the coarse version of the mesh $\mathcal{T}^R$. We choose the number of quadrature points as explained in the previous section.

\begin{figure}[ht]
\begin{center}
\includegraphics{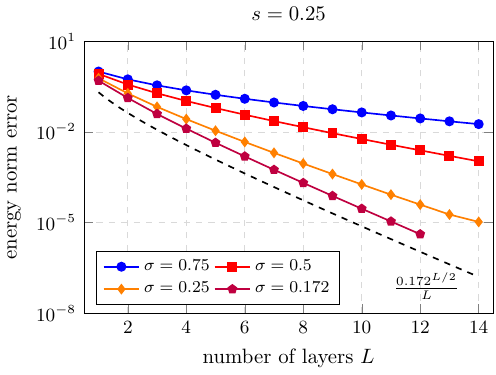}
\includegraphics{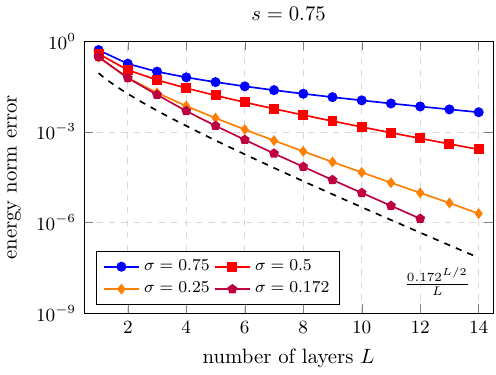}
\caption{Exponential convergence of $hp$-FEM for $s=0.25$ (left) and $s=0.75$ (right).}\label{fig:2Dsquare_sigmaL}
\end{center}
\end{figure}

Figure~\ref{fig:2Dsquare_sigmaL} shows indeed exponential convergence of our $hp$-FEM implementation in the approximated energy norm with a rate $\sigma^{L/2}/L$. An explanation for this rate can be found in \cite{BFMMS23} (for the one dimensional case). 

As a second numerical test, we keep the parameter $\sigma = 0.25$ fixed but now compare the convergence for different parameters $s\in (0,1)$ in the fractional Laplacian for increasing number of layers $L$. Figure~\ref{fig:2Dsquare_s} shows exponential convergence for all different parameters, but indicating an $s$-dependence in the constants.

\subsection{Example 2: $hp$-FEM on an L-shaped domain}

In order to demonstrate that our implementation can also handle patchwise structured geometries, we consider as a second example the L-shaped domain $\Omega := (-1,1)^2\backslash [0,1)^2$.
\bigskip

\begin{figure}[ht]
\begin{center}
\includegraphics[width=0.39\textwidth]{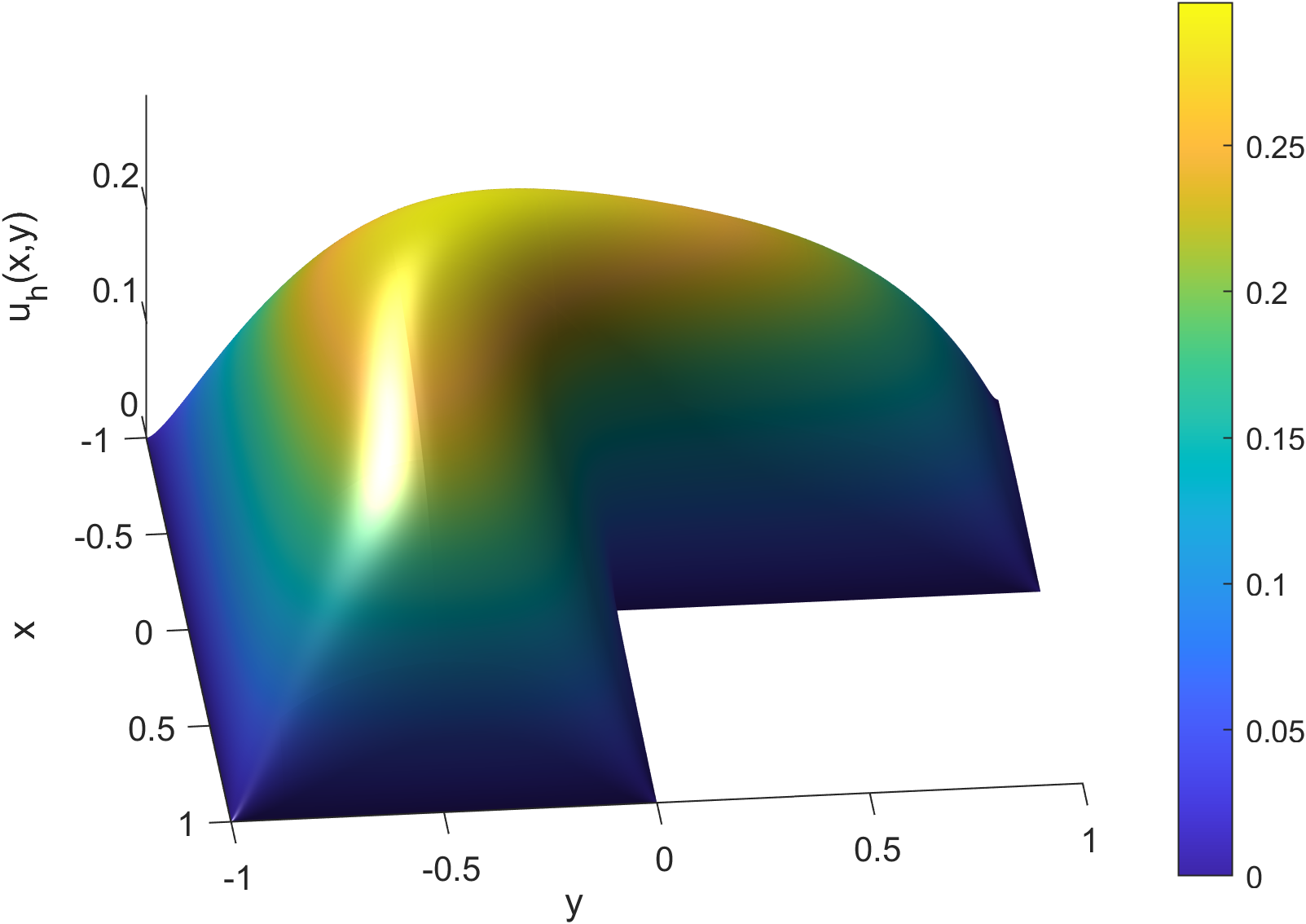}\hspace{4mm}
\includegraphics[width=0.31\textwidth]{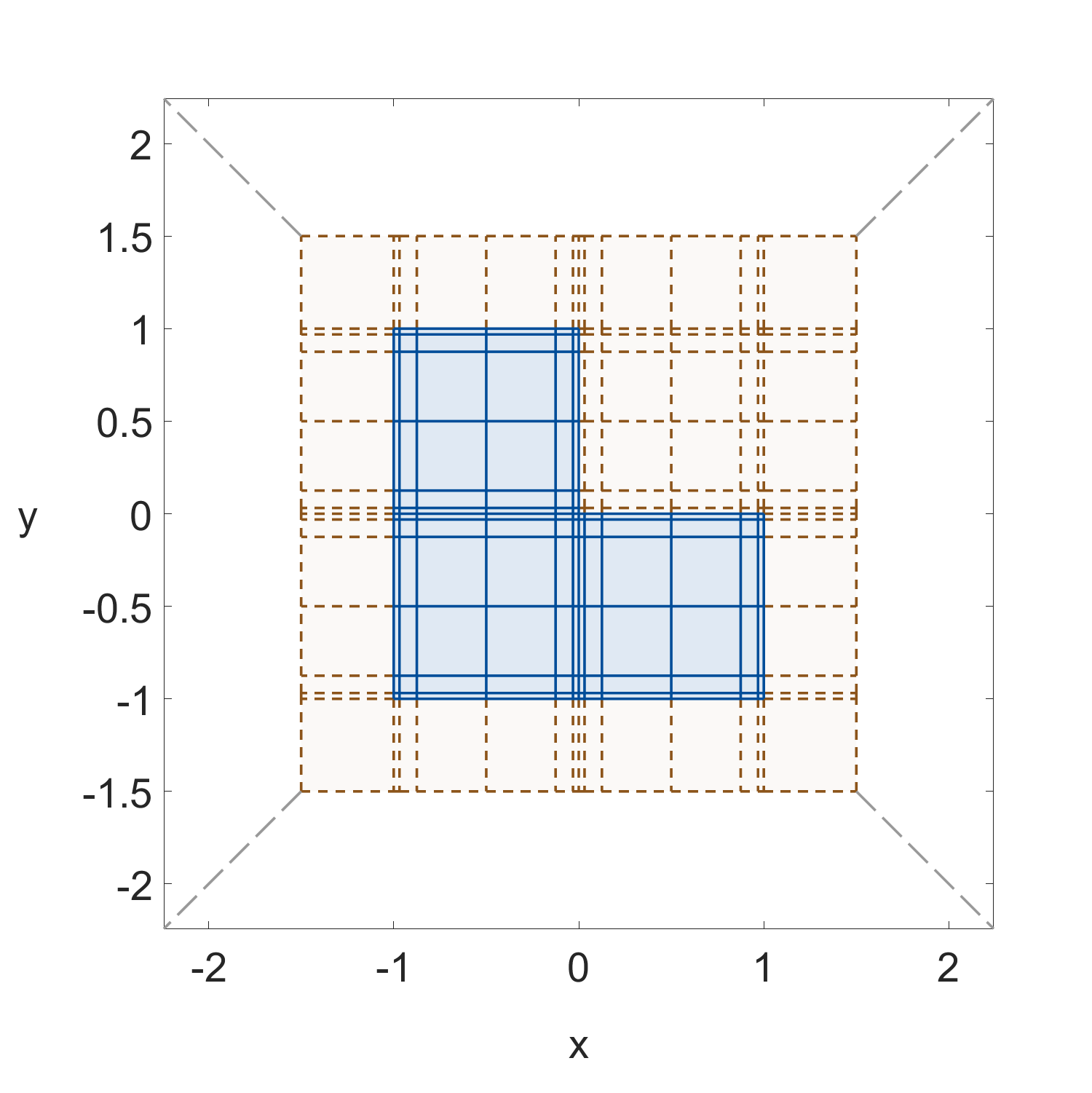}
\caption{L-shaped domain in 2D: solution plot for $s=0.75$ (left), mesh plot (right).}\label{fig:2DLshape_solution}
\end{center}
\end{figure}

The numerical solution and the employed geometric mesh are depicted in Figure~\ref{fig:2DLshape_solution}. We note that we employed the coarse mesh version for the exterior domain as explained in Section~\ref{ch:implementation} with $R = 1.5$.
\bigskip

\begin{figure}[ht]
\includegraphics[width=0.49\textwidth]{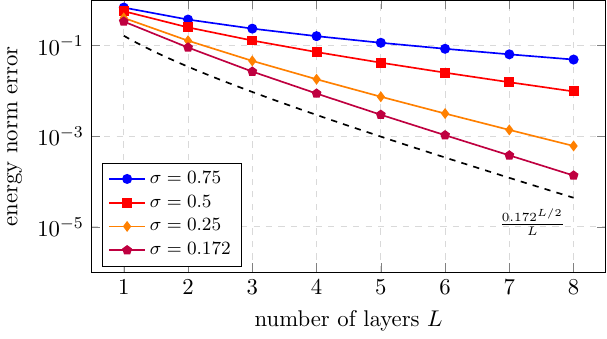}
\includegraphics[width=0.49\textwidth]{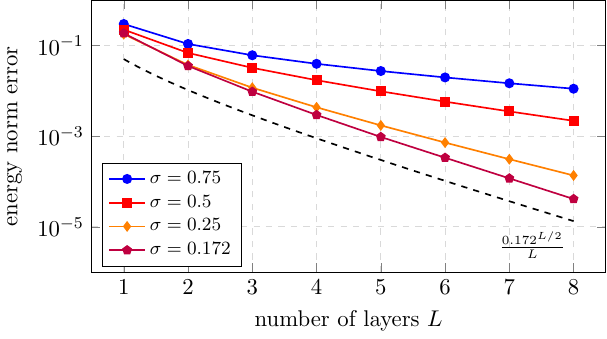}
\caption{L-shaped domain in 2D: Exponential convergence of $hp$-FEM for $s=0.25$ (left) and $s=0.75$ (right).}\label{fig:2DLshape}
\end{figure}

Figure~\ref{fig:2DLshape} indeed shows the same exponential convergence behaviour as observed for the square domain in  Figure~\ref{fig:2Dsquare_sigmaL}.

\subsection{Example 3: $h$-FEM}
\begin{figure}[ht]
\begin{center}
\includegraphics[width=0.49\textwidth]{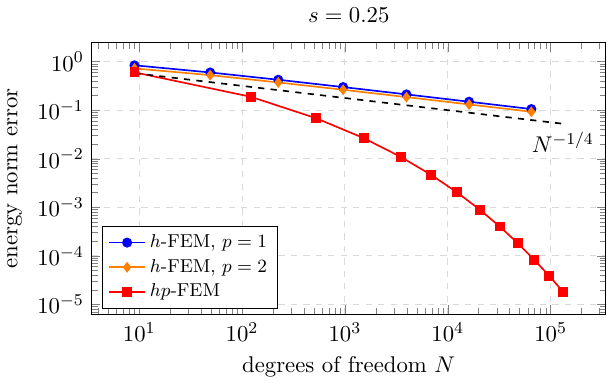}
\caption{$h$-refined FEM vs. $hp$-refined FEM.}\label{fig:2DHvsHP}
\end{center}
\end{figure}

While our aim is to actually handle higher-order FEM discretizations, our implementation also works for fixed polynomial degree $p$ and $h$-refinement. 
On the square, Figure~\ref{fig:2DHvsHP}, compares the $h$-FEM with fixed $p=1,2$ on a uniformly refined mesh with $hp$-FEM (geometric mesh and $p\sim L$ polynomial degree). Here, we plot the error vs.\ the number of degrees of freedom noting that the number of degrees of freedom in $hp$-FEM scale like $\mathcal{O}(p^dL^d)$.

As expected, $hp$-FEM performs significantly better than $h$-FEM due to its exponential convergence behavior. Increasing the polynomial degree on the uniform mesh does not improve the rate of convergence due to a lack of regularity near the boundary.

\subsection{Example 4: $hp$-FEM on a cube in 3D}
\begin{figure}[ht]
\begin{center}
\includegraphics[width=0.49\textwidth]{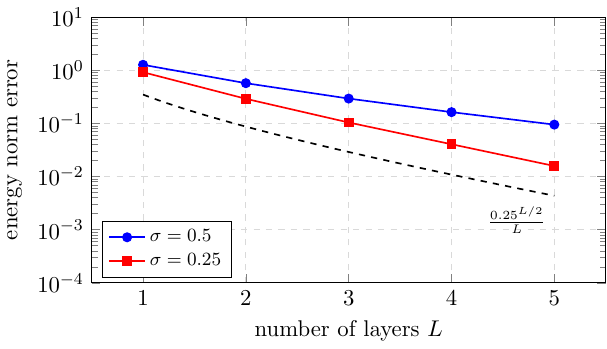}
\hspace{2mm}
\includegraphics[width=0.39\textwidth]{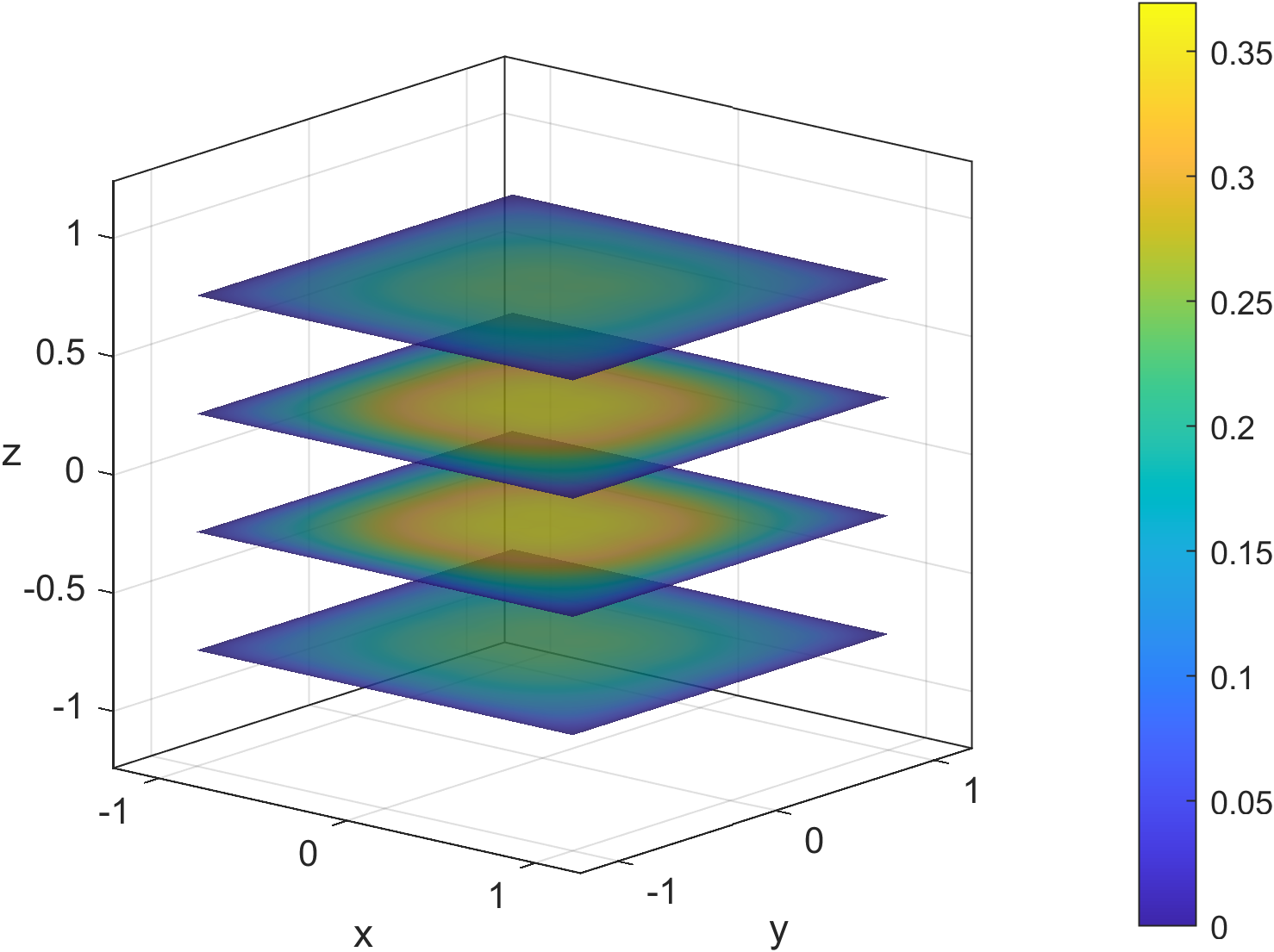}
\caption{3D cube: exponential convergence of $hp$-FEM for $s=0.25$ (left); solution layer plot for $s=0.75$ (right).}\label{fig:3Dcube}
\end{center}
\end{figure}

As our algorithm is valid in any space dimension, we also present a numerical example for $d=3$ on the cube $\Omega = (-1,1)^3$. Here, we take $p=L$ and again observe exponential convergence in Figure~\ref{fig:3Dcube}.

\subsection{Example 5: $hp$-FEM on Fichera-cube in 3D}
\begin{figure}[ht]
\begin{center}
\includegraphics[width=0.49\textwidth]{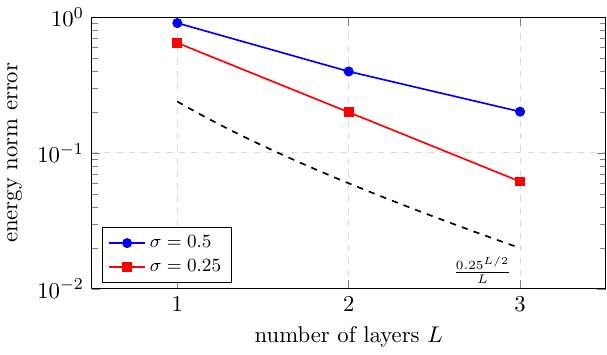}
\hspace{2mm}
\includegraphics[width=0.39\textwidth]{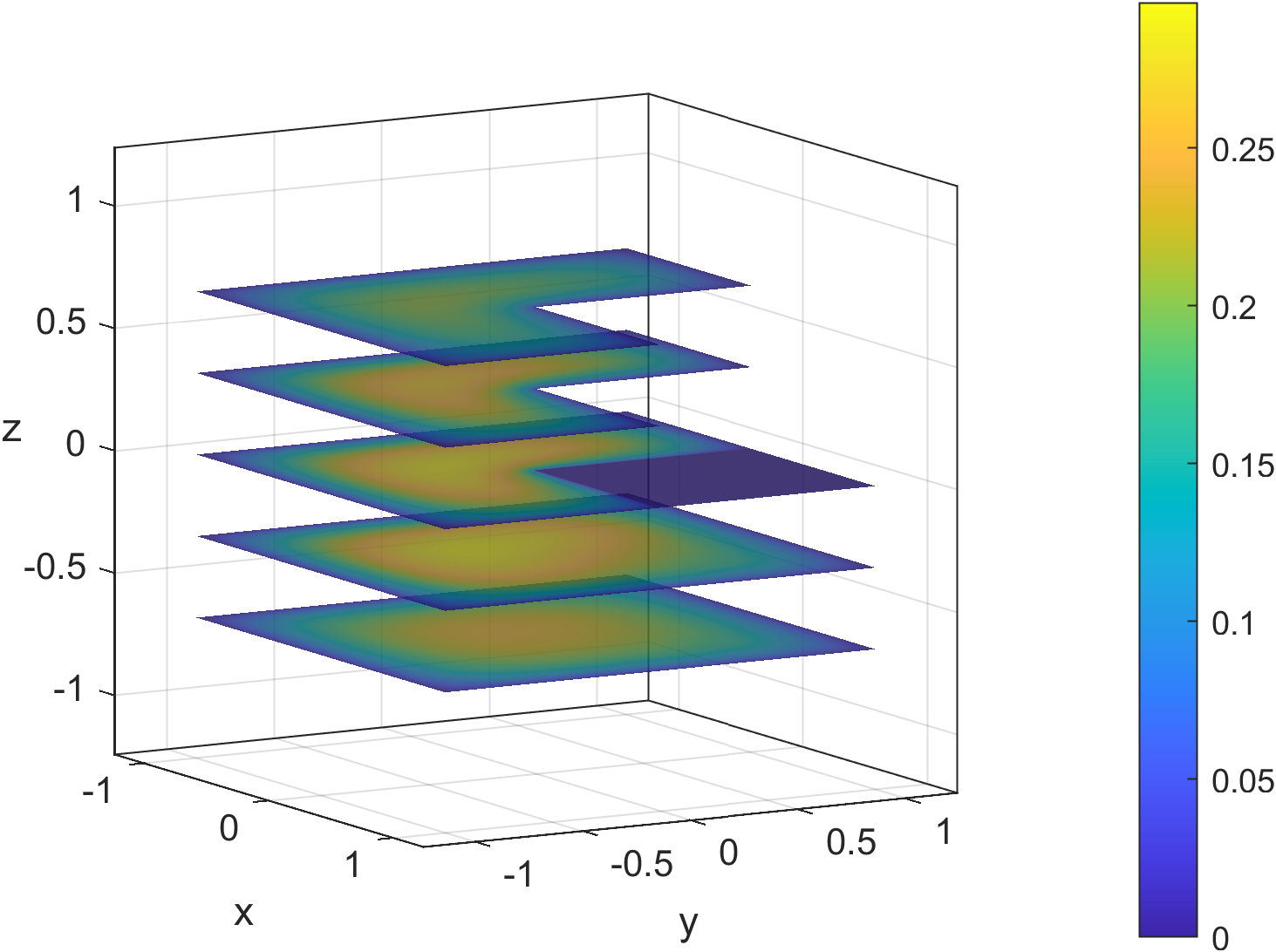}
\caption{3D Fichera-cube: exponential convergence of $hp$-FEM for $s=0.25$ (left); solution layer plot for $s=0.75$ (right).}\label{fig:3Dfichera}
\end{center}
\end{figure}

As a second example in three dimensions, we consider the Fichera-cube $\Omega = (-1,1)^3 \backslash [0,1)^3$.
With the same setup as in Example~4, we again observe exponential convergence of $hp$-FEM in Figure~\ref{fig:3Dfichera}.

\subsection{Example 6: Effect of parameter $R$ in discretization}

Here, we keep a fixed discretization in $\Omega = (-1,1)^2$ with $s=0.25$, $\sigma = 0.172$, and $L = p = 5$, but only vary the parameter $R$ in the exterior domain. Table~\ref{tab:influenceR} shows little influence of this parameter as long as it is sufficiently far away from 1. We also note that large values of $R$ may lead to more elements in the mesh $\mathcal{T}^R$ and thus longer computational times. Thus, a choice $R\sim \operatorname{diam}\Omega +1$ seems reasonable.

\begin{table}[h]
    \centering
    \setlength{\tabcolsep}{4pt}
    \begin{tabular}{c||c|c|c|c|c|c|c|}
        $R$ &  1.04 & 1.12 & 1.20 & 2 & 5 & 10 & 20 \\ \hline
                energy & 2.859886680 & 2.859908071 & 2.859907971 & 2.859907983 & 2.859907983 & 2.859907983 & 2.859907983
    \end{tabular}
    \caption{Influence of the parameter $R$ in the exterior domain.}
    \label{tab:influenceR}
\end{table}

\subsection{Example 7: Regional fractional Laplacian}
In this example, we demonstrate that we can also treat the so called \emph{regional fractional Laplacian}, defined for $\Omega \subset \mathbb{R}^d$ by
\begin{align*}
(-\Delta)^s_R u(x) 
:= 
C(s) \; \text{P.V.} \int_{\Omega}\frac{u(x)-u(y)}{|x-y|^{d+2s}} \, dy 
\quad \text{with} \quad
C(s):= - 2^{2s}\frac{\Gamma(s+d/2)}{\pi^{d/2} \Gamma(-s)},
\end{align*}
i.e., the domain of integration is restricted to $\Omega$. 
On the two dimensional square $\Omega = (-1,1)^2$, we consider the Dirichlet problem
\begin{align*}
	(-\Delta)_R^{s}u=1 ~~~~&\text{in } \Omega, \\
	u=0 ~~~~&\text{on } \partial\Omega.
\end{align*}
where, due to the boundary condition, we have to restrict ourselves to the case $s > 1/2$.

\begin{figure}[ht]
\begin{center}
\includegraphics[width=0.49\textwidth]{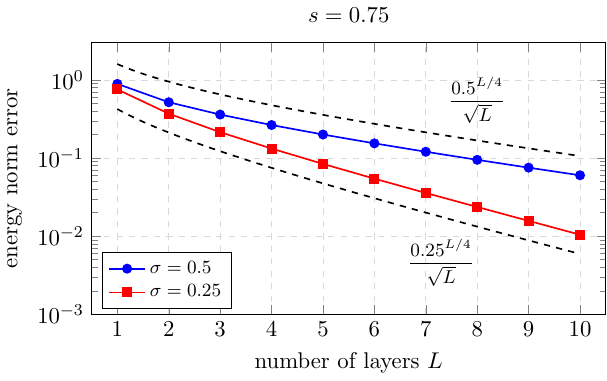}
\caption{Regional FL: exponential convergence of $hp$-FEM.}\label{fig:regional}
\end{center}
\end{figure}

In this case, no additional mesh of $B_R$ and no calculations of the integrals $I_{\bullet,\mathcal{C}_i}$ are needed. Figure~\ref{fig:regional} shows again exponential convergence of $hp$-FEM for different parameters $\sigma$ and fixed $s = 0.75$. Here, different exponents in the exponential convergence rates appear due to the different boundary behavior $\operatorname{dist}(\cdot,\partial\Omega)^{2s-1}$ for solutions of the Dirichlet problem with the regional fractional Laplacian.

\subsection{Example 8: Quadrature error in individual matrix entries}

\begin{figure}[ht]
\begin{center}
\includegraphics[width=0.49\textwidth]{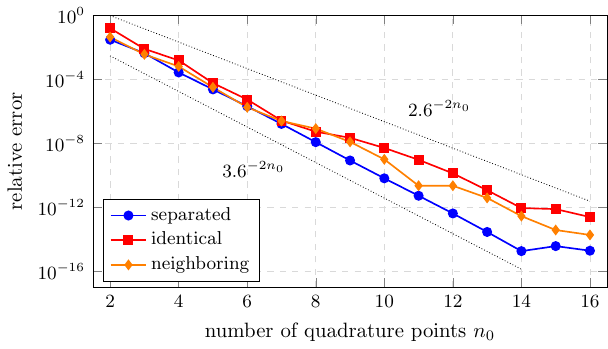}
\caption{Exponential convergence of quadrature for one integral used to calculate a matrix entry.}\label{fig:quadrature}
\end{center}
\end{figure}

As a final example, we consider the convergence and stability of the quadrature scheme itself. 
Therefore, in Figure~\ref{fig:quadrature}, we consider the convergence of a single integral $I_{T_1,T_2}$ used in the calculation of an entry of the stiffness matrix as the number of quadrature points $n$ grows. Here, we observe exponential convergence for all three configurations of separated, identical and neighboring elements.

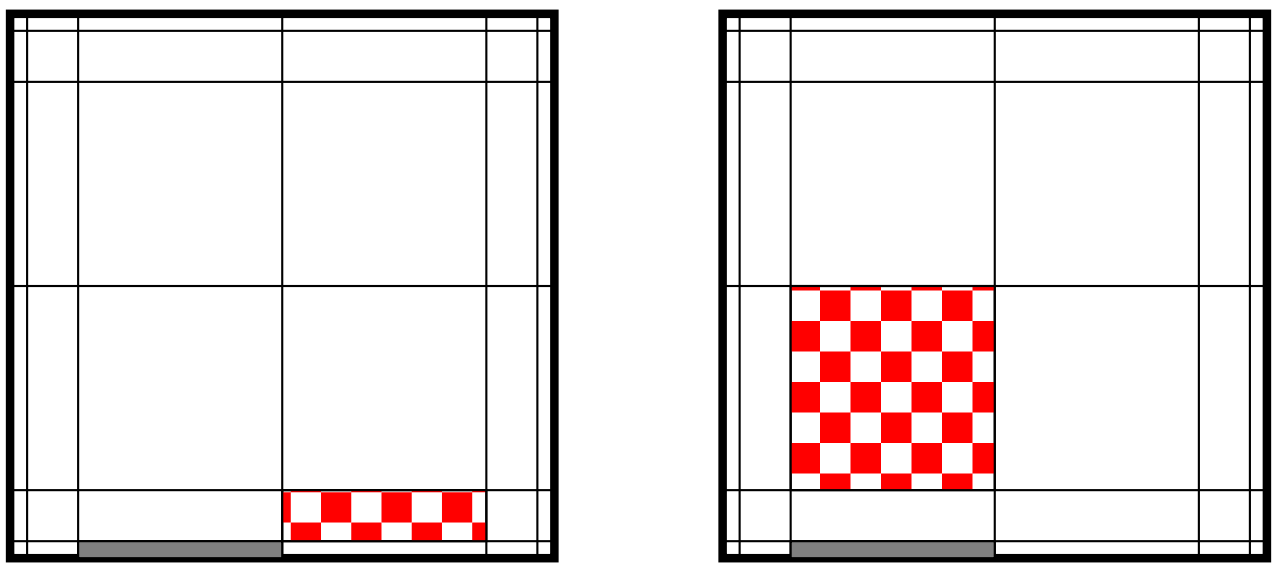
\begin{figure}[ht]
\begin{center}
\begin{tikzpicture}[scale=0.45]
\draw[ultra thick] (0,0)--(8,0)--(8,8)--(0,8)--cycle;
\foreach \x in {0.25,1,4,7,7.75} {\draw (\x,0)--(\x,8); \draw (0,\x)--(8,\x);}
\draw[fill,pattern=checkerboard,pattern color=red] (4,0.25)--(7,0.25)--(7,1)--(4,1)--cycle;
\draw[fill=gray] (1,0)--(4,0)--(4,0.25)--(1,0.25)--cycle;
\end{tikzpicture}
\hspace{8mm}
\begin{tikzpicture}[scale=0.45]
\draw[ultra thick] (0,0)--(8,0)--(8,8)--(0,8)--cycle;
\foreach \x in {0.25,1,4,7,7.75} {\draw (\x,0)--(\x,8); \draw (0,\x)--(8,\x);}
\draw[fill,pattern=checkerboard,pattern color=red] (1,1)--(4,1)--(4,4)--(1,4)--cycle;
\draw[fill=gray] (1,0)--(4,0)--(4,0.25)--(1,0.25)--cycle;
\end{tikzpicture}
\caption{\label{fig:elements_for_stability} Geometric situation in Example~8, element $T_1$ in solid grad, element $T_2$ in red checkerboard, neighboring elements in perpendicular direction (left), separated elements (right).}
\end{center}
\end{figure}

Finally, we present two stability tests for the quadrature. At first, we consider elements with degenerating aspect ratios. More precisely, we take two fixed combinations of elements, where $T_1$ is a long thin element always located at the boundary and $T_2$ is either $T_1$, a neighboring element in perpendicular direction to the boundary or the closest separated element in perpendicular direction. Figure~\ref{fig:elements_for_stability} depicts the geometric situations.
\bigskip

\begin{figure}[ht]
\begin{center}
\includegraphics[width=0.45\textwidth]{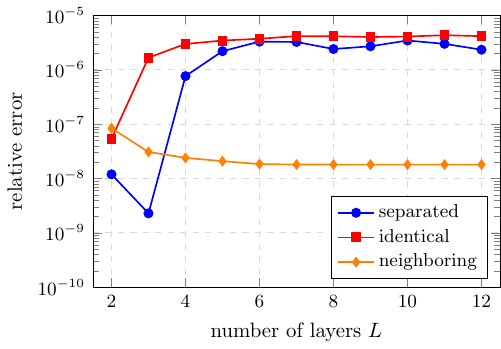}
\includegraphics[width=0.45\textwidth]{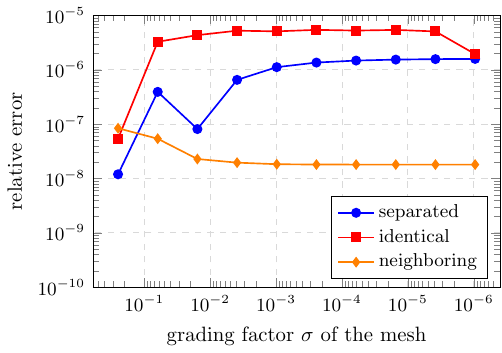}
\caption{Stability of algorithm for increasing aspect ratio (left) and for decreasing $\sigma$ (right).}\label{fig:quadrature2}
\end{center}
\end{figure}

Now, we consider the quadrature errors for the integrals $I_{T_1,T_2}$ as $L$ increases. 
The relative positions of $T_1$ and $T_2$ are kept as in Figure~\ref{fig:elements_for_stability}; however, increasing $L$ increases the aspect ratios of the elements. 
Figure~\ref{fig:quadrature2}(left) shows that, with increasing $L$, the corresponding relative errors remain of the same order of magnitude. 
We note that, by construction of the test, different elements $T_1,T_2$ are used for each value of $L$. 
This indicates that the algorithm is stable with respect to increasing aspect ratios, and hence remains robust on geometrically refined meshes with increasing number of layers.
\bigskip

Finally, we consider a stability test for the quadrature rule, where we send 
$\sigma \rightarrow 0$. Figure~\ref{fig:quadrature2}(right) compares the quadrature 
errors for elements located as in the previous tests with fixed $L$, but 
exponentially decreasing $\sigma$. Again, the relative errors stay bounded, 
which indicates stability of the quadrature with respect to strongly decreasing 
mesh sizes.

This observation is important for two reasons. First, it justifies the use of 
the coarse exterior meshes introduced in Section~\ref{ch:exterior_meshes}. In 
this setting, very small elements close to the boundary of $\Omega$ interact 
with much larger elements of the complement mesh $\mathcal{T}_R$. Hence, the 
quadrature has to remain stable also for element pairs with very large size 
ratios. Second, the experiment shows that, from an implementation point of view, 
the grading parameter $\sigma$ in the geometric meshes can be chosen freely. 
Thus, the convergence theory is not restricted by additional stability 
constraints coming from the code, and very small values of $\sigma$ can be used 
without causing a deterioration of the quadrature accuracy.






\bibliographystyle{alpha}
\bibliography{literature.bib}


\end{document}